\documentclass[11pt]{amsart}
\usepackage[utf8]{inputenc}
\usepackage{amsfonts, mathtools, nccmath, amssymb, graphicx, multicol, commath, bbm, mathrsfs, bm, subfig}
\usepackage{amsthm, mathabx}
\usepackage{esint}
\usepackage{braket}
\usepackage[foot]{amsaddr}
\usepackage{bibentry}
\usepackage{color,dsfont}
\usepackage[top=1in, bottom=1in, left=1in, right=1in]{geometry}
\usepackage{hyperref}
\hypersetup{colorlinks,breaklinks,
             linkcolor=blue,urlcolor=blue,
             anchorcolor=blue,citecolor=blue}

\usepackage{cite}

\newcommand{\R}{\mathbb{R}}

\newcommand{\N}{\mathbb{N}}

\renewcommand{\P}{\mathscr{P}}

\newcommand{\V}{\mathcal{V}}
\newcommand{\Ex}{\mathbb{E}}

\newcommand{\Leb}[1][]{\mathscr{L}}  

\newcommand{\E}{\mathcal{E}}

\newcommand{\D}{\mathcal{D}}

\renewcommand{\H}{\mathscr{H}}
\newcommand{\Hcal}{\mathcal{H}}

\newcommand{\F}{\mathcal{F}}

\newcommand{\B}{\mathscr{B}}
\newcommand{\Bcal}{\mathcal{B}}

\newcommand{\x}{\bm{\mathrm{x}}}
\newcommand{\X}{\bm{\mathrm{X}}}
\newcommand{\bB}{\bm{\mathrm{B}}}

\newcommand{\U}{\mathcal{U}}

\newcommand{\e}{\varepsilon}

\newcommand{\bxi}{\bm{\xi}}
\newcommand{\bphi}{\bm{\varphi}}
\newcommand{\bdot}{\mathord{\vcenter{\hbox{\scalebox{1.35}{$\scriptstyle\cdot$}}}}}

\DeclareMathOperator{\lip}{Lip}

\DeclareMathOperator{\supp}{supp}

\DeclareMathOperator{\Ent}{Ent}

\DeclareMathOperator{\law}{Law}
\DeclareMathOperator{\id}{Id}
\DeclareMathOperator{\bl}{BL}

\newtheorem{theorem}{Theorem}[section]
\newtheorem{assumption}{Assumption}[section]

\newtheorem{lemma}[theorem]{Lemma}
\newtheorem{proposition}[theorem]{Proposition}

\theoremstyle{definition}

\newcommand{\nc}{\normalcolor}
\definecolor{byzantine}{rgb}{0.74, 0.2, 0.64}
\definecolor{darkgreen}{rgb}{0.1,0.6,0.1}
\definecolor{darkred}{rgb}{0.6,0,0}
\definecolor{lightgray}{rgb}{0.5,0.5,0.5}

 \newenvironment{listi}
  {\begin{list} 
 {(\roman{broj})}
{ \usecounter{broj}}
     \setlength{\labelwidth}{25pt}
  }
{   \end{list} }
\newcounter{broj}

\def\XXint#1#2#3{{\setbox0=\hbox{$#1{#2#3}{\int}$}
     \vcenter{\hbox{$#2#3$}}\kern-.5\wd0}}

\newtheorem{remarkx}[theorem]{Remark}
\newenvironment{remark}{\pushQED{\qed}\remarkx}{\popQED\endremarkx}

\numberwithin{equation}{section}

\title[From Interacting Particle Systems to the Porous Medium Equation]{Convergence of Particle Systems to the Porous Medium Equation in the Full Moderate Interaction Regime}
\author{Inwon Kim$^{1}$, Sangmin Park$^{2}$} 
\address{$^{1}$ Department of Mathematics, University of California, Los Angeles,
California 90095, USA}
\address{$^{2}$ Coughran Department of Computing + Mathematical Sciences,
California Institute of Technology, Pasadena, CA 91125, USA}
\email{$^{1}$ikim@math.ucla.edu, $^{2}$sangminp@caltech.edu}

\begin{document}
\begin{abstract}
In this paper we study  interacting particle systems that exhibit anti-crowding effects by pressure from nearby neighbors. The particle distribution then converges to degenerate diffusion and free-boundary problems in the macroscopic limit, where the number of particles $N$ goes to infinity and interaction length  $\e$ tends to zero. Our results establish the optimal version of convergence results in terms of $N$ and $\e$, which have been actively pursued since the pioneering work of  Oelschl\"{a}ger \cite{Oelschlager85}. Our approach builds on the notion of {\it generalized modulated free energy},  which approximates the relative entropy between the particle distribution and a modulated Gibbs measure. The core of our argument is then a dissipation estimate of this energy along the particle flow, taking advantage of its gradient flow structure. Our approach is inspired by the work of Oelschl\"{a}ger as well as the modulated (free) energy method of Serfaty and Bresch--Jabin--Wang. 

%%%
   
\end{abstract}

\maketitle



%35Q70: PDEs in conection with mechanics of particles and systems of particles
%82C22: Interacting particle systems in time-dependent statistical mechanics
%35K65: Degenerate parabolic equations
%35R35: Free boundary problems for PDEs
%49Q22: Optimal transportation

\bigskip

\section{Introduction}\label{sec:intro}

In this paper we present an optimal convergence result of particle systems that leads to degenerate diffusion equations and free-boundary problems. More precisely, let $K$ be an even smooth mollifier supported on the unit ball, and let $U_m:[0,+\infty)\rightarrow[0,+\infty)$ be
\begin{equation}\label{def:Um}
    U_m(s):=\frac{s^m}{m-1} \text{ for } m\geq 2.
\end{equation}
Given the interaction length $\e_N>0$, viscosity $\sigma_N>0$, and exponent $m_N\geq 2$, we consider the system of interacting particles in $\R^d$, $\X_{\bdot}:=(X_{\bdot}^1,\cdots,X_{\bdot}^N)$, satisfying
\begin{equation}\label{eq:N-particle;Um}
\begin{split}
    dX_t^i = -\left(\nabla V(X_t^i)+(\nabla K_{\e_N}\ast U_{m_N}'(K_{\e_N}\ast\mu_{\X_t}^N))(X_t^i)\right)\;dt + \sqrt{2\sigma_N}dB_t^i \text{ for each } i=1,\cdots,N. 
\end{split}
\end{equation}
Here $K_\e(y):=\e^{-d} K(y/\e)$, 
\begin{equation}\label{def:muXtN}
    \mu_{\X_t}^N:=\frac1N\sum_{j=1}^N \delta_{X_t^j},
\end{equation}
and, for each $N\in\N$, $\bB_{\bdot}=(B_{\bdot}^1,\cdots,B_{\bdot}^N)$ denotes independent copies of standard Brownian motion for $i=1,\cdots,N$.

Our goal is to establish that, in the \emph{moderate interaction regime}
\begin{equation}\label{eq:MIregime}
N\e_N^d\rightarrow \infty \text{ and } \e_N\rightarrow 0 \text{ as } N\rightarrow\infty,
\end{equation}
as $m_N\rightarrow m\in[2,+\infty]$, $\sigma_N\rightarrow \sigma\geq 0$, the empirical measure $\mu_{\X_t}^N$ converges to the solution of the nonlinear diffusion equation with drift
\begin{equation}\label{eq:PME}
    \partial_t\varrho_t = \nabla\cdot(\varrho_t\nabla V)+\Delta \varrho_t^m +\sigma\Delta\varrho_t \text{ in } (0,+\infty)\times\R^d;
\end{equation}
see Section~\ref{ssec:summary;results} Theorem~\ref{thm:PME;Rd} for the precise statement and further discussions.
When $\sigma=0$, note that \eqref{eq:PME} is precisely the porous medium equation with drift, and $\sigma>0$ corresponds to the viscous porous medium equation with drift.

We also consider the limiting equation in the stiff limit, corresponding to the case $m=+\infty$, which is characterized using by the density-constrained equation involving the additional pressure variable $p_\infty$~\cite{AlexanderKimYao14, DiMarinoMeszaros16,Santambrogio2018crowd}:
\begin{equation}\label{eq:rho;minfty}
    \begin{cases}
        \partial_t\varrho_t =\nabla\cdot(\varrho_t \nabla V)+\sigma\Delta\varrho_t+\Delta p_\infty \text{ in } (0,+\infty)\times\R^d,
        \\ 0\leq \rho_t\leq 1,\quad p_\infty\geq 0,
        \\ p_\infty(1-\rho_t)=0.
    \end{cases}
\end{equation}
Here, $\rho_t$ is the Lebesgue density of $\varrho_t$.
When $\sigma=0$ and the initial data $\varrho_0$ is a characteristic function, \eqref{eq:rho;minfty} corresponds to the Hele-Shaw-type free-boundary problem with drift \cite{KimPozarWoodhouse2019, MagdalenoRoccoCasademunt2000} which is also referred as one-phase Muskat problem when $V$ is the gravity potential \cite{SaffmanTaylor1958, DongGancedoNguyen2023}.

Nonlinear diffusion equation of the type \eqref{eq:PME} and its stiff limit \eqref{eq:rho;minfty} arise from particle dynamics in population dynamics and crowd motion: see e.g. \cite{GurneyNisbet1975,ShigesadaKawasakiTeramoto1979,OkuboLevin2001} for formal derivation of \eqref{eq:PME} with $m=2$, and more recent papers \cite{MauryRoudneffChupinSantambrogio2010,MauryVenel2011} for \eqref{eq:rho;minfty}. The particles models in those references describe populations evolving with anti-crowding via pressure from the neighbors and with external drift or source term.   In particular, our particle model \eqref{eq:N-particle;Um} can be seen as an off-lattice analogue of \cite{ShigesadaKawasakiTeramoto1979}, extended from $m=2$ to general $m$. We also mention \cite{GurtinMacCamy1977,Aronson1980,Murray2002} for continuum models of type \eqref{eq:PME} in population dynamics for general $m$.

Nonlocal approximations of nonlinear diffusions is an active field of study. Oelschl\"{a}ger studied the microscopic model of the type \eqref{eq:N-particle;Um} in the quadratic case $m=2$~\cite{Oelschlager85,Oelschlager87} and its relationship to the viscous porous medium equation~\cite{Oelschlager85,Oelschlager87}. In a later work, he studied the deterministic model with $\sigma_N=0$~\cite{Oelschlager90JDE}, and established convergence in the full moderate interaction regime \eqref{eq:MIregime} to the quadratic porous medium equation; see also~\cite{LionsMasGallic01} on the same model. Recently, Carrillo, Esposito, and Wu~\cite{CarrilloEspositoWu2024} (see also the closely related work~\cite{CarrilloCraigPatacchini2019}) proposed the nonlocal model approximating general nonlinear diffusions, using the interpration of the latter as gradient flows of the internal energy functional with respect to the 2-Wasserstein metric~\cite{Otto01}; the interacting particle system \eqref{eq:N-particle;Um} is essentially a special case of this more general class of microscopic models.

The moderate interaction regime \eqref{eq:MIregime} requires each particle to interact with an asymptotically diverging number of neighboring particles as $N\rightarrow+\infty$. Thus, intuitively, it is natural to expect convergence of the microscopic model to the limiting PDE in this regime as a consequence of a law of large numbers-type effect. Let us point out that in the short-range interaction regime  $N\e_N^d=O(1)$, one should not in expect to recover the porous medium-type nonlinearity outside of special interaction kernels; Butta and Lebowitz~\cite{ButtaLebowitz99} showed that the limiting equation for a system of interacting Brownian particles generalizing \eqref{eq:N-particle;Um} with $m=2$ is given by a nonlinear diffusion equation, where the diffusion coefficient is affected by the interaction kernel, and need not be of power-type when $d\geq 2$. See also the closely related works~\cite{Uchiyama2000}. Therefore, \eqref{eq:MIregime} is expected to provide the sharp scaling between $N$ and $\e_N$ ensuring the convergence.

For $m>2$ and $d \geq 2$, our result presents the first rigorous passage from the microscopic model \eqref{eq:N-particle;Um} to the macroscopic model~\eqref{eq:PME} under any algebraic scaling between $N$ and $\e_N$, let alone throughout the full moderate interaction regime, to the best of author's knowledge. The challenge lies partly in the highly nonlinear structure of the interaction term in \eqref{eq:N-particle;Um}; while in the case $m=2$ the interaction force can be expressed via a pairwise interaction, when $m>2$ the interaction force depends nonlinearly on the local empirical density $K_{\e_N}\ast\mu_{\X_t}^N$. 

Moreover, our method allows addressing compactly supported initial data for the limiting equation \eqref{eq:PME}, which is new even for the case $m=2$, by choosing appropriate initial data for the $N$-particle equation~\eqref{eq:N-particle;Um}.

\subsection{Notation and Setting}\label{ssec:setting}
We now fix notation and describe our setting. 

We write $y\in\R^d$ and $\x:=(x^1,\cdots,x^N)\in(\R^d)^N$ for generic elements in each space. For each $k\in\N$, $\Leb^k$ denotes the Lebesgue measure on $\R^k$.
We often write $\Leb^d(dy)=dy$ and $\Leb^{dN}(d\x)=d\x$. 
We write $C^{k,\alpha}(\R^d)$ and $C_{loc}^{k,\alpha}(\R^d)$ for the global and local H\"{o}lder spaces.
To avoid confusion, we write $C_b(\R^d)=C^{0,0}(\R^d)$ in the special case of the space of continuous and bounded functions.  

We use the usual notation, $\nabla,\Delta,D^2$ for the gradient, Laplacian, and Hessian of functions defined on $\R^d$. For functions defined on $(\R^d)^N$, and $\nabla_{x_i},\Delta_{x_i}$ for the respective derivatives in the $i^{th}$ component. Derivatives are understood in the distributional sense unless otherwise specified.

For $\Omega=\R^d$ or $(\R^d)^N$, we denote by $\P(\Omega)$ the set of all Borel probability measures on $\Omega$. 
The following subspaces of $\mathcal{P}(\Omega)$ will be important:
\begin{equation}\label{def:P2}
    \P_2(\Omega)=\{\nu\in\P(\Omega):\;\int_{\Omega}|\omega|^2\,d\nu(\omega)<+\infty\}.
\end{equation}
and
\begin{equation}\label{def:P2r}
    \P_2^r(\Omega)=\{\nu\in\P_2(\Omega):\;\nu\ll\Leb_{\Omega}\}.
\end{equation}
We write $\varrho, \mu,\nu\in\P_2(\R^d)$ and $F^N,G^N\in\P_2((\R^d)^N)$ for generic elements. When $F^N\in \P_2^r((\R^d)^N)$, we use the lower case $f^N$ to denote its $\Leb^{dN}$-density; we will omit the superscript $N$ when it is clear from the context. When $\varrho\in\P_2^r(\R^d)$, we write $\rho$ as its $\Leb^d$-density. We extend this convention to family of measures indexed by time: given $\varrho_{\cdot}:=(\varrho_t)_{t\geq 0}$ in $\P_2^r(\R^d)$, we refer to their Lebesgue densities by $\rho_t$ or $\rho(t,\cdot)$, often without explanation, 
\begin{equation}\label{eq:varrho-rho}
    \varrho_t = \rho_t\;\Leb^d = \rho(t,\cdot)\Leb^d.
\end{equation}
For notations specific to Wasserstein spaces, see Section~\ref{sec:prelim;WGF}.

Throughout the paper, we assume $K\in C_c^\infty(\R^d;[0,+\infty))$ is an even smooth mollifier supported on the unit ball. 
Given $\x=(x^1,\cdots,x^N)\in (\R^d)^N$, we denote the empirical measure and its average mollified at scale $\e>0$ as
\begin{equation}\label{def:mux,hex}
    \mu_{\x}^N=\frac1N\sum_{i=1}^N \delta_{x^i},\quad h_{\e,\x}^N=K_\e\ast\mu_{\x}^N;
\end{equation}
when it is clear from context, we often omit the superscripts and simply write $\mu_{\x}$ and $h_{\e,\x}$. 

We will require the drift potential $V:\R^d\rightarrow\R$ to be differentiable with a globally Lipschitz gradient. In order to clarify the structure of our argument and hint at possible generalizations, we will consider general internal energy density $U:[0,+\infty)\rightarrow[0,+\infty)$ instead of $U_m$ for much of the manuscript; see the end of this subsection for the assumptions on $U$.

We introduce pressure variables in order to formulate the micro/macroscopic equations as continuity equations. Given $U$, let $p^N_{\e,F}$ be the \emph{$N$-particle pressure at scale $\e$}, or simply the $N$-particle pressure,
\begin{equation}\label{def:pN}
    p^N_{\e,F}(\x)=N\int_{\R^d}U(h_{\e,\x}(y))\;dy + \sum_{j=1}^N V(x_j) + \sigma\log f(\x).
\end{equation}
Given a solution $\X_t$ to \eqref{eq:N-particle;Um} with a general $U$ instead of $U_{m_N}$, and denoting $\sigma_N=\sigma\geq 0$,  $\e_N=\e>0$, its law $F_t^N=\law(\X_t)\in\P((\R^d)^N)$ is a distributional solution of the equation
\begin{equation}\label{eq:Ft;darcyflow}
\partial_t F_t =\sum_{i=1}^N \nabla_{x^i}\cdot(F_t\nabla_{x^i}p^N_{\e,F_t}) \text{ in } (0,+\infty)\times (\R^d)^N.
\end{equation}
\nc
As we will see in Section~\ref{sec:particle;GF}, \eqref{eq:Ft;darcyflow} has a gradient flow structure with respect to $W_{2,N}$. Thus by a solution of \eqref{eq:Ft;darcyflow} we always refer to the gradient flow solution, and initial data is interpreted in the narrow trace sense.

Similarly, we introduce the notation
\begin{equation}\label{def:p}
    p_{\varrho}(y)=U'(\rho(y))+V(y)+\sigma\log \rho(y) \text{ where } \varrho=\rho\Leb^d,
\end{equation}
which we refer to simply as the \emph{pressure}; using this notation,  \eqref{eq:PME} can be written as 
\begin{equation}\label{eq:rhot;darcyflow}
\partial_t\varrho_t=\nabla\cdot(\varrho_t\nabla p_{\varrho_t}) \text{ in } (0,+\infty)\times \R^d,
\end{equation}
and we adopt the notion of the gradient-flow solution for \eqref{eq:rhot;darcyflow} in $W_2$, with suitable initial data in $\P_2(\R^d)$ interpreted the narrow trace sense. 
Additional dependence on parameters, for instance $\sigma$ and $m$ when $U=U_m$, are sometimes made explicit in the superscript, which is not to be confused with powers. We also emphasize that the subscript $t$ in this paper is an index, not a time derivative.

Throughout the paper, we will use \emph{osmotic pressure} $P$ corresponding to $U$~\cite{McCann97,Otto01}, which is defined by
\begin{equation}\label{def:P}
    P(s):=sU'(s)-U(s);
\end{equation}
this is not to be confused with the \emph{pressure} in Darcy' law~\eqref{def:p}. See the discussion following equation (15.3) of Villani's book~\cite{Vil09} for a physical interpretation of the osmotic pressure.

Lastly, we introduce assumptions on $U$. First assumption, due to McCann~\cite{McCann97}, ensure geodesic convexity of the corresponding internal energy functional in the 2-Wasserstein space.
\begin{assumption}\label{ass:McCann}
Let $U:[0,+\infty)\rightarrow[0,+\infty)$ be a $C^2$  function satisfying the following:
    \begin{listi}
        \item $U(0)=0$;
        \item $U$ is superlinear at infinity;
        \item the map $s\mapsto s^{d} U(s^{-d})$ is convex and nonincreasing on $(0,+\infty)$.
    \end{listi}
\end{assumption}

The second assumption on $U$ primarily impose growth bounds at infinity.
\begin{assumption}\label{ass:U;growth}
 $U:[0,+\infty)\rightarrow[0,+\infty)$ satisfies
\begin{listi}
    \item $U'(0)=0$;
    \item There exists a finite constant $C_U'>0$ such that
    \begin{equation}\label{cond:U'bd}
        sU'(s)\leq C_U'(s+U(s)) \text{ for all } s\geq 0.
    \end{equation}
    \item There exists a finite constant $C_U''>0$ such that
    \begin{equation}\label{cond:U''bd}
        s^2 U''(s) \leq C_U''(s+U(s)) \text{ for all } s\geq 0.
    \end{equation}
\end{listi}
\end{assumption}
It is straightforward to verify that any $U_m$ with $m\geq 2$ satisfies Assumptions~\ref{ass:McCann}-\ref{ass:U;growth}.

\subsection{Summary of main ideas}\label{sssec:summary;ideas}
For clarity of exposition, we summarize the main ideas of this paper for the special case $V\equiv 0$. In this case, the interacting particle system~\eqref{eq:N-particle;Um} simplifies to
\begin{equation}\label{eq:IPS;N;summary}
\begin{split}
    dX_t^i = -(\nabla K_\e\ast U_m'(K_\e\ast\mu_{\X_t}^N))(X_t^i)\;dt + \sqrt{2\sigma}dB_t^i \text{ for } i=1,\cdots,N, 
\end{split}
\end{equation}
where $\mu_{\X_t}^N:=\frac1N\sum_{j=1}^N \delta_{X_t^j}$ as in~\eqref{def:muXtN}.

The limiting equation is given by
\begin{equation}\label{eq:PME;m;summary}
    \partial_t\varrho_t = \nabla\cdot(\varrho_t\nabla U_m'(\varrho_t))+\sigma\Delta\varrho_t,
\end{equation}
which is the 2-Wasserstein gradient flow equation of the energy functional
\begin{equation}\label{def:Um;summary}
\U_m(\varrho):=\int_{\R^d} U_m(\rho)\;dy + \sigma\int_{\R^d} \rho\log\rho\;dy \text{ if } \varrho=\rho\Leb^d,
\end{equation}
and taking the value $+\infty$ if $\varrho\not\ll\Leb^d$.

In the case $\sigma=0$, $\mu_t:=\mu_{\X_t}^N$ is a distributional solution of the continuity equation
\begin{equation}\label{eq:nonlocaleq;summary}
    \partial_t \mu_t = \nabla\cdot (\mu_t \nabla K_\e\ast U_m'(K_\e\ast\mu_t)),
\end{equation}
which is a 2-Wasserstein gradient flow of the energy functional
\begin{equation}\label{def:Ume;summary}
    \U_{m,\e}(\mu):=\int_{\R^d} U_m(K_\e\ast\mu)\;dy.
\end{equation}
From the gradient flow point of view, the difficulty in analyzing the rigorous passage from \eqref{eq:IPS;N;summary} to \eqref{eq:PME;m;summary} lies in that the modulus of convexity of the nonlocal energy \eqref{def:Ume;summary} along 2-Wasserstein geodesics is of order $O(\e^{-d(m-1)-2})$~\cite{CarrilloEspositoWu2024}, hence diverging to $-\infty$ as $\e\rightarrow 0$, despite the geodesic convexity of the limiting internal energy \eqref{def:Um;summary}. This is related to the fact that geodesically convex interaction energies favor aggregation, whereas geodesically convex internal energies encourage spreading. 

This hints that, despite the \emph{Lagrangian} derivation of the microscopic model based on the variational structure with respect to the optimal transport distance, it may be more effective to use an \emph{Eulerian} discrepancy between the measures to study convergence. 

Our approach is largely inspired by the works of Oelschl\"{a}ger~\cite{Oelschlager90JDE}, as well as Serfaty~\cite{Serfaty2017,Serfaty2020,Serfaty2020}, and Bresch-Jabin-Wang~\cite{BreschJabinWang2020,BreschJabinWang2019,BreschJabinWang2023} who consider mean-field limits of \eqref{eq:N-particle;Um} for singular kernels $K$ with $m=2$ and $\e=1$.

Oelschl\"{a}ger obtained the rigorous limit of the  particle system \eqref{eq:N-particle;Um} in the case $m=2$, $\sigma=0$ and for positive initial data to \eqref{eq:PME} in the regime~\eqref{eq:MIregime}, by a Gronwall argument based on the expectation (over $\X_t$) of the $L^2$-norm of the difference
\begin{equation}\label{eq:Oelschlager}
    \|K_\e\ast \mu^N_{\X_t}-\rho_t\|_{L^2}^2.
\end{equation}
The argument is valid up to the time $T>0$ such that the solution is sufficiently smooth~\cite[Condition (P1)]{Oelschlager90JDE}, where a close inspection of the calculations suggest that it suffices to assume the condition
\begin{equation}\label{eq:Oelschlager;Laplacebd}
    \sup_{t\leq T} \|(\Delta \rho_t)_+\|_{L^\infty} <+\infty.
\end{equation}

When $\rho_t$ is sufficiently regular, the quantity in \eqref{eq:Oelschlager} differs by $O(\e)$ from the more symmetric quantity
\begin{equation}\label{eq:modulatedenergy}
    \|K_\e\ast (\mu_{\X_t}^N-\rho_t)\|_{L^2}^2 = \int_{\R^d} \left[(K_\e\ast K_\e)\ast (\mu_{\X_t}^N-\varrho_t)\right]\;d(\mu_{\X_t}^N-\varrho_t).
\end{equation}
Formally, \eqref{eq:modulatedenergy} has the structure of the {\it modulated energy} functional introduced by Serfaty~\cite{Serfaty2017}, which has proven to be an exceptionally powerful tool in studying mean-field limits for systems of particles interacting via Coulomb or Riesz kernels. Indeed, setting $\e=1$, \eqref{eq:modulatedenergy} is the next-order energy (see~\cite[Lemma 5.1]{serfaty24notes}) of the quadratic  energy functional

\begin{equation}\label{eq:U2e;interaction}
\U_{2,\e}(\mu)= \int_{\R^d} |K_\e\ast \mu|^2\;dy= \int_{\R^d} (K_\e\ast K_\e)\ast \mu \;d\mu
\end{equation}
in the sense of {\it Bregman divergence}, namely
\begin{equation}\label{eq:U2e;Bregman}
    \|K_\e\ast (\mu_{\X_t}^N-\rho_t)\|_{L^2}^2 =\,\,  \U_{2,\e}(\mu_{\X_t}^N)-\U_{2,\e}(\varrho_t) - \int_{\R^d} \frac{\delta \U_{2,\e}}{\delta \mu}(\varrho_t) d(\mu_{\X_t}^N-\varrho_t).
\end{equation}
Setting $\e=1$  as usual in the context of mean-field limits, \eqref{eq:modulatedenergy} is thus precisely a modulated energy. Of course, when the interaction kernel $K$ is singular, considerable work is needed in order to make sense of these quantities~\cite{Serfaty2020,RosenzweigSerfaty2023}.

This suggests that a plausible generalization of~\eqref{eq:Oelschlager} for general $m\geq 2$ is via the Bregman divergence,
\begin{equation}\label{def:GME0}
\begin{split}
    \Bcal_{U_m}(K_\e\ast\mu_{\X_t}^N||K_\e\ast \varrho_t):=\,\,& \U_{m,\e}(\mu_{\X_t}^N)-\U_{m,\e}(\varrho_t)-\int_{\R^d}\frac{\delta \U_{m,\e}}{\delta \mu}(\varrho_t)\;d(\mu_{\X_t}^N-\varrho_t)
    \\ =& \int_{\R^d} B_{U_m}(K_\e\ast\mu_{\X_t}^N;K_\e\ast\rho_t)\;dy,
\end{split}
\end{equation}
where, for each internal energy density $U$ the Bregman divergence $B_U$ is defined by
\begin{equation}\label{def:BU;summary}
    B_U(s;r):=U(s)-U(r)-U'(r)(s-r).
\end{equation}

However, in general there is  no guarantee that the global regularity requirement \eqref{eq:Oelschlager;Laplacebd} holds for arbitrary finite-time horizon $[0,T]$ when $\sigma =0$. Thus, we introduce viscosity $\sigma>0$, and generalize the modulated free energy functional proposed by Bresch, Jabin, and Wang~\cite{BreschJabinWang2019,BreschJabinWang2020}, and consider
\begin{equation}\label{eq:modfree;m}
    \int_{(\R^d)^N} \Bcal_{U_m}(K_\e\ast\mu_{\x}^N||K_\e\ast\varrho_t)\;dF_t^N(\x) + \sigma\H^N(F_t^N||\varrho_t^{\otimes N}).
\end{equation}
Let us mention that we will use this $\sigma>0$ approximation to understand the case of $\sigma=0$ and compactly supported initial data (see Section~\ref{sssec:summary;PME}).

In order to understand what the generalization \eqref{eq:modfree;m} means, we follow the observations made by Rosenzweig and Serfaty~\cite[Section 1.1]{RosenzweigSerfaty2025} on the modulated free energy functional. The energy \eqref{eq:modfree;m} can be understood, up to a difference of a normalizing constant, as the relative entropy $\H^N:\P_2((\R^d)^N)\times\P_2((\R^d)^N)\rightarrow [0,+\infty]$ on the $N$-fold product space
\begin{equation}\label{def:HN}
    \H^N(F^N||G^N)= \frac1N \int_{(\R^d)^N} \log\frac{dF^N}{dG^N}\;dF^N.
\end{equation}
Indeed, consider a modulated Gibbs measure
\begin{equation}\label{def:QNZN}
\begin{split}
    dQ^N_{\sigma}[\varrho](\x):=\frac{1}{Z^N_{\sigma}[\varrho]}\exp\left(-\frac{N}{\sigma}\Bcal_{U_m}(K_\e\ast\mu_{\x}^N||K_\e\ast\varrho)\right)\;d\varrho^{\otimes N}(\x),
    \\ Z^N_{\sigma}[\varrho]:= \int_{(\R^d)^N}\exp\left(-\frac{N}{\sigma} \Bcal_{U_m}(K_\e\ast\mu_{\x}^N||K_\e\ast\varrho)\right)\;d\varrho^{\otimes N}(\x).
\end{split}
\end{equation}
Indeed, straightforward calculations verify that the functional \eqref{def:GME0} coincides with a relative entropy, up to a normalization constant:
\begin{equation}\label{eq:HFQ;GME}
    \sigma\H^N(F_t^N||Q^N_{\sigma}[\varrho_t])- \frac{\sigma}{N}\log Z_{\sigma}^N[\varrho_t]= 
    \int_{(\R^d)^N}\Bcal_{U_m}(K_\e\ast\mu_{\x}^N||K_\e\ast\varrho_t)\;dF_t^N(\x) + \sigma \H^N(F_t^N||\varrho_t^{\otimes N}).
\end{equation}
This interpretation clarifies a broader connection to the relative entropy method due to Yau~\cite{Yau91}, and we may expect
\begin{equation}\label{def:HFtQt}
    \H^N(F_t^N||Q^N_{\sigma}[\varrho_t])
\end{equation}
to be a conceptually natural and physically meaningful quantity to use for the Gronwall argument.

However, for practical reasons, we instead use the functional
\begin{equation}\label{def:Bregmanfunctional}
    \B_{U_m,\e,\sigma}^N(F_t^N||\varrho):=\int_{(\R^d)^N}\Bcal_{U_m}(K_\e\ast\mu_{\x}^N||\varrho_t)\;dF_t^N(\x) + \sigma \H^N(F_t^N||\varrho_t^{\otimes N}).
\end{equation}
This will simplify the calculations and its rigorous justification: first, $\frac{\sigma}{N}\log Z_{\sigma}^N[\varrho_t]$ need not be considered at all, whereas replacing $K_\e\ast \varrho_t$ by $\varrho_t$ reduces the number of convolution commutators. Despite the minor difference with \eqref{eq:modfree;m}, we henceforth refer to \eqref{def:Bregmanfunctional} as the \emph{generalized modulated free energy functional}.

\subsection{Summary of main results}\label{ssec:summary;results}
We now summarize the main results of this paper. For an internal energy density $U$ satisfying our assumptions, and for a given $\e>0$ and $\sigma\geq 0$, we define the generalized modulated free energy functional $\B_{U,\e,\sigma}^{N}:\P_2((\R^d)^N)\times\P_2((\R^d)^N)\rightarrow [0,+\infty]$ as
\begin{equation}\label{def:GMFE}
    \B_{U_m,\e,\sigma}^N(F^N||\varrho^{\otimes N}):= \int_{(\R^d)^N}\int_{\R^d} B_{U_m}(K_\e\ast\mu_{\x}^N(y);\rho(y))\;dy\;dF^N(\x) + \sigma \H^N(F^N||\varrho^{\otimes N}).
\end{equation}
Throughout this summary, $F_{\bdot}^N:[0,T]\rightarrow\P_2((\R^d)^N)$ is the solution of  \eqref{eq:Ft;darcyflow} with initial trace $F_0^N\in\P_2((\R^d)^N)$ and $\varrho_{\bdot}:[0,T]\rightarrow\P_2(\R^d)$ is the  solution of  \eqref{eq:rhot;darcyflow} with initial trace $\varrho_0\in\P_2(\R^d)$.
\medskip

\subsubsection{Dissipation estimates for the generalized modulated free energy}\label{sssec:summary;dissipation}
Our first main result (Theorem~\ref{thm:ddtBUeN}) provides the dissipation estimate for $\B_{U,\e,\sigma}^{N}$, that is at the heart of the main argument of this paper. 
 For simplicity, we will state the weaker bound which will be sufficient for our purposes; see the theorem statement for the precise estimate.

For fixed $\sigma>0$, assuming that the reference solution $\varrho_{\bdot}$ satisfies the regularity condition
\begin{equation}\label{cond:Hesscond;summary}
    \sup_{t\in[0,T]}(\|D^2 p_{\varrho_t}\|_{L^\infty}+ \|D^2 U'(\rho_t)\|_{L^\infty} <+\infty,
\end{equation}
Theorem~\ref{thm:ddtBUeN} proves the existence of a constant $C_T$ independent of $F_{\bdot}$ such that  %besides through its initial law such that
\begin{equation}\label{eq:GMEdissipation;summary}
\begin{split}
    &\B_{U,\e,\sigma}^N(F_T^N||\varrho_T^{\otimes N})-\B_{U,\e,\sigma}^N(F_0^N||\varrho_0)
    \leq \|(\Delta p_{\varrho_t})_+\|_{L^\infty}\int_0^T \B_{P,\e,\sigma}^N(F_t^N||\varrho_t^{\otimes N})\;dt
    \\ &+ C_T \e \left(1+\int_0^T \|\nabla U'(\rho_t)\|_{L^\infty}\;dt + \sqrt{[\Ent^N(F_0)]_+}+ (N\e^{d+2})^{-1/2}\right),
\end{split}
\end{equation}
where $P$ is the osmotic pressure~\eqref{def:P} corresponding to $U$ and is assumed convex in the statement above. Observe that, in terms of $N,\e$, the right-hand side is of order $O(\e+(N\e^d)^{-1/2})$, which imposes the moderately interacting scale \eqref{eq:MIregime}.

In light of \eqref{eq:GMEdissipation;summary}, we can derive a Gronwall estimate for $\B_{U,\e,\sigma}^N$ once $B_P$ is controlled by a multiple of $B_U$. For power-type energies $U_m(s)=s^m/(m-1)$ with $m>1$, this can be easily verified; see Remark~\ref{rmk:pme;generalization} for further discussions.

\subsubsection{Convergence with positive viscosity and finite exponent}\label{sssec:summary;vPME}
We now go back to the specific internal energy $U_m$ with $m\in [2,\infty)$ and $\sigma>0$ to apply the dissipation estimates from Theorem~\ref{thm:ddtBUeN}. In this case the  osmotic pressure $P_m$ is a multiple of $U_m$, allowing straightforward control of $B_{P_m}$ by $B_{U_m}$ (see Remark~\ref{rmk:pme;generalization} for the consideration of more general $U$).  We additionally assume $\nabla V\in C^{1,\alpha}$, to simplify the  regularity proof of  the reference solution $\varrho_{\bdot}^{m,\sigma}=\varrho_{\cdot}$.

The second main result (Theorem~\ref{thm:vPME;Rd}) establishes convergence of $F_{\bdot}^N$ to $(\varrho_{\bdot}^{m,\sigma})^{\otimes N}$ with common initial data -- i.e. $F_0^N:=\varrho_0^{\otimes N}$ -- where $\varrho_0\in\P_2^r(\R^d)\cap D(\Ent)$ further satisfies the regularity assumptions
\begin{equation}\label{eq:Hesscond;rho0;summary}
    \rho_0 >0 \text{ and } \nabla\log\rho_0\in C^{1,\alpha}(\R^d) \text{ for some } \alpha>0.
\end{equation}
Then, for any moderately interacting scale \eqref{eq:MIregime}, %between $\e=\e_N$ and $N$,
%\[N\e_N^d\rightarrow +\infty \text{ and } \e_N\rightarrow 0 \text{ as } N\rightarrow+\infty,\]
the convergence can be quantified in terms of the generalized modulated free energy: there exists a constant $C_T$ depending on $T,m,\sigma,\varrho_0$ such that
\begin{equation}\label{eq:GME;vPMEbd;summary}
    \sup_{t\leq T} \B_{U_m,\e_N,\sigma}^N(F_t^N||\varrho_t^{\sigma,m})\leq C_T(\e_N+(N\e_N^d)^{-1/2}),
\end{equation}
which is used to deduce
\begin{equation}\label{eq:dBL;vPME;summary}
    \sup_{t\leq T}\int_{(\R^d)^N} d_{\bl}(\mu_{\x}^N,\varrho_t^{\sigma,m})\;dF_t^N(\x) \rightarrow 0 \text{ as } N\rightarrow +\infty.
\end{equation}
In particular, \eqref{eq:dBL;vPME;summary} implies that $F_t^N$ is {\it $\varrho_t$-chaotic} for every $t\geq 0$.

To the best of authors' knowledge, this provides the first rigorous passage from the interacting particle system \eqref{eq:N-particle;Um} to the viscous porous medium equation for $m>2$ under any algebraic scaling between the number of particles $N$ and interaction length $\e$. As mentioned before, it is known that the scaling $N\e^d\to\infty$ is optimal when $m=2$, due to   Butta and Lebowitz~\cite{ButtaLebowitz99}.

\subsubsection{Convergence with varying viscosity and exponent}\label{sssec:summary;PME}

Finally, we apply Theorem~\ref{thm:vPME;Rd} for a carefully chosen sequences of  $(\sigma_N)_{N\in\N}$, $(m_N)_{N\in\N}$, and initial data $(\varrho_{0,N})_{N\in\N}$, to obtain convergence of the empirical measure  to the solution $\varrho_{\bdot}^{\sigma_\ast,m_\ast}$ with arbitrary $\sigma_\ast\geq 0$, $m_\ast\in[2,+\infty]$, and initial data $\varrho_0\in \P_2^r(\R^d)\cap D(\U_{m_\ast}+\sigma_\ast\Ent)$. Let us mention that in particular this covers any compactly supported and bounded initial density $\rho_0$.  In the case $m_\ast=+\infty$, the limiting equation is understood as the density-constrained equation~\eqref{eq:rho;minfty}. 

Under the conditions specified above, Theorem~\ref{thm:PME;Rd} states that
\begin{equation}\label{eq:dBL;PME;summary}
    \sup_{t\leq T}\int_{(\R^d)^N} d_{\bl}(\mu_{\x}^N,\varrho_t^{\sigma_\ast,m_\ast})\;dF_t^N(\x) \rightarrow 0 \text{ as } N\rightarrow +\infty.
\end{equation}
For finite $m> 2$, this provides the first particle system approximation for the (viscous) porous medium equation in the continuous state space under any algebraic scaling between $N$ and $\e$; in fact, even in the case $m=2$,  our result seems to be the first to address compactly supported initial data for the limiting equation under any algebraic scaling.

In particular, in the case $m_\ast =+\infty$, our result  provides the first particle system approximation on a continuous state space for the compactly supported density evolution of the Hele-Shaw flow, in space dimension larger than $1$, in the likely optimal scale of $N\e^d\to \infty$.

\subsection{Literature}\label{ssec:literature}

\subsubsection{Porous medium and related equations}\label{sssec:lit;PME}

\eqref{eq:PME} is a classical example of degenerate diffusion equation: see  Vazquez's book \cite{Vazquez07} for the development of the theory on the problem. The interpretation of the porous medium equation as a Wasserstein gradient flow is due to Otto~\cite{Otto01}, where McCann~\cite{McCann97} observed the geodesic convexity of the corresponding internal energy functionals.
    
The study of the $m=+\infty$ equation \eqref{eq:rho;minfty} is also classical: see e.g. \cite{CF87}, \cite{elliott1986mesa}. Besides its connection to the fluid flows \cite{DongGancedoNguyen2023},\cite{GilQuiros2001}, \cite{Kim2003},  the problem \eqref{eq:rho;minfty} has rekindled a surge of recent interest, with the context of crowd motion   \cite{MauryRoudneffChupinSantambrogio2010}, \cite{MauryVenel2011} and tumor growth  \cite{PQV14}, \cite{PerthameVauchelet2015}, where the latter typically involves a source term that we do not handle in this paper.

\subsubsection{Relative entropy and modulated energy methods}\label{sssec:lit;MFL}
The study of rigorous derivation of macroscopic equations from microscopic systems of interacting particles is an active field of study with a vast history. We limit the discussion to the approaches directly relevant to this paper, namely the modulated (free) energy and the relative entropy methods, and refer readers to the classic monograph of Sznitman~\cite{Sznitman91} and recent reviews by Chaintron and Diez~\cite{ChaintronDiez2022a,ChaintronDiez2022b} for a broader context.

The modulated energy method in the context of mean-field limits was introduced by Serfaty~\cite{Serfaty2017} (see also ~\cite{DuerinckxSerfaty2018} and \cite{Brenier2000}), and was further developed the approach for particle systems interacting via Coulomb potential~\cite{Serfaty2020}.  Subsequently, the method was developed for Riesz-type flows~\cite{NguyenRosenzweigSerfaty2022,RosenzweigSerfaty2023, RosenzweigSerfaty2025,ChodronDeCourcelRosenzweigSerfaty2025,ChodronDeCourcelRosenzweigSerfaty2025Attractive}. See~\cite{Rosenzweig2020PointVortex, RosenzweigSerfaty2025Lake} for the application to other equations, as well as ~\cite{RosenzweigSerfaty2026Commutators,HessChildsRosenzweigSerfaty2025Sharp,HessChildsRosenzweigSerfaty2026Regularity} for refinements of the key commutator estimates.

The relative entropy method for mean-field limits of interacting particle systems by Jabin and Wang~\cite{JabinWang2016, jabin2018quantitative} for interaction kernels in $L^\infty$ and $\dot W^{-1,\infty}$, respectively; see also \cite{BreschJabin2018} for its use in the context of global existence for the compressible Navier--Stokes equation. Subsequently, combining the modulated energy and relative entropy methods, Bresch, Jabin, and Wang~\cite{BreschJabinWang2019, BreschJabinWang2020, BreschJabinWang2023} introduced the modulated free energy method. 
As discussed in Section~\ref{sssec:summary;ideas}, the modulated free energy method is related to the relative entropy approach due to Yau~\cite{Yau91}, which is highly influential in statistical mechanics and hydrodynamic limits; for broader discussions, see~\cite[Chapter 6]{KipnisLandim99}. Let us also mention~\cite{ButtaLebowitz99} which adapts the relative entropy approach to approximate nonlinear diffusions under short-range interaction regime.

\subsubsection{Particle-system and nonlocal approximations of nonlinear diffusions}\label{sssec:lit;PMEparticle;cts}
The quadratic case $m=2$ has been the most actively studied  since the pioneering work of Oelschl\"{a}ger~\cite{Oelschlager85}. Here the model \eqref{eq:N-particle;Um} with $\sigma>0$ was proposed, and convergence to \eqref{eq:PME} was established under the scaling $N\e_N^{d+2}\gg 1$; see also \cite{Philipowski2007,{ChenHolzingerHuo25}}.   
For $m=2$ and $\sigma=0$, Oelschl\"{a}ger~\cite{Oelschlager90JDE}  established the convergence in the full moderately interacting regime $N\e_N^d\gg 1$, assuming suitable regularity of the reference solution, which in particular requires the initial data to be positive.
The quantitative rates, while not explicitly stated, can be easily derived from the estimates under mild regularity assumption on the initial data. In $d=1$ the recent work \cite{McSwiggenSerfaty2026} study particle systems interacting via critical or hypersingular Riesz kernels;
here the exponent of the Riesz kernel determines the nature of the interaction.

For $m\neq 2$, available results are scarce in general dimensions.   \cite{FigalliPhilipowski2008} %generalized the argument via couplings to $m>1$, and 
established convergence for $m>1$ under the scaling $(\log N)\e^{4+2d(m-1)}\gg 1$, and more recently  \cite{CarrilloEspositoWu2024} established convergence for $(\log N)\e^{2+d(m-1)}\gg 1$, for a broad class nonlinear diffusions including all exponents $m>1$.  For the discrete-time JKO scheme, \cite{DengGangboWang26} shows convergence  in the full moderately interaction regime, $N\e^d\gg 1$. In $d=1$ where the kernel geometry is simple and particle locations are ordered,  \cite{KimMelletWu2024} established convergence for the hard congestion model ($m=+\infty$) under the short-range interaction scaling $N\e_N^d=O(1)$.

Study of the nonlocal approximations \eqref{eq:nonlocaleq;summary} to \eqref{eq:PME} as $\e\to 0$, without necessarily considering particle solutions, is also an active field of research. For $m=2$ was \cite{LionsMasGallic01,BurgerEsposito2023} analyzed the convergence, where later works established quantitative rates in $\e$: see \cite{CarrilloElbarFronzoniSkrzeczkowski2026, CarrilloGwiazdaSkrzeczkowski2026} for $d=1$, and \cite{AmassadZhou2025} for general dimensions. Let us also mention other nonlocal approximations of nonlinear diffusions: the blob method \cite{CarrilloCraigPatacchini2019} with computationally desirable properties, and approximation by convex duality \cite{CraigJacobsTuranova2025}, which allows for the hard congestion limit $m=+\infty$.

On the periodic lattice, rigorous convergence results of various lattice gas dynamics to nonlinear diffusions and free-boundary problems are available. For the porous medium equation, Gess and Heydecker~\cite{GessHeydekcer25} established the large deviations principle for zero-range processes to the porous medium equations at the scaling $N\e^{d+2}\gg 1$ (where $\e$ translates to the lattice spacing), which was improved by the same authors~\cite{GessHeydecker26} to $N\e^d\gg 1$. See also \cite{Inoue91,EkhausSeppalainen96,FengIscoeSeppalainen96,FengIscoeSeppalainen97} for convergence of other microscopic models to the porous medium equation.

\subsection{Organization}\label{sssec:summary;organization}
The remainder of this manuscript is organized as follows. Section~\ref{sec:prelim;WGF} provides brief preliminaries on gradient flows in the Wasserstein space. In Section~\ref{sec:Bregman}, we discuss the Bregman divergence and its relationship to gradient flows. Section~\ref{sec:particle;GF} begins the study of the interacting particle system by analyzing its gradient flow structure and deriving useful energy estimates. Section~\ref{sec:BuEN} builds on these results to establish our main dissipation estimate for the generalized modulated free energy, Theorem~\ref{thm:ddtBUeN}. Finally, Section~\ref{sec:PME} establishes the rigorous convergence results for the viscous porous medium equation with drift (Theorem~\ref{thm:vPME;Rd}) and (viscous) porous medium equation and its stiff limit with drift (Theorem~\ref{thm:PME;Rd}).

\section{Preliminaries on gradient flows in the Wasserstein space}\label{sec:prelim;WGF}

We begin with preliminaries on gradient flows in the Wasserstein space. While the gradient flow structure of the equations \eqref{eq:Ft;darcyflow} and \eqref{eq:rhot;darcyflow} will be useful throughout this paper, it is not central to the main arguments in this work. Thus, we keep the exposition brief, often referring to definitions and results in classic texts.

Let $\Omega=\R^d$ or $(\R^d)^N$. We write $W_2(\cdot,\cdot):\P_2(\Omega)\times\P_2(\Omega)\rightarrow [0,+\infty)$ to denote the $2$-Wasserstein distance (see \cite[Section 7.1]{AGS} for the definition), and write $(\P_2(\Omega),W_2)$ to refer to the $W_2$ space of probability measures. 
 On $(\R^d)^N$, we will use the suitably normalized distance $W_{2,N}$; see \eqref{def:W2N} in Section~\ref{sec:particle;GF}.

Given an interval $I\subset [0,+\infty)$ and $p\in[1,+\infty]$, we write $AC^p(I;\P_2(\Omega))$ (resp. $AC_{loc}^p(I;\P_2(\Omega))$), abbreviated to $AC(I;\P_2(\Omega)$ (resp. $AC_{loc}(I;\P_2(\Omega))$) when $p=1$, for the space of $p$-absolutely continuous curves (resp. locally $p$-absolutely continuous curves) in $\P_2(\Omega)$; see \cite[Definition 1.1.1]{AGS} for the definition in general metric spaces. We note that $(\P_2(\Omega),W_2)$ is a geodesic space~(see \cite{McCann97} and \cite[Theorem 7.2.2]{AGS}), and by a geodesic we always mean the constant-speed geodesic in $AC([0,1];\P_2(\Omega))$. The notion of generalized geodesics ~\cite[Definition 9.2.2]{AGS} is crucial for the strongest results on gradient flows in the Wasserstein space. 

Given a functional $\F:\P_2(\Omega)\rightarrow (-\infty,+\infty]$, we write $D(\F)$ to denote its domain, namely
\begin{equation}\label{def:D(F)}
    D(\F):=\{\mu\in\P_2(\Omega):\;\F(\mu)<+\infty\}.
\end{equation}
Given $\lambda\in\R$, we say $\F$ is {\it $\lambda$-geodesically convex } if, for any $\mu,\nu\in\P_2(\Omega)$ and a geodesic $\mu_{\bdot}$ from $\mu$ to $\nu$ (in the sense that $\mu_0=\mu$ and $\mu_1=\nu$),
\begin{equation}\label{def:lambda-geo-cvx}
    \F(\mu_t)\leq (1-t)\F(\mu)+ t \F(\nu) - \frac{\lambda t(1-t)}{2}W_2^2(\mu,\nu) \text{ for all } t\in[0,1].
\end{equation}
We say $\F$ is {\it $\lambda$-convex along generalized geodesics } if \eqref{def:lambda-geo-cvx} holds for every generalized geodesic $\mu_{\bdot}$ between $\mu,\nu$,   with $W_2$ replaced by the transport cost with suitable base point; see~\cite[Section 9.2]{AGS}.
We say $\F$ is semiconvex along geodesics (resp. generalized geodesics) if it is $\lambda$-convex along geodesics (resp. generalized geodesics) for some $\lambda\in\R$.

By \cite[Theorem 10.4.13]{AGS}, the minimal subdifferential (for definition, see \cite[Lemma 10.1.5]{AGS})) of all functional that appear in this paper are represented by the gradient of their first variation. Thus, we will avoid the abstract subdifferential and instead use the first variation notation throughout this paper to refer to the minimal subdifferential. In particular, the metric slope of $\F$ at $\mu$
\begin{equation}\label{def:slope}
    |\partial\F|(\mu):=\limsup_{\nu\rightarrow \mu}\frac{[\F(\mu)-\F(\nu)]_+}{W_2(\mu,\nu)}
\end{equation}
satisfies
\begin{equation}\label{eq:slope=L2norm}
    |\partial\F|(\mu)=\norm{\nabla\frac{\delta\F}{\delta\mu}[\mu]}_{L^2(\mu)}.
\end{equation}
As the slope itself could be understood as a functional, we use $D(|\partial\F|)$ to denote the domain of the slope, in the sense of \eqref{def:D(F)}.

Given a functional $\mathcal{F}$ that is semiconvex along generalized geodesics, by \cite[Theorem 11.2.1]{AGS}, its gradient flow $\mu_{\bdot}\in AC_{loc}^2((0,+\infty);\P_2(\Omega))$ exists and satisfies, in the distributional sense, 
\begin{equation}\label{def:conteq;GF}
    \partial_t\mu_t=\nabla\cdot\left(\mu_t\nabla\frac{\delta\F}{\delta\mu}[\mu_t]\right) \text{ in } (0,+\infty)\times\Omega;
\end{equation}
here, $\nabla$ is the gradient in $\Omega$. In particular, as $W_2$ induces a stronger topology than the narrow topology, initial data $\mu_0$ is attained in the narrow trace sense.

We conclude this section with two technical lemmas that will be useful in justifying energy dissipation over curves of probability measures. The following result is due to Ambrosio, Gigli, and Savar\'{e}~\cite[Lemma 8.1.2]{AGS}, simplified to our setting.
\begin{lemma}\label{lem:conteq;chainrule}
    Let $\mu_{\bdot}\in AC([0,T];\P_2(\Omega))$, satisfying the continuity equation
    \begin{equation}\label{eq:conteq}
        \partial_t\mu_t+\nabla\cdot(v_t \mu_t)=0 \text{ in } (0,T)\times\Omega
    \end{equation}
    in the sense of distributions, with the Borel vector field $v_{\bdot}:(0,T)\times\Omega\rightarrow\R^d$ satisfying
    \begin{equation}\label{eq:vt_integral}
        \int_0^T \int_{\Omega} |v_t|\;d\mu_t\,dt<+\infty.
    \end{equation}
    Then, for any $\varphi\in C_c^1([0,T]\times\Omega)$,
    \begin{equation}
        \int_{\Omega}\varphi(T,\cdot)\;d\mu_T-\int_{\Omega}\varphi(0,\cdot)\;d\mu_0=\int_0^T \int_{\Omega} (\partial_t\varphi + \nabla\varphi\cdot v_t)\;d\mu_t\,dt.
    \end{equation}
\end{lemma}

While Lemma~\ref{lem:conteq;chainrule} can be used to compute dissipations of functionals of the type $\mu\mapsto \int_{\Omega} V_t\;d\mu$ given sufficient regularity of $(t,x)\mapsto V_t(x)$, internal energy functional are generally nonlinear in the measure. Thus, we will make use of the chain rule in the Wasserstein space due to Ambrosio, Gigli, and Savar\'{e}~\cite[Section 10.1.2. E]{AGS}; the statement has been simplified for our purposes.
\begin{lemma}[Chain rule in the Wasserstein space]\label{lem:W2chainrule}
    Let $\E,\F:\P_2(\Omega)\rightarrow (-\infty,+\infty]$ be proper, lower semicontinuous with respect to $W_2$ and semiconvex along generalized geodesics satisfying $D(|\partial\E|),D(|\partial\F|)\subset\P_2^r(\Omega)$.
    
    Suppose $\mu_{\bdot}\in AC^2_{loc}([0,+\infty),\P_2(\Omega))$ is a gradient flow of $\E$ with respect to the Wasserstein metric with $\mu_0\in D(\F)$ satisfying, for fixed $T>0$
    \begin{equation}\label{cond:dF2;integrable}
        \mu_t\in D(|\partial\F|) \text{ for a.e. } t\in[0,T] \text{ and } \int_0^T|\partial\F|^2(\mu_t)\;dt<+\infty.
    \end{equation}
    Then
    \begin{equation}\label{eq:W2chainrule}
        \F(\mu_T)-\F(\mu_0)=-\int_0^T\int_{\Omega}\nabla\frac{\delta\F}{\delta\mu}(\mu_t)\cdot \nabla\frac{\delta\E}{\delta\mu}(\mu_t)\;d\mu_t\;dt.
    \end{equation}
\end{lemma}

\section{Bregman divergence and gradient flows}\label{sec:Bregman}
In this section, we study basic properties of the Bregman divergence, and clarify its the relationship with energy functionals and associated gradient flows.

The main result of this section is Proposition~\ref{prop:ddtBregman}, which yields a surprisingly clean dissipation identity for
%the spatial integral of 
the integrated Bregman divergence of gradient flows.
While this result is not directly used, it reveals the core dissipation structure behind main claims of this paper; indeed, the estimates on the dissipation of the generalized modulated free energy, Proposition~\ref{prop:ddtEUN}, are obtained by a perturbation of the argument in Proposition~\ref{prop:ddtBregman}.

This section is organized as follows. In Section~\ref{ssec:DuDP} we define the Bregman divergence, discuss its basic properties, and establish an integration by parts formula involving the Bregman divergence of the osmotic pressure, Lemma~\ref{lem:BP:IBP}, which we will use throughout this paper. Then, in Section~\ref{ssec:DUdissipation} we establish the dissipation estimate, Proposition~\ref{prop:ddtBregman}. 

\subsection{Bregman divergence and an integration by parts formula}\label{ssec:DuDP}
Let $U$ be an energy density satisfying Assumption~\ref{ass:McCann}; let us remind that the main examples are $U_m(s)=\frac{s^m}{m-1}$ for $m\geq 2$.

Consider the {\it Bregman divergence } $B_U:[0,+\infty)\times[0,+\infty)\rightarrow [0,+\infty)$ induced by $U$,
\begin{equation}\label{def:BU}
B_U(s;r):=U(s)-U(r)-U'(r)(s-r);
\end{equation}
observe that $B_U$ is linear in $U$.  Note that convexity of $U$ implies that $B_U$ is nonnegative, and if $U$ is strictly convex, $B_U(s;r)=0$ if and only if $s=r$. We leave a short remark deriving convexity of $U$ from Assumption~\ref{ass:McCann}.

\begin{remark}\label{rmk:McCann;Ucvx}
Note that, if $U$ satisfies Assumption~\ref{ass:McCann} (iii), the osmotic pressure $P$~\eqref{def:P} is nonnegative, and $U$ is convex. Indeed, as $r\mapsto \frac{U(r)}{r}$ is nondecreasing,
\begin{align*}
    0\leq \frac{d}{dr}\frac{U(r)}{r}=\frac{rU'(r)-U(r)}{r^2}=\frac{P(r)}{r^2}.
\end{align*}
Hence by continuity of $P$, we deduce that $P\geq 0$ on $[0,+\infty)$. Moreover, differentiating the function $s\mapsto s^d U(s^{-d})$ twice its convexity implies, writing in the variable $r=s^{-d}$, 
\[dr^2U''(r)=dr P'(r)\geq (d-1)P(r),\]
hence by the nonnegativity of the osmotic pressure, we deduce that $U$ itself is convex.
\end{remark}

Let $P(s)=sU'(s)-U(s)$ be the osmotic pressure~\eqref{def:P} corresponding to $U$, and note
\begin{equation}\label{eq:DU;UP}
    B_U(s;r)=U(s)-s U'(r)+ P(r).
\end{equation}

Moreover, noting $P'(r)=rU''(r)$, the corresponding Bregman divergence $B_P$ is given by
\begin{align*}
    B_P(s;r)= &P(s)-P(r)-P'(r)(s-r) = (s U'(s)-r U'(r))-(U(s)-U(r))- rU''(r)(s-r) \\
    =& s(U'(h)- U'(r)) - rU''(r)(s-r) - (U(s)-U(r))- U'(r)(s-r).
\end{align*}
Thus,
\begin{equation}\label{eq:DU=-DP}
    B_P(s;r) = s(U'(s)- U'(r)) - rU''(r)(s-r)- B_U(s;r).
\end{equation}

From \eqref{eq:DU=-DP}, direct calculations readily verify that, if $U\in C^3$ and $h,g:\R^d\rightarrow[0,+\infty)$ are sufficiently regular,
\begin{equation}\label{eq:gradDP;pw}
    \nabla B_{P}(h;g)=h(\nabla U'(h)-\nabla U'(g))-g\nabla( U''(g)(h-g)).
\end{equation}
The following lemma establishes the identity \eqref{eq:gradDP;pw} in a weak form.

\begin{lemma}\label{lem:BP:IBP}
Given $U\in C^2([0,+\infty))$. Let $h,g\in C^1(\R^d;[0,+\infty))$ satisfy
\begin{equation}\label{cond:IBP;DUL1}
    B_U(h;g)\in L^1(\R^d).
\end{equation}
Then, for any globally Lipschitz vector field $v\in C^1_{loc}(\R^d;\R^d)$,
\begin{equation}\label{eq:DP;U,IP}
    \int_{\R^d} (\nabla\cdot v) B_P(h;g) \;dx = \int_{\R^d} \nabla\cdot(v h) (U'(h)-U'(g)) \;dx- \int_{\R^d} \nabla\cdot(v g) (U''(g)(h-g))\;dx,
\end{equation}
whenever all the integrals are well-defined.
\end{lemma}

\begin{proof}
We first establish the pointwise identity
\begin{equation}\label{eq:DP;U;pw}
    \nabla\cdot (v B_U(h;g))=\nabla\cdot(vh)(U'(h)-U'(g))-\nabla\cdot(vg) U''(g)(h-g)-(\nabla\cdot v)B_P(h;g).
\end{equation}
Once \eqref{eq:DP;U;pw} is justified, the integrated identity \eqref{eq:DP;U,IP} follows once we justify that the integral of the left-hand side over $\R^d$ vanishes.

By the product rule,
\begin{align*}
    \nabla\cdot( v B_U(h;g))=& (\nabla\cdot v) B_U(h,g) + (v\cdot\nabla h)\partial_s B_U(h;g) + (v\cdot\nabla g) \partial_r B_U(h;g)
    \\ =& (\nabla\cdot v) B_U(h,g) + \nabla\cdot (v h) \partial_s B_U(h;g) +  \nabla\cdot(vg) \partial_r B_U(h;g) \\
    &- (\nabla\cdot v)[h\partial_s B_U(h;g)+ g\partial_r B_U(h;g)].
\end{align*}
Noting
\begin{equation}\label{eq:dsDU,drdU}
    \partial_s B_U(s;r)= U'(s)-U'(r),\quad \partial_r B_U(s;r)= -U''(r)(s-r),
\end{equation}
we have
 \[(\nabla\cdot v) B_U(h,g)- (\nabla\cdot v)[h\partial_s B_U(h;g)+ g\partial_r B_U(h;g)]=-(\nabla\cdot v) B_P(h;g).\]
Hence, \eqref{eq:DP;U;pw} follows.

It remains to show that the integral of $\nabla\cdot(v B_U(h,g))$ over $\R^d$ vanishes. To this end, let $\chi_R$ be a smooth cutoff function constant on $\overline B(0,R)$ and supported on $\overline B(0,2R)$. Integrating the pointwise inequality with respect to $\int_{\R^d}\chi_R\;dx$, it suffices to show
\begin{equation}\label{eq:cutoffint;DU}
    \lim_{R\rightarrow\infty} \int_{\R^d} \nabla\chi_R \cdot v B_U(h;g)\;dx=0,
\end{equation}
which readily follows, under the assumptions that $B_U(h;g)\in L^1(\R^d)$, as this implies
\begin{align*}
    \left|\int_{\R^d} \nabla\chi_R \cdot v B_U(h;g)\;dx\right| \leq& \left|\int_{\R^d} |\nabla\chi_R||v(0)+|v|_{\lip}|x|) B_U(h;g)\;dx\right|
    \\ \leq& C\left(\frac{|v(0)|}{R}+|v|_{\lip}\right) \int_{\{R\leq |x|\leq 2R\}} B_U(h;g)\;dx \rightarrow 0 \text{ as } R\rightarrow\infty.
\end{align*}
\end{proof}

\subsection{Bregman divergence and gradient flows}\label{ssec:DUdissipation}
Let $\E:\P_2(\R^d)\rightarrow (-\infty,+\infty]$ be given by
\begin{equation}\label{def:U+V}
    \E(\mu):= \U(\mu) + \V(\mu),
\end{equation}
where $\U:\P_2(\R^d)\rightarrow [0,+\infty]$ is the internal energy 
\begin{equation}\label{def:Ucal}
\begin{split}
    \U(\mu):=
    \begin{cases}
        \int_{\R^d} U\left(h(x)\right)\;dx &\text{ if } \mu=h\Leb^{d},\\
        +\infty &\text{ otherwise. }
    \end{cases}
\end{split}
\end{equation}
and $\V:\P_2(\R^d)\rightarrow \R$ is the potential energy 
\begin{equation}\label{def:Vcal}
    \V(\mu):=\int_{\R^d} V(x)\;d\mu(x).
\end{equation}
where $V:\R^d\rightarrow\R$, the drift potential, is semiconvex.

In this subsection, we clarify the connections between the Bregman divergence, the energy $\E$, and its gradient flows which solve the continuity equation
\begin{equation}\label{def:GF;CE}
    \partial_t\varrho = \nabla\cdot(\varrho_t\nabla(U'(\rho_t)+V)) \text{ in } (0,\infty)\times\R^d.
\end{equation}

Consider $\mu,\nu\in \P_2(\R^d)\cap D(\E)$; in particular, this implies that $\mu,\nu\in\P_2^r(\R^d)$. We define the \emph{Bregman functional} $\Bcal_U:\P_2^r(\R^d)\times\P_2^r(\R^d)\rightarrow [0,+\infty]$ by
\begin{equation}\label{eq:Bfun;measureBregman}
    \Bcal_U(\mu||\nu)=\E(\mu)-\E(\nu)-\int_{\R^d}\frac{\delta\E}{\delta\mu}[\nu](y)\;d(\mu-\nu)(y).
\end{equation}
Note that, when $\mu(dy)=h(y)\;dy$, 
\begin{align*}
    \frac{\delta\E}{\delta\mu}[\mu](y)= U'(h(y))+V(y).
\end{align*}
Thus, if additionally $\nu(dy)=g(y)\;dy$, 
\begin{align*}
    &\E(\mu)-\E(\nu)-\int_{\R^d}\frac{\delta\E}{\delta\mu}[\nu](y)\;d(\mu-\nu)(y)
    \\ &= \int_{\R^d} (U(h)-U(g))\;dy + \int_{\R^d} V(h-g)\;dy - \int_{\R^d} (U'(g)+V)(h-g)\;dy
    \\ &= \int_{\R^d} U(h)-U(g)-U'(g)(h-g)\;dy = \Bcal_U(\mu||\nu),
\end{align*}
and we conclude that the Bregman functional $\Bcal_U$ admits a simple expression via $B_U$,
\begin{equation}\label{def:BDU}
    \Bcal_U(\mu||\nu)=\int_{\R^d} B_U(h(y);g(y))\;dy ,\text{ where } \mu(dy)=h(y)\;dy \text{ and } \nu(dy)=g(y)\;dy.
\end{equation}

We conclude this section with the dissipation estimates for the Bregman functional over gradient flows of $\E$.
\begin{proposition}\label{prop:ddtBregman}
    Let $U$ satisfy Assumption~\ref{ass:McCann}, and $V\in C_{loc}^{1,1}(\R^d)$, with $\|D^2 V\|_{L^\infty}<+\infty$.
    
    Fix $T>0$, and let $\mu_{\bdot},\nu_{\bdot}\in AC^2([0,T];\P_2(\R^d))$ be the $2$-Wasserstein gradient flows of the energy functional $\E=\U+\V$~\eqref{def:U+V} with respective initial data $\mu_0,\nu_0\in\P_2^r(\R^d)\cap D(\E)$. 

    Moreover, assume $\mu_t=h(t,\cdot)\Leb^d$ and $\nu_t=g(t,\cdot)\Leb^d$, where $h_t=h(t,\cdot)\in C^1(\R^d)$ for a.e. $t\in[0,T]$, and $g\in C^{1,2}([0,T]\times\R^d)$ satisfies
    \begin{equation}\label{cond:vg;Lipschitz}
        \sup_{t\in[0,T]}\|D^2 U'(g)\|_{L^\infty} <+\infty.
    \end{equation}
    
    Then
    \begin{equation}\label{eq:ddtDphi}
    \begin{split}
        \Bcal_U(\mu_T||\nu_T) - \Bcal_U(\mu_0||\nu_0) 
        =& -\int_0^T \int_{\R^d} |\nabla U'(h)-\nabla U'(g)|^2 h\;dx\;dt \\
        &+ \int_0^T\int_{\R^d}(\Delta (U'(g)+ V)) B_{P}(h;g)\;dx\;dt,
    \end{split}
    \end{equation}
    where $P(r)=r U'(r)- U(r)$ is the corresponding osmotic pressure defined in~\eqref{def:P}.
\end{proposition}

\begin{remark}\label{rmk:Bregman}
    Note $\Delta U'(v)$ is precisely the negative of the divergence of the microscopic vector field $\dot x(t)=-\nabla U'(v(t,x))$. Thus, the condition of an upper bound on $\Delta U'(v)$ translates to the lower bound on the divergence of the microscopic vector field, or equivalently, control on the local compression rate.
    For the porous medium equation, given special initial data this local compression rate can be controlled up to (but not across) the interface; see~\cite{DasHamLee01}.  For viscous porous medium equation, this compression rate can be controlled  uniformly in  each finite time horizon.

    We also note that the assumptions on $U$ can be relaxed to include the logarithmic case $U_1(s)=s\log s-s+1$, but we impose stronger assumptions for simplicity.
\end{remark}

\begin{proof}

\emph{Step 1.} (Setup) Recall that, the gradient flows $h,g$ are distributional solutions of the continuity equation \eqref{def:GF;CE}.
    Moreover, as $\U$ satisfies Assumption~\ref{ass:McCann} and $D^2 V$ is uniformly bounded, the energy functional $\E$ in \eqref{def:U+V} is $\lambda$-geodesically convex for some $\lambda\in\R$,
    \begin{equation}\label{eq:h;dissipation}
        \int_0^T \int_{\R^d} h_t |\nabla(U'(h_t)+V)|^2\;dx\;dt = \E(\mu_0)-\E(\mu_T) <+\infty,
    \end{equation}
    and the same holds for $g$. In particular, $(\mu_t)_{t\in[0,T]},(\nu_t)_{t\in[0,T]}\in AC^2([0,T];\P_2(\R^d))$, hence their second moments are uniformly bounded for $t\in[0,T]$. 

    Since additional regularity is assumed for $g$, it is a classical solution of the continuity equation \eqref{def:GF;CE} with the vector field
    \begin{equation}\label{def:vt=g}
        p_{\nu_t}=U'(g_t)+V;
    \end{equation} 
    note that $\nabla p_{\nu_t}$ is uniformly Lipschitz on $[0,T]$ by assumptions on $g$ and $V$.
    
    For simplicity of notation, we introduce 
    \begin{equation}\label{def:Phit}
        \Phi(t):=  \Bcal_U(\mu_t||\nu_t).
    \end{equation}
    By \eqref{eq:DU;UP},
    \begin{equation}\label{eq:Phit;decomp}
        \Phi(t):=\int_{\R^d} B_U(h_t;g_t)\;dx= \U(h_t) - \int_{\R^d} U'(g_t)h_t\;dx+ \int_{\R^d} P(g_t)\;dx;
    \end{equation}
    we will study the time-derivative of each term on the right-hand side separately.

    Firstly, as $\U$ satisfies Assumption~\eqref{ass:McCann}, it is geodesically convex. Along with \eqref{eq:h;dissipation}, the chain rule in the Wasserstein space~\cite[Section 10.1.2, E.]{AGS} can be applied to $\U(h_t)$,  and thus
    \begin{equation}\label{eq:U;W2chain}
        \U(\mu_T)-\U(\mu_0)=-\int_0^T \int_{\R^d} \nabla U'(h_t)\cdot\nabla (U'(h_t)+V) \;d\mu_t\;dt.
    \end{equation}

    Secondly, \eqref{eq:h;dissipation} allows us to apply \cite[Lemma 8.1.2]{AGS}, which states that for any $\varphi\in C_c^1([0,T]\times\R^d)$
    \begin{align*}
        \int_{\R^d}\varphi(T,\cdot) \;d\mu_t - \int_{\R^d} \varphi(0,\cdot) \;d\mu_0 = \int_0^T \int_{\R^d} \left(\partial_t\varphi - \nabla \varphi(t,x)\cdot \nabla(U'(h_t)+ V)\right)\;d\mu_t\;dt.
    \end{align*}
    By the condition \eqref{cond:vg;Lipschitz}, $\nabla U'(g_t)$ is continuous and grows at most linearly as $|x|\rightarrow\infty$. As $h_t$ have (uniformly) bounded second moments, by standard approximation we may take $\varphi(t,x)= U'(g_t)(x)$ in the above equality to yield
    \begin{equation}\label{eq:Ugt;CEchain}
    \begin{split}
        &\int_{\R^d} U'(g_T) d\mu_T - \int_{\R^d} U'(g_0) d\mu_0 \\
        &= \int_0^T \int_{\R^d} \left(U''(g_t)\partial_t g_t - \nabla U'(g_t)\cdot \nabla (U'(h_t)+V)\right)\;d\mu_t\,dt.
    \end{split}
    \end{equation}

    Finally, by the uniform second moment bound of $g_t$ and the regularity assumption \eqref{cond:vg;Lipschitz}on $g$, 
    \begin{align*}
        \frac{d}{dt}\int_{\R^d} P(g_t)\;dx = \int_{\R^d} \frac{d}{dt}\left(g_t U'(g_t)-U(g_t)\right)\;dx = \int_{\R^d} g_t U''(g_t)\partial_t g_t\;dx.
    \end{align*}
    Integrating with respect to time and combining with the time-integrated equalities \eqref{eq:U;W2chain} and \eqref{eq:Ugt;CEchain},
    \begin{equation}\label{eq:PhiT-Phi0;1}
    \begin{split}
        \Phi(T)-\Phi(0) &= -\int_0^T \int_{\R^d} (\nabla U'(h_t)-\nabla U'(g_t))\cdot\nabla(U'(h_t)+V)h_t \;dxdt \\
        &- \int_0^T \int_{\R^d}  U''(g_t)(h_t - g_t) \partial_t g_t \;dxdt
        \\ =& -\int_0^T \int_{\R^d} |\nabla U'(h_t)-\nabla U'(g_t)|^2 h_t\;dxdt - \int_0^T \int_{\R^d} (\nabla U'(h_t)-\nabla U'(g_t))\cdot \nabla p_{\nu_t} h_t \;dxdt 
        \\&-\int_0^T \int_{\R^d}  U''(g_t)(h_t - g_t) \partial_t g_t \;dxdt.
    \end{split}
    \end{equation}

\medskip

\emph{Step 2.}  We reorganize the equality \eqref{eq:PhiT-Phi0;1} in order to apply Lemma~\ref{lem:BP:IBP}. Given \eqref{eq:h;dissipation}, we have
    \begin{align*}
        &\int_0^T \int_{\R^d} |(\nabla U'(h_t)-\nabla U'(g_t))\cdot \nabla p_{\nu_t}| h_t \;dxdt \\
        &\leq \left(\int_0^T \int_{\R^d} |\nabla U(h_t)-\nabla U'(g_t)|^2\;h_t \;dxdt\right)^{1/2} \left(\int_0^T \int_{\R^d} |\nabla p_{\nu_t}|^2\;h_t\;dxdt\right)^{1/2}<+\infty.
    \end{align*}
    Thus, integration by parts yields
    \[- \int_0^T \int_{\R^d} (\nabla U'(h_t)-\nabla U'(g_t))\cdot \nabla p_{\nu_t} h_t \;dxdt = \int_0^T \int_\R^d (U'(h_t)- U'(g_t)) \nabla\cdot(\nabla p_{\nu_t} h)\;dx dt. \]
    Substituting the above and $\partial_t g_t = \nabla\cdot(\nabla p_{\nu_t} g_t)$ into \eqref{eq:PhiT-Phi0;1}, we obtain
    \begin{equation}\label{eq:PhiT-Phi0;2}
    \begin{split}
        &\Phi(T)-\Phi(0)= -\int_0^T \int_{\R^d} |\nabla U'(h_t)-\nabla U'(g_t)|^2 h_t\;dxdt \\
        +& \int_0^T \int_{\R^d} (U'(h_t)-U'(g_t))\cdot \nabla\cdot(\nabla p_{\nu_t} h_t)\;dxdt
        -\int_0^T \int_{\R^d}  U''(g_t)(h_t - g_t) \nabla\cdot(g_t \nabla p_{\nu_t}) \;dxdt.
    \end{split} 
    \end{equation}
    The last integral term is also well-defined. Indeed, as $g$ is uniformly bounded on $[0,T]$ and $\mu_t,\nu_t$ have uniformly (in $t$) bounded second moments,
    \[|U''(g_t)(h_t - g_t) \nabla\cdot(g_t \nabla p_{\nu_t})|\leq C(h_t+g_t) |\nabla\cdot(g_t \nabla p_{\nu_t})| \in L^1([0,T]\times\R^d).\]

    Finally, $B_U(h_t;g_t)\in L^1(\R^d)$ follows immediately from that $g$ is uniformly bounded, and that $\U(\mu_t)\leq \U(\mu_0) + \V(\mu_0)-\V(\mu_t)<+\infty$. Thus we conclude by applying Lemma~\ref{lem:BP:IBP} to the last two integrals of \eqref{eq:PhiT-Phi0;2} at each time. 
\end{proof}

\section{Gradient flow structure of the interacting particle system}\label{sec:particle;GF}
In this section, we analyze the gradient flow structure of the equation
\begin{equation}\label{eq:f:Liouville;U}
    \partial_t F_t^N(\x)=\sum_{i=1}^N \left[\nabla_{x^i}\cdot(F_t^N(\x)((\nabla K_\e\ast U'(h_{\e,\x}^N))(x^i)+\nabla V(x^i)))+\sigma\Delta_{x^i} F_t^N(\x)\right]. %\text{ in } (0,\infty)\times(\R^d)^N.
\end{equation}
Recall~\eqref{def:mux,hex} that given $\x=(x^1,\cdots,x^N)\in(\R^d)^N$,
\[\mu_{\x}^N=\frac1N\sum_{j=1}^N \delta_{x^i} \text{ and } h_{\e,\x}^N= K_\e\ast\mu_{\x}^N;\]
as we will study the equation for each fixed $N\in\N$, we will often omit the superscript throughout this section.
Let $p_{\e,F}^N$ be the $N$-particle pressure defined in \eqref{def:pN}. Note that
\begin{equation}\label{eq:DipeFN}
   \nabla_{x^i} p^N_{\e,F}(\x)=(\nabla K_\e\ast U'(h_{\e,\x}^N))(x^i)+\nabla V(x^i)+\sigma\nabla_{x^i}\log F(\x). 
\end{equation}

We will always interpret the logarithmic gradient of $F=f\Leb^{dN}$ is understood in the distributional sense 
\begin{equation}\label{eq:dlogft}
    \int_{(\R^d)^N} \bphi(\x)\cdot \nabla_{x^i}\log f(\x)\;dF(\x) = -\int_{(\R^d)^N} \nabla_{x^i}\cdot\bphi(\x)\;dF(\x) \text{ for all } \bphi\in C_c^\infty((\R^d)^N;\R^d),
\end{equation}
hence, in the distributional sense, $\nabla_{x^i}\cdot (F\nabla_{x^i}\log f)=\Delta_{x^i} F$. This makes precise the correspondence of \eqref{eq:f:Liouville;U} with the formulation as Darcy flow~\eqref{eq:Ft;darcyflow}.

Let $M_2^N:\P((\R^d)^N)\rightarrow[0,+\infty]$ denote the normalized second moment 
\begin{equation}\label{def:M_2}
    M_2^N(F):= \int_{(\R^d)^N}\frac1N\sum_{i=1}^N |x^i|^2\;dF(\x).
\end{equation}
Let %$\P_2((\R^d)^N)$ be the space of Borel probability measures on $(\R^d)^N$ with bounded second moments, and let 
$W_{2,N}$ be the normalized 2-Wasserstein metric on $\P_2((\R^d)^N)$:
\begin{equation}\label{def:W2N}
    W_{2,N}(F,G) = \frac{1}{\sqrt{N}}W_2(F,G).
\end{equation}

Let $\E_\e^N:\P_2((\R^d)^N)\rightarrow(-\infty,+\infty]$
\begin{equation}\label{def:EeN}
    \E_\e^N(F):=\U_\e^N(F)+\V^N(F)+\sigma\Ent^N(F),
\end{equation}
where $\U_\e^N:\P_2((\R^d)^N)\rightarrow [0,+\infty)$ is the regularized internal energy on $(\R^d)^N$
\begin{equation}\label{def:UeN}
    \U_\e^N(F):= \int_{(\R^d)^N} \int_{\R^d} U(K_\e\ast \mu_{\x}^N(y))\;dy \;dF(\x)  = \int_{(\R^d)^N} \int_{\R^d} U\left(\frac1N\sum_{j=1}^N K_\e(y-x^j)\right)\;dy\;dF(\x),
\end{equation}
$\V^N:\P_2((\R^d)^N)\rightarrow \R$ is the potential energy functional on $(\R^d)^N$
\begin{equation}\label{def:VN}
    \V^N(f) := \int_{(\R^d)^N} \int_{\R^d} V(y)\;d\mu_{\x}^N(y)\;dF(\x)  = \int_{(\R^d)^N} \frac1N\sum_{j=1}^N V(x^j) \;dF(\x),
\end{equation}
and $\Ent^N:\P_2((\R^d)^N)\rightarrow(-\infty,+\infty]$ is the entropy functional on the $N$-fold product space
\begin{equation}\label{def:EntN}
\begin{split}
    \Ent^N(F) = 
    \begin{cases}
        \frac1N\int_{(\R^d)^N} f(\x)\log f(\x) \;d\x &\text{ if } F= f\Leb^{dN},\\
        +\infty &\text{ otherwise.}
    \end{cases}
\end{split}
\end{equation}
we note that, as $U\geq 0$, $D^2 V$ is uniformly bounded, $\E_\e^N$ cannot attain the value $-\infty$ in $\P_2((\R^d)^N)$; see \eqref{eq:FeN;lbd} in the proof of Lemma~\ref{lem:U'hdt}.

Then, formally we can see that the equation \eqref{eq:f:Liouville;U} is the gradient flow of $\E_\e^N$ in the space $\P_2((\R^d)^N)\rightarrow (-\infty,+\infty]$. Indeed,
\begin{equation}\label{eq:firstvar;EeN}
\begin{split}
    \frac{\delta\E_\e^N}{\delta F}[F](\x)=& \frac{\delta\U_\e^N}{\delta F}[F](\x)+\frac{\delta\V^N}{\delta F}[F](\x)+\sigma\frac{\delta\Ent^N}{\delta F}[F](\x)
    \\=& \int_{\R^d} U (h_{\e,\x}^N(y))\;dy + \frac1N\sum_{j=1}^N V^N(x^j) + \frac{\sigma}{N}\log f(\x)=\frac{1}{N}p_{\e,F}^N.
\end{split}
\end{equation}
Thus, formally, the gradient flow of $\E_\e^N$ with respect to %the normalized metric
$W_{2,N}$ is
\begin{equation}\label{eq:EeN-W2N;GF}
    \partial_t F_t = \sum_{i=1}^N \nabla_{x^i}\cdot\left(N F_t \nabla_{x^i}\frac{\delta\E_\e^N}{\delta F}[F_t]\right)
    = \sum_{i=1}^N \nabla_{x^i}\cdot(F_t \nabla_{x_i}p_{\e,F_t}^N),
\end{equation}
which is precisely \eqref{eq:f:Liouville;U}. 

This is in parallel with the following gradient flow structure of the reference equation \eqref{eq:rho;U}.
Let $\U,\V$ be the internal and potential energies defined in \eqref{def:Ucal} and \eqref{def:Vcal} respectively. Let $\Ent:\P_2(\R^d)\rightarrow (-\infty,+\infty]$ be the entropy functional,
\begin{equation}\label{def:Ent}
\begin{split}
    \Ent(\varrho)=
    \begin{cases}
        \int_{\R^d} \rho(x)\log\rho(x)\;dx &\text{ if } \varrho=\rho\Leb^d,\\
        +\infty &\text{otherwise.}
    \end{cases}
\end{split}
\end{equation}
Let $p_{\varrho}=\frac{\delta\E}{\delta\mu}(\varrho)$ be the pressure defined in \eqref{def:p} such that
\begin{equation}\label{def:Dprho}
    \nabla p_{\varrho} = \nabla U'(\rho)+\nabla V + \sigma\nabla\log\rho \text{ where }\varrho=\rho\Leb^d.
\end{equation}
Then the equation 
\begin{equation}\label{eq:rho;U}
    \partial_t\varrho_t = \nabla\cdot(\varrho_t (\nabla V+\nabla U'(\rho_t)))+\sigma\Delta\varrho_t 
    %\text{ in } (0,+\infty)\times\R^d, 
    \text{ where } \varrho_t=\rho_t\Leb^d,
\end{equation}
 can be written as Darcy flow \eqref{eq:rhot;darcyflow} with  $p_{\varrho_t}$,
% \begin{equation}\label{eq:rhot;darcyflow}
%     \partial_t\rho = \nabla\cdot(\rho_t \nabla p_{\varrho_t}) 
% \end{equation}
and is formally a $W_2$-gradient flow of the energy 
\begin{equation}\label{def:E}
    \E(\mu):= \U(\mu)+\V(\mu)+\sigma\Ent(\mu).
\end{equation}

When $V$ is continuous with $D^2 V\in L^\infty$, and $U$ satisfies Assumption~\ref{ass:McCann}, $\V$ and $\U$ (hence $\E$) are convex along generalized geodesics, and thus the gradient flow interpretation of \eqref{eq:rho;U} can be made rigorous by the classical theory of gradient flows due to Ambrosio, Gigli, and Savar\'{e} (see Section~\ref{sec:prelim;WGF}). Similarly, once we verify the convexity of $\E_\e^N$ along $W_{2,N}$-geodesics, the gradient flow interpretation of the equation \eqref{eq:f:Liouville;U} becomes rigorous by the classical theory. 

This section is organized as follows. Section~\ref{ssec:prelim;energy}, we verify the geodesic convexity of $\E_\e^N$ in Proposition~\ref{prop:EeN;geocvx}, then establish the uniqueness and gradient flow structure of the nonlocal equation \eqref{eq:f:Liouville;U}. Then, using the gradient flow structure, Section~\ref{ssec:prelim;dissipation} derive energy estimates,  Lemma~\ref{lem:U'hdt} and Lemma~\ref{lem:Ent^N;dissipation}, which will be useful in later sections.

% We will assume throughout this section that the internal energy potential $U$ satisfies Assumption~\ref{ass:McCann} \fix{check if this is true, and if so, remove from statements}.

\subsection{Gradient flow structure}\label{ssec:prelim;energy}

\begin{proposition}[Geodesic convexity of $\E_\e^N$]\label{prop:EeN;geocvx}
Let $V\in C_{loc}^{1,1}(\R^d)$, with $\|D^2 V\|_{L^\infty}<+\infty$. Let $\e>0$ and $\sigma\geq 0$. Then, each of the energy functionals $\U_\e^N,\V^N,\Ent^N$,  defined in \eqref{def:UeN}-\eqref{def:EntN} are $\lambda$-convex along generalized geodesics in the space $(\P_2((\R^d)^N),W_{2,N})$ for some $\lambda\in\R$. In particular, $\E_\e^N$ is semi-convex along $W_{2,N}$-generalized geodesics.
\end{proposition}

\begin{proof}
Convexity of $\Ent^N$ along generalized geodesics is classical~\cite[Proposition 9.3.9]{AGS}, and so is that of $\V^N$ given uniform bound on $D^2 V$~\cite[Proposition 9.3.2]{AGS}. To verify that $\U_\e^N$ is geodesically convex, note it is a potential energy of the form
\begin{align*}
    \U_\e^N( F)= \int_{(\R^d)^N} \tilde V_\e(\x)\;dF(\x) \text{ with } \tilde V_\e(\x) =  \int_{\R^d} U\left(\frac1N\sum_{j=1}^N K_\e(y-x^j)\right)\;dy.
\end{align*}
Thus by~\cite[Proposition 9.3.2]{AGS} it suffices to show that the Hessian $D^2\tilde V_\e(\x) \succeq \lambda I_{d N}$ for some $\lambda\in\R$. Fix $\bxi=(\xi^1,\cdots,\xi^N)\in(\R^d)^N$. Then direct calculation yields
\begin{align*}
    D^2\tilde V_\e(\x)[\xi,\xi] =& \int_{\R^d} U''(h_{\e,\x}(y))\left(\frac1N\sum_{i=1}^N \nabla K_\e(y-x^i)\cdot\xi^i\right)^2\;dy
    \\&+ \frac1N\sum_{i=1}^N \int_{\R^d} U'(h_{\e,\x}(y))(\xi^i)^T D^2 K_\e(y-x^i)\xi^i\;dy.
\end{align*}
As $U$ is convex, the first term on the right-hand side is nonnegative. Moreover, $0\leq h_{\e,\x}(y)\leq \|K_\e\|_{L^\infty}$, and thus
\begin{align*}
     D^2\tilde V_\e(\x)[\xi,\xi]\geq& \frac1N\sum_{i=1}^N (\xi^i)^T\left(\int_{\R^d} U'(h_{\e,\x}(y)) D^2 K_\e(y-x^i)\;dy\right) \xi^i
     \\ \geq& - \frac1N\left(\|D^2 K_\e\|_{L^1} \sup_{0\leq r\leq \|K_\e\|_{L^\infty}} |U'(r)|\right) |\bxi|^2.
\end{align*}
This verifies the claim.
\end{proof}

\begin{proposition}\label{prop:Fsol;unique}
    Let $U$ satisfy Assumptions ~\ref{ass:McCann} and $V\in C_{loc}^{1,1}(\R^d)$, with $\|D^2 V\|_{L^\infty}<+\infty$. Then for $\sigma\geq 0$
    and $F_0\in \P_2((\R^d)^N)\cap D(\E_\e^N)$, the unique probability measure solution of the equation \eqref{eq:f:Liouville;U}
    with narrow initial trace $F_0$ is the $W_{2,N}$-gradient flow of $\E_\e^N$ defined in \eqref{def:EeN}. Moreover, for any $0<T<+\infty$, $F_{\bdot}\in AC^2([0,T];\P_2((\R^d)^N))$, and satisfies
    \begin{equation}\label{eq:EeN;dissipation}
        \int_0^T \int_{(\R^d)^N}\frac1N\sum_{i=1}^N|\nabla_{x^i}p_{\e,F_t}^N(\x)|^2\;dF_t\;dt = \E_\e^N(F_0)-\E_\e^N(F_T) <+\infty.
    \end{equation}
    In particular,
    \begin{equation}\label{eq:fisherinfo;intbd}
        \sigma\int_0^T \int_{(\R^d)^N} \sum_{i=1}^N |\nabla_{x^i}\log f_t(\x)|^2\;dF_t(\x)\;dt <+\infty.
    \end{equation}
\end{proposition}

\begin{proof}
    Note that $\x\mapsto\nabla K_\e\ast U'(h_{\e,\x})(x^i)+\nabla V(x^i)$ is Lipschitz continuous by assumption, and that $h_{\e,\x}\leq \e^{-d}$. Thus, uniqueness of probability measure solutions in both cases $\sigma=0$ and $\sigma>0$ are immediate from the classical theories of the continuity equation and the Fokker-Planck equation (see~\cite[Theorem 9.4.5]{BKRS2022FPK} for instance), respectively.

     On the other hand, $\E_\e^N$ is $\lambda$-geodesically convex in $\P_2((\R^d)^N)$ by Proposition~\ref{prop:EeN;geocvx}, with its subgradient
     \begin{equation}\label{eq:EeN;subgradient}
         \nabla_{x^i}\frac{\delta\E_\e^N}{\delta F}[F_t](\x)=\frac1N \nabla_{x_i}p_{\e,F_t}^N(\x)=\frac1N\left(\nabla K_\e\ast U'(h_{\e,\x})(x^i)+\nabla V(x^i)+\sigma\nabla_{x^i}\log f_t(\x)\right);
     \end{equation}
     where the logarithmic gradient is understood in the sense of distributions as in \eqref{eq:dlogft} --
     \[\int_{(\R^d)^N} \bphi(\x)\cdot \nabla_{x^i}\log f_t(\x)\;dF_t(\x) = -\int_{(\R^d)^N} \nabla_{x^i}\cdot\bphi(\x)\;dF_t(\x) \text{ for all } \bphi\in C_c^\infty((\R^d)^N;\R^d).\]
     Thus the uniqueness and existence of the gradient flow, \eqref{eq:EeN;dissipation}, and that the gradient flow is a weak solution of \eqref{eq:f:Liouville;U} follow directly from \cite[Theorem 11.2.1]{AGS}.
\end{proof}

\subsection{Preliminary energy estimates}\label{ssec:prelim;dissipation}
In this section, we leverage the gradient flow structure of the equation \eqref{eq:f:Liouville;U} to establish useful preliminary energy estimates over the solutions.

We begin with an upper bound on the mollified $N$-particle internal energy, $\U_\e^N$. 
\begin{lemma}\label{lem:U'hdt}
    Let $U$ satisfy Assumption~\ref{ass:McCann}, $V\in C_{loc}^{1,1}(\R^d)$, with $\|D^2 V\|_{L^\infty}<+\infty$. Let $0\leq \sigma\leq \bar\sigma$ for some $\bar\sigma\geq 0$, and let  $F_{\bdot}$ be the solution of \eqref{eq:f:Liouville;U} with initial data $F_0\in\P_2((\R^d)^N)$ satisfying $\Ent^N(F_0)<+\infty$.
    
    Then, there exist constants $C_0,C_1>0$ only depending on $V$ and $\bar\sigma$ such that
    \begin{equation}\label{eq:UeN;ubd}
        \U_\e^N(F_t) \leq \E_\e^N(F_0)+C_0+C_1 (\E_\e^N(F_0)+ C_0+ 1 +(C_1+1)M_2^N(F_0))e^{(C_1+1)^2 t} \text{ for each }t\geq 0.
    \end{equation}
    In particular, for any  $T>0$, there is a constant $C_T>0$ depending only on $V$ and the upper bounds for $T,\E_\e^N(F_0),M_2^N(F_0),\sigma$ such that
    \begin{equation}\label{eq:U'hdt}
         \sup_{t\in[0,T]}\U_\e^N(F_t) \leq C_T.
    \end{equation}
\end{lemma}

\begin{proof}
    Let $\gamma$ be a standard Gaussian in $\R^d$. As $\H^N(F||\gamma^{\otimes N})\geq 0$, reorganizing yields 
    \begin{equation}\label{eq:Ent^N;lbd}
        \Ent^N(F)\geq -\frac{d}{2}\log(2\pi)-\frac12 M_2^N(F);
    \end{equation}
    By the nonnegativity of $U$ and uniform bound on $D^2 V$, this implies that there exists constants $C_0,C_1>0$ depending only on $V$ and an upper bound on $\sigma\geq 0$ such that
    \begin{equation}\label{eq:FeN;lbd}
        \E_\e^N(F) \geq \U_\e^N(F) - C_0 - C_1 M_2^N(F) \text{ for any } F\in\P((\R^d)^N).
    \end{equation}
    By the Wasserstein chain rule Lemma~\ref{lem:W2chainrule},
    \begin{equation}\label{eq:ddtFeN}
        \E_\e^N(F_t)-\E_\e^N(F_0)=-\int_0^t\int_{(\R^d)^N} \frac1N\sum_{i=1}^N |\nabla_{x^i}p_{\e,F_s}^N(\x)|^2\;dF_s(\x)\;ds \text{ for any }t>0.
    \end{equation}    
    Let $\D(F):= \int_{(\R^d)^N} \frac1N\sum_{i=1}^N|\nabla_{x^i}p_{\e,F}(\x)|^2\;dF(\x)$. Then, by applying Lemma~\ref{lem:W2chainrule} to $M_2$ 
    and applying the Cauchy-Schwarz inequality,
    \begin{equation}\label{eq:ddtM2}
        M_2^N(F_t) \leq M_2^N(F_0)+2\int_0^t \sqrt{\D(F_s) M_2^N(F_s)}\;ds \text{ for any }t>0.
    \end{equation}

    Now, consider the quantity
    \begin{equation}\label{def:A}
        A(F_t):= \E_\e^N(F_t)+ C_0+ 1 +(C_1+1)M_2^N(F_t).
    \end{equation}
    By the lower bound \eqref{eq:FeN;lbd}, we have
    \[A(F_t)\geq 1+ M_2^N(F_t),\]
    whereas \eqref{eq:ddtFeN} and \eqref{eq:ddtM2} leads to
    \begin{align*}
        A(F_t)\leq& A(F_0) -\int_0^t \D(F_s)+2(C_1+1)\sqrt{\D(F_s) M_2^N(F_s)}\;ds \\
        \leq& A(F_0)+ \int_0^t (C_1+1)^2 M_2(F_s)\;ds
         \leq A(F_0)+ \int_0^t (C_1+1)^2 A(F_s)\;ds.
    \end{align*}
    Thus, by the Gronwall lemma,
    \begin{equation}\label{eq:M2Gronwall}
        M_2^N(F_t) \leq A(F_t)\leq A(F_0) e^{(C_1+1)^2 t} \text{ for each } t\geq 0.
    \end{equation}
    In particular, by \eqref{eq:FeN;lbd}
    \begin{align*}
    \U_\e^N(F_t) \leq \E_\e^N(F_0)+C_0+C_1 M_2^N(F_t) \leq \E_\e^N(F_0)+C_0+C_1 A(F_0)e^{(C_1+1)^2 t} \text{ for any } t\geq 0,
    \end{align*}
    which is precisely \eqref{eq:U'hdt}.
\end{proof}

Next, we establish an energy estimate by considering the dissipation of $\Ent^N$ over the solution of \eqref{eq:f:Liouville;U}.
\begin{lemma}\label{lem:Ent^N;dissipation}
   % Suppose $U,V$ satisfies Assumptions~\ref{ass:McCann}-~\ref{ass:V}. 
   Let $U, V$ and  $F_{\bdot}$ be as given in Lemma~\ref{lem:U'hdt}. Additionally, suppose $U$ satisfies Assumption~\ref{ass:U;growth}.
   %the solution of \eqref{eq:f:Liouville;U} with initial data $F_0\in\P_2((\R^d)^N)$ satisfying $\Ent^N(F_0)<+\infty$.
       Then for some $C=C(K,U)>0$ and for any $\sigma>0$
    \begin{equation}\label{eq:Ent^N;dissipation}
        \begin{split}
            &\int_0^T \int_{(\R^d)^N} \left(\int_{\R^d} U''(h_{\e,\x})|\nabla h_{\e,\x}|^2\;dy + \frac{\sigma}{N}\sum_{i=1}^N|\nabla_{x^i} \log f_t|^2\right)\;dF_t(\x)\;dt
            \\&\leq \Ent^N(F_0)-\Ent^N(F_T)+T\|\Delta V\|_{L^\infty} +\frac{C}{N\e^{d+2}}\int_0^T \left(1+\int_{(\R^d)^N} \int_{\R^d} U(h_{\e,\x})\;dy\;dF_t(\x)\right)\;dt.
        \end{split}
    \end{equation}
    In particular, there exists a constant $C_T>0$ depending only on $d,K,U$ and upper bounds on $\sigma,\E_\e^N(F_0),M_2^N(F_0)$ such that
    \begin{equation}\label{eq:Ent^N;dissipation;ubd}
        \begin{split}
            &\int_0^T \int_{(\R^d)^N} \left(\int_{\R^d} U''(h_{\e,\x})|\nabla h_{\e,\x}|^2\;dy + \frac{\sigma}{N}\sum_{i=1}^N|\nabla_{x^i} \log f_t|^2\right)\;dF_t(\x)\;dt
            \\&\leq \Ent^N(F_0)+C_T\left(1+\frac{1}{N\e^{d+2}}\right).
        \end{split}
    \end{equation}
\end{lemma}

\begin{proof} 
As $\Ent^N$ is convex along $W_{2,N}$-geodesics, we may apply Lemma~\ref{lem:W2chainrule} and compute similarly the nonlocal term as in the proof of Proposition~\ref{prop:EeN;geocvx} to deduce
    \begin{align*}
        \Ent^N (F_T)-\Ent^N(F_0)=&\int_0^T\frac1N\sum_{i=1}^N \int_{(\R^d)^N} \nabla_{x^i}\cdot[(\nabla K_\e\ast U'(h_{\e,\x})(x^i)+\nabla V(x^i)]\;dF_t(\x)\;dt
        \\&- \int_0^T\frac{\sigma}{N}\sum_{i=1}^N \int_{(\R^d)^N} |\nabla_{x^i}\log f_t|^2\;dF_t(\x)\;dt
        \\=& - \int_0^T\int_{(\R^d)^N} \int_{\R^d} U''(h_{\e,\x})|\nabla h_{\e,\x}|^2\;dy\;dF_t(\x)\;dt
        \\&-\int_0^T\frac{\sigma}{N}\sum_{i=1}^N \int_{(\R^d)^N} |\nabla_{x^i} \log f_t|^2\;dF_t(\x)\;dt\\
        &+\int_0^T\frac1N\sum_{i=1}^N \int_{(\R^d)^N}\Delta V(x^i)\;dF_t(\x)\;dt
        \\&+ \int_0^T\frac1N\int_{(\R^d)^N} \int_{\R^d} (|\nabla K_\e|^2\ast \mu_{\x}^N)U''(h_{\e,\x})\;dy\;dF_t(\x)\,dt.
    \end{align*}
    As $D^2V$ is uniformly bounded, it suffices to control the last integral on the right-hand side. 
    
    To this end, note that $K$ is an even, nonnegative $C_c^2$ mollifier, and thus
    \begin{equation}\label{eq:DK_e;bd}
        |\nabla K_\e|^2 \leq C_K \e^{-d-2} K_\e.
    \end{equation}
    Moreover, note that \eqref{cond:U''bd} of Assumption~\ref{ass:U;growth} combined with convexity of $U$ (see Remark~\ref{rmk:McCann;Ucvx}) and that $U''$ is bounded on $[0,1]$, straightforward arguments yield that
    \begin{equation}\label{eq:sU''bd}
        sU''(s)\leq C_{U}(s+U(s)) \text{ for all } s\geq 0
    \end{equation}
    for suitable $C_U>0$. Additionally recalling $\int_{\R^d} h_{\e,\x}^N\;dy =1$,
    \begin{align*}
        \frac1N\int_{\R^d} (|\nabla K_\e|^2\ast \mu_{\x}^N)U''(h_{\e,\x})\;dy
        \leq \frac{C_K}{N\e^{d+2}}\int_{\R^d} h_{\e,\x} U''(h_{\e,\x})\;dy \leq \frac{C_U C_K}{N\e^{d+2}}\left(1+\int_{\R^d} U(h_{\e,\x})\right).
    \end{align*}
    Thus,
    \begin{align*}
            &\int_0^T \int_{(\R^d)^N} \left(\int_{\R^d} U''(h_{\e,\x})|\nabla h_{\e,\x}|^2\;dy + \frac{\sigma}{N}\sum_{i=1}^N|\nabla_{x^i} \log f_t|^2\right)\;dF_t(\x)\;dt
            \\&\leq \Ent^N(F_0)-\Ent^N(F_T)+T\|\Delta V\|_{L^\infty} +\frac{C}{N\e^{d+2}}\int_0^T \left(1+\int_{(\R^d)^N} \int_{\R^d} U(h_{\e,\x})\;dy\;dF_t(\x)\right)\;dt,
    \end{align*}
    which is precisely \eqref{eq:Ent^N;dissipation}.

    Moreover, as $M_2^N(F_0)<+\infty$, by \eqref{eq:Ent^N;lbd} and the uniform bound~\eqref{eq:M2Gronwall} on the moment, there exists $C_T>0$ depending on  $T,\E_\e^N(F_0),M_2^N(F_0),\bar\sigma$ such that
    \begin{align*}
        -\Ent^N(F_T) \leq C_0 + C_1 M_2^N(F_T) \leq C_T.
    \end{align*}
    Contribution of the term $T\|\Delta V\|_{L^\infty}$ can also be absorbed to this constant.
    Finally, by Lemma~\ref{lem:U'hdt}, $\int_0^T\int_{(\R^d)^N} \int_{\R^d} U(h_{\e,\x})\;dy\;dF_t(\x)\;dt$ is also uniformly bounded by a constant depending on the time horizon. Thus, by modifying $C_T$ appropriately, we deduce \eqref{eq:Ent^N;dissipation;ubd}.
\end{proof}

\section{Generalized modulated free energy}\label{sec:BuEN}
In this section, we establish the key estimates comparing the solution of the $N$-particle equation \eqref{eq:f:Liouville;U} to the $N$-fold product of the solution of the reference equation~\eqref{eq:rho;U} via the {\it generalized modulated free energy} $\B_{U,\e}^N:\P((\R^d)^N)\times\P((\R^d)^N)\rightarrow [0,+\infty]$ 
\begin{equation}\label{def:BUN}
    \B_{U,\e,\sigma}^N(F^N||\varrho^{\otimes N}) := \int_{(\R^d)^N} \int_{\R^d} B_U(h_{\e,\x}^N(y);\rho(y))\;dy\; dF^N(\x) + \sigma\H^N(F^N||\varrho^{\otimes N}).
\end{equation}
where $\H^N$ is the the relative entropy~\eqref{def:HN}. We refer the readers to Section~\ref{sssec:summary;ideas} for the derivation and discussion of the generalized modulated free energy \eqref{def:BUN} specialized to the case $U=U_m$; note that the drift potential $V$ plays no role due to the linearity of the potential energy functionals.

As usual, whenever convenient, we will omit the dependence on fixed parameters such as $N,\sigma$, and write $F=F^N$ or $\B_{U,\e}^N=\B_{U,\e,\sigma}^N$.

To help interpret the quantity \eqref{def:BUN} we leave a remark on the case $\e=0$. 
\begin{remark}\label{rmk:BU1}
Let $\mu,\varrho\in\P_2^r(\R^d)$ with densities $h$ and $\rho$. Consider $U_1(s):=s\log s-s+1$. Straightforward calculations verify
\begin{align*}
    \Bcal_{U_1}(\mu ||\varrho)=\Hcal(\mu||\varrho):=\int_{\R^d}\log\frac{d\mu}{d\varrho}\;d\mu.
\end{align*}

Letting $F=\mu^{\otimes N}$ with $\mu(dy)=h(y)\;dy$. As $(N,\e)\rightarrow (+\infty,0)$ under suitable scaling, $h_{\e,\x}^N\;dy$ converges to $\mu$. Thus, formally taking the joint limit in $N,\e$, we have
\begin{equation}\label{eq:BUN0}
    \B_{U,\e,\sigma}^N(\mu^{\otimes N}||\varrho^{\otimes N}) \xrightarrow[]{N\uparrow +\infty,\e\downarrow 0} \Bcal_U(\mu||\varrho)+\sigma\Hcal(\mu||\varrho) = \Bcal_{U+\sigma U_1}(\mu||\varrho),
\end{equation}
where the last inequality follows from the linearity of $\Bcal_U$ with respect to $U$.
\end{remark}

In light of Remark~\ref{rmk:BU1}, the generalized modulated free energy can be understood as approximation of the Bregman functional at length scale $\e>0$ and number of particles $N\in\N$. Recalling that Proposition~\ref{prop:ddtBregman} observed that the latter satisfies a clean dissipation formula over gradient flows, we might expect the dissipation of \eqref{def:BUN} over the gradient flows $F_{\bdot}$~\eqref{eq:f:Liouville;U} and $\varrho_{\bdot}$~\eqref{eq:rho;U} to possess a similar structure.

This section is dedicated to rigorously verifying this fact, which is summarized in the main result of this section stated below. 
\begin{theorem}\label{thm:ddtBUeN}
Let $U$ satisfy Assumptions~\ref{ass:McCann}-\ref{ass:U;growth}
and $V\in C_{loc}^{1,1}(\R^d)$ with $\|D^2 V\|_{L^\infty}<+\infty$ and let $\sigma\geq 0$. Let $F_{\bdot}\in AC^2([0,T];\P_2((\R^d)^N))$ solve \eqref{eq:f:Liouville;U} with initial data $F_0\in\P_2((\R^d)^N)\cap D(\Ent^N)$, and let  $\varrho_{\cdot}\in AC^2([0,T];\P_2(\R^d))$ solve \eqref{eq:rho;U} with its density satisfying $\rho\in C^{1,2}([0,T]\times\R^d)$. Let $p_{\e,F}^N$ and $p_{\varrho}$ be the pressures respectively defined in \eqref{def:pN} and \eqref{def:p}, and suppose
    \begin{equation}\label{cond:ddtBueN;Hesscond}
        M_T:=\sup_{t\in[0,T]} (\|D^2 p_{\varrho_t}\|_{L^\infty} + \|D^2 U'(\rho_t)\|_{L^\infty})<+\infty.
    \end{equation}
Then, there exists a constant $C_T>0$ depending only on $T,d,K,U,V$ and upper bounds on $\sigma$, $\E_\e^N(F_0)$, $M_2^N(F_0)$, $M_T$, and $\sup_{t\leq T}M_2(\varrho_t)$, such that 
 $\B_{U,\e}^N$ defined in \eqref{def:BUN} satisfies 

\begin{equation}\label{eq:ddtBUeN}
    \begin{split}
        &\B_{U,\e}^N(F_T||\varrho_T)-\B_{U,\e}^N(F_0||\varrho_0)+\int_0^T \int_{(\R^d)^N}\frac1N\sum_{i=1}^N \left|\nabla K_\e\ast q_{\e,\x}[\rho_t](x^i)+\sigma\nabla_{x^i}\log\frac{f_t}{\rho_t^{\otimes N}}\right|^2 \;dF_t(\x)\;dt 
        \\&\leq\int_0^T \int_{(\R^d)^N} \int_{\R^d} \Delta p_{\varrho_t}(y) B_{P}(h_{\e,\x}(y);\rho_t(y))\;dy\,dF_t(\x)\,dt
        \\&+C_T \e \left[\int_0^T \|\nabla U'(\rho_t)\|_{L^\infty}\;dt + \left([\Ent^N(F_0)]_++1+\frac{1}{N\e^{d+2}}\right)^{1/2}\right].
    \end{split}
    \end{equation}
    Here  $B_P$ is the Bregman divergence \eqref{def:BU} of the osmotic pressure $P(s)=sU'(s)-U(s)$ and 
    \begin{equation}\label{def:q}
    q_{\e,\x}[\rho]:= U'(h_{\e,\x})-U'(\rho).
    \end{equation}
\end{theorem}

In Section~\ref{ssec:ddtEUN}, we characterize the dissipation of $\B_{U,\e}^N$ over solutions $F_{\bdot}$ of \eqref{eq:f:Liouville;U} and $\varrho_{\bdot}$ of \eqref{eq:rho;U}; Proposition~\ref{prop:Bregman;chainrule} is dedicated to justifying the chain rules, whereas Proposition~\ref{prop:ddtEUN} focuses on organizing the terms in a way that resemble the structure we have seen in Proposition~\ref{prop:ddtBregman}. Section~\ref{ssec:CeRe} then focuses on controlling the error terms to deduce Theorem~\ref{thm:ddtBUeN}.

Before proceeding to the proofs, we leave a couple remarks, first on the regularity condition \eqref{cond:ddtBueN;Hesscond} and second on the relationship between $B_P$ and $B_U$.
\begin{remark}\label{rmk:sigma>0}
    While Theorem~\ref{thm:ddtBUeN} is valid for $\sigma\geq 0$, to ensure that the Hessian bound~\eqref{cond:ddtBueN;Hesscond} holds, it should be realistically only applicable when $\sigma >0$. In Section~\ref{sec:PME} we will verify for the case $U=U_m$ that such a global bound holds under suitable conditions on the initial density $\rho_0$ (Lemma~\ref{lem:vPME_regularity;Rd}), which then allows us to approximate arbitrary initial data with finite energy in Theorem~\ref{thm:PME;Rd}.
    
    When $\sigma=0$ and $U'(0)=0$, it is difficulty to get such guarantees, even though it may hold for some smooth positive initial data; indeed, for $U=U_m$ with $m=2$, Oelschl\"{a}ger \cite{Oelschlager85} imposes similar (but stronger) regularity assumptions on the solution itself.
\end{remark}

\subsection{Dissipation of the generalized modulated free energy functional}\label{ssec:ddtEUN}
We begin the section with a justification of chain rule for $\B_{U,\e}^N$,
which effectively corresponds to \emph{Step 1.} of the proof of Proposition~\ref{prop:ddtBregman}.

\begin{proposition}[Chain rule for $\B_{U,\e}^N$]\label{prop:Bregman;chainrule}
Let $U$, $V$, $F_{\bdot}$ and $\varrho_{\bdot}$ be as given in Theorem~\ref{thm:ddtBUeN}, and let $\sigma \geq 0$. 

Let $p_{\e,F}^N$ and $p_{\varrho}$ be the pressures respectively defined in \eqref{def:pN} and \eqref{def:p}. Then,
    \begin{equation}\label{eq:ddtBUN}
    \begin{split}
        &\B_{U,\e}^N(F_T||\varrho_T)-\B_{U,\e}^N(F_0||\varrho_0) \\=& -\int_0^T \int_{(\R^d)^N} \frac1N\sum_{i=1}^N \nabla K_\e\ast (U'(h_{\e,\x})-U'(\rho_t))](x^i)\cdot \nabla_{x^i} p_{\e,F_t}^N(\x)\;dF_t(\x)\;dt.
        \\&-\int_0^T \int_{(\R^d)^N}\frac{\sigma}{N}\sum_{i=1}^N \nabla_{x^i}\log\frac{f_t}{\rho_t^{\otimes N}}(\x)\cdot(\nabla_{x^i} p_{\e,F_t}^N(\x)-\nabla p_{\varrho_t}(x^i))\;dF_t(\x)\;dt
        \\&-\int_0^T \int_{(\R^d)^N}\left(\int_{\R^d}U''(\rho_t)(h_{\e,\x}-\rho_t)\nabla\cdot(\rho_t \nabla p_{\varrho_t})\;dy\right)\;dF_t(\x)\;dt.
    \end{split}
    \end{equation}
\end{proposition}

\begin{proof}
    We decompose $\B_{U,\e}^N$ into
    \[\B_{U,\e}^N(F_t||\varrho_t) = \int_{(\R^d)^N} \int_{\R^d} B_U(h_{\e,\x}(y),\rho_t(y))\;dy\;dF_t(\x) + \sigma\H(F_t||\varrho_t^{\otimes N})\]
    and consider the time derivative of each term separately in \emph{Step 1.} and \emph{Step 2.}
    
    \medskip
    \noindent\emph{Step 1.} From Proposition~\ref{prop:Fsol;unique}, we know that $F_{\bdot}\in AC^2([0,T];\P_2((\R^d)^N))$ satisfies the continuity equation \eqref{eq:f:Liouville;U}. Thus, by Lemma~\ref{lem:conteq;chainrule} and a standard density argument, for any uniformly bounded continuous $\varphi:[0,T]\times(\R^d)\rightarrow \R$ with its first derivatives also uniformly bounded, 
    
    \begin{equation}\label{eq:dtphi;Ft}
        \int_{(\R^d)^N} \varphi(T,\x)\;dF_T(\x) - \int_{(\R^d)^N} \varphi(0,\x)\;dF_0(\x) 
        = \int_0^T \int_{(\R^d)^N} \left[\partial_t\varphi - \sum_{i=1}^N\nabla_{x^i}\varphi\cdot \nabla_{x^i} p_{\e,F_t}^N \right]\;dF_t(\x)\;dt.
    \end{equation}
    We claim that
    \[\varphi(t,\x)= \int_{\R^d} B_U(h_{\e,\x}(y),\rho_t(y))\;dy\]
    is a valid test function.
    
    Uniform boundedness of $\varphi$ on $[0,T]\times \R^d$ follows from that $h_{\e,\x},\rho_t$ are uniformly bounded with total mass $1$, and that $U\in C_{loc}^2([0,+\infty);[0,+\infty))$. Indeed, let $0\leq h_{\e,\x},\rho_t\leq M$ for $t\in[0,T]$. Since $U''$ is bounded on $[0,M]$,
    \[|B_U(s;r)| \leq C_M |s-r|^2 \leq C_M' (s+r) \text{ for all } s,r\in[0,M],\]
    for some $C_M, C_M'>0$ depending on $M$. Thus
    \[|\varphi(t,\x)| \leq C_M' \int_{\R^d} h_{\e,\x} +\rho_t \;dy = 2C_M'.\]
    
    On the other hand, by \eqref{eq:dsDU,drdU},
    \begin{align*}
        \partial_t\varphi(t,\x) &= \int_{\R^d} \partial_r B_U(h_{\e,\x}(y),\rho_t(y)) \partial_t\rho(y)\;dy = - \int_{\R^d} U''(\rho_t(y))(h_{\e,\x}(y)-\rho_t(y))\nabla\cdot(\rho_t \nabla p_{\varrho_t})(y)\;dy;
    \end{align*}
    as $\rho$ and $\partial_t\rho=\nabla\cdot(\rho \nabla p_{\varrho_t})$ is uniformly bounded on $[0,T]\times\R^d$ by assumption and $U\in C^2$, the uniform boundedness of $|\partial_t\varphi|$ on $[0,T]\times\R^d$ follows.
    
    Moreover, noting $\nabla_{x^i} h_{\e,\x}(y)=-\frac1N\nabla K_\e(y-x^i)$, by \eqref{eq:dsDU,drdU},
    \begin{align*}
        \nabla_{x^i}\varphi(t,\x)=&\int_{\R^d} \partial_s B_U(h_{\e,\x}(y),\rho_t(y)) \nabla_{x^i} h_{\e,\x}(y)\;dy
        \\=& -\frac1N\int_{\R^d} (U'(h_{\e,\x}(y))-U'(\rho_t(y))) \nabla K_\e(y-x^i)\;dy 
        \\=& \frac1N [\nabla K_\e\ast (U'(h_{\e,\x})-U'(\rho_t))](x^i)
    \end{align*} 
 and $K_\e$ is smooth, $|\nabla_{x^i}\varphi|$ is also uniformly bounded on $[0,T]\times\R^d$. Thus $\varphi$ is eligible and \eqref{eq:dtphi;Ft} yields
    \begin{equation}\label{eq:ddtDUe}
    \begin{split}
        &\int_{(\R^d)^N}\int_{\R^d} B_U(h_{\e,\x}(y);\rho_T(y))\;dy\;dF_T(\x) - \int_{(\R^d)^N} \int_\R^d  B_U(h_{\e,\x}(y);\rho_0(y)) \;dy\;dF_0(\x)
        \\=& -\int_0^T \int_{(\R^d)^N} \left(\int_{\R^d} U''(\rho_t(y))(h_{\e,\x}(y)-\rho_t(y))\nabla\cdot(\rho_t \nabla p_{\varrho_t})(y)\;dy\right)\;dF_t(\x)\;dt
        \\&-\int_0^T \int_{(\R^d)^N} \frac1N\sum_{i=1}^N [\nabla K_\e\ast (U'(h_{\e,\x})-U'(\rho_t))](x^i)\cdot \nabla_{x^i} p_{\e,F_t}^N(\x)\;dF_t(\x)\;dt.
    \end{split}
    \end{equation}
    \medskip

    \noindent\emph{Step 2.} It remains to treat the dissipation of the relative entropy when $\sigma>0$. Note
    \begin{align*}
        \H^N(F_t||\varrho_t^{\otimes N}) 
        % = \Ent^N(F_t) - \frac1N\int_{(\R^d)^N} \log\rho_t^{\otimes N}(\x)\;dF_t(\x)
        = \Ent^N(F_t)-\int_{(\R^d)^N} \frac1N\sum_{i=1}^N\log\rho_t(x^i)\;dF_t.
    \end{align*}
    As $\Ent^N$ is geodesically convex and \eqref{eq:EeN;dissipation}-\eqref{eq:fisherinfo;intbd}
    \[\int_0^T \int_{(\R^d)^N} \frac1N\sum_{i=1}^N |\nabla_{x^i} p_{\e,F_t}^N|^2\;dF_t(\x)\;dt,\; \sigma\int_0^T \int_{(\R^d)^N}\sum_{i=1}^N|\nabla_{x^i}\log f_t(\x)|^2\;dF_t(\x)<+\infty,\]
    the chain rule in the Wasserstein space \cite[Section 10.1.2 E]{AGS} applies:
    \begin{equation}\label{eq:ddtEntN}
        \Ent^N(F_T)-\Ent^N(F_0) = -\int_0^T \int_{(\R^d)^N} \frac1N\sum_{i=1}^N \nabla_{x^i}\log f_t(\x)\cdot \nabla_{x^i} p_{\e,F_t}^N(\x)\;dF_t(\x)\;dt.
    \end{equation}
    
    As to the remaining term, we will use the test function $\psi(t,\x)=-\frac1N\sum_{i=1}^N \log\rho_t(x^i)$. Similarly as in \emph{Step 1,} it suffices to show that $\psi,\partial_t\psi$ are at most quadratically growing at infinity, and that $\nabla_{x^i}\psi$ grows at most linearly at infinity as then $F_{\bdot}\in AC^2([0,T];\P_2((\R^d)^N))$ then implies $\psi$ is a valid test function in \eqref{eq:dtphi;Ft}. 
    
    To this end, first observe that, as the relative entropy term is only relevant when $\sigma>0$, strict positivity of $\rho_t$ on $[0,T]\times\R^d$ is ensured. We have, from \eqref{eq:rhot;darcyflow},
    \begin{align*}
        \partial_t \psi(t,\x) =& -\frac1N\sum_{i=1}^N \partial_t\log\rho_t(x^i)=-\frac1N\sum_{i=1}^N \left[(\nabla\cdot \nabla p_{\varrho_t})(x^i)+(\nabla\log\rho_t\cdot \nabla p_{\varrho_t})(x^i)\right];\\
        \nabla_{x^i}\psi(t,\x) =& -\frac1N \nabla\log\rho_t(x^i),
    \end{align*}
     Moreover, by \eqref{cond:ddtBueN;Hesscond} and uniform bound on $D^2 V$, $\psi,\partial_t$ grow at most quadratically at infinity.

     Thus, applying \eqref{eq:dtphi;Ft} to $\psi$, we obtain
     \begin{align*}
         -&\int_{(\R^d)^N} \frac1N\sum_{i=1}^N\log\rho_T(x^i)\;dF_T(\x) +\int_{(\R^d)^N} \frac1N\sum_{i=1}^N \log\rho_0(x^i)\;dF_0(\x)
         \\=& \int_0^T \int_{(\R^d)^N} \frac1N\sum_{i=1}^N\left[\nabla\log\rho_t(x^i)\cdot (\nabla_{x^i} p_{\e,F_t}^N(\x)-\nabla p_{\varrho_t}(x^i))-(\nabla\cdot \nabla p_{\varrho_t})(x^i)\right]\;dF_t(\x)
         \\=&\int_0^T \int_{(\R^d)^N} \frac1N\sum_{i=1}^N\nabla\log\rho_t(x^i)\cdot (\nabla_{x^i} p_{\e,F_t}^N(\x)-\nabla p_{\varrho_t}(x^i))\;dF_t(\x)
         \\&+ \int_0^T \int_{(\R^d)^N} \frac1N\sum_{i=1}^N \nabla_{x^i}\log f_t(\x)\cdot \nabla p_{\varrho_t}(x^i)\;dF_t(\x)\;dt,
     \end{align*}
     where in the last line we have used the definition \eqref{eq:dlogft} of the logarithmic derivative $\nabla_{x^i}\log f_t$,
     \[\int_{(\R^d)^N} \nabla_{x^i}\log f_t(\x)\cdot v(\x)\;dF_t(\x) = -\int_{(\R^d)^N} (\nabla_{x^i}\cdot v)(\x)\;dF_t(\x) \text{ for } v\in C_c^\infty((\R^d)^N,\R^d),\]
     which can be extended to $v(\x)=\nabla p_{\varrho_t}(x^i)$, which grows at most linearly, and that $\nabla_{x^i}\log f_t\in L^2(F_t;\R^d)$.
     
    Thus, combining with the dissipation for $\Ent^N$, we have
    \begin{align*}
        &\H(F_T||\varrho_T^{\otimes N})-\H(F_0||\varrho_0^{\otimes N}) \\
        &= -\int_0^T \int_{(\R^d)^N} \frac1N\sum_{i=1}^N \nabla_{x^i}\log\frac{f_t}{\rho_t^{\otimes N}}(\x)\cdot(\nabla_{x^i} p_{\e,F_t}^N(\x)-\nabla p_{\varrho_t}(x^i))\;dF_t(\x)\;dt,
    \end{align*}
    which, after multiplying by $\sigma$, is precisely the second term on the right-hand side of \eqref{eq:ddtBUN}. This completes the proof.
\end{proof}

\begin{proposition}[Dissipation of  $\B_{U,\e}^N$]\label{prop:ddtEUN}
 Let $U,V, F_{\bdot}, \varrho_{\bdot}$ be as given in Theorem~\ref{thm:ddtBUeN}, and let $\sigma \geq 0$. 
Let $p_{\e,F}^N$ and $p_{\varrho}$ be the pressures respectively defined in \eqref{def:pN} and \eqref{def:p}. Then,
    \begin{equation}\label{eq:ddtEUN}
    \begin{split}
        &\B_{U,\e}^N(F_T||\varrho_T)-\B_{U,\e}^N(F_0||\varrho_0)+\int_0^T \int_{(\R^d)^N}\frac1N\sum_{i=1}^N \left|\nabla K_\e\ast q_{\e,\x}[\rho_t](x^i)+\sigma\nabla_{x^i}\log\frac{f_t}{\rho_t^{\otimes N}}\right|^2 \;dF_t(\x)\;dt 
        \\&=\int_0^T \int_{(\R^d)^N} \int_{\R^d} \Delta p_{\varrho_t}(y) B_{P}(h_{\e,\x}(y);\rho_t(y))\;dy\,dF_t(\x)\,dt
        \\&\quad+\int_0^T C_{\e,F_t}^N[\rho_t]+ R_{\e,F_t}^N[\rho_t]\;dt
    \end{split}
    \end{equation}
    where $B_P$ and $q_{\e,\x}$ are as given in Theorem~\ref{thm:ddtBUeN} and 
    %is the Bregman divergence of the osmotic pressure $P(s)=s U'(s)-U(s)$, $q_{\e,\x}$ as defined in \eqref{def:q}, and
    the convolution commutator $C_{\e,F}^N[\rho]$ is, given $F=f\Leb^{dN}$,
    \begin{equation}\label{def:Cmu}
    \begin{split}
    C_{\e,F}^N[\rho]:=& \int_{(\R^d)^N} \int_{\R^d} \left(K_\e\ast(\nabla p_{\varrho}\cdot\nabla q_{\e,\x}[\rho])-(K_\e \ast \nabla p_{\varrho})\cdot (K_\e\ast\nabla q_{\e,\x}[\rho])\right)\;d\mu_{\x}^N\;dF(\x),
    \end{split}
    \end{equation}
    and the remainder term $R_{\e,F}^N[\rho]$ is
    \begin{equation}\label{def:Re}
    \begin{split}
    R_{\e,F}^N[\rho]:=&  \int_{(\R^d)^N} \int_{\R^d}  (K_\e\ast -I)(\nabla V+\sigma\nabla\log\rho)\cdot K_\e\ast\nabla q_{\e,\x}[\rho]\;d\mu_{\x}^N\;dF(\x)
    \\&+ \sigma\int_{(\R^d)^N} \frac1N\sum_{i=1}^N ((I-K_\e\ast)\nabla U'(\rho))(x^i)\cdot \nabla_{x^i} \log\frac{f}{\rho^{\otimes N}}(\x)\;dF(\x).
    \end{split}
    \end{equation}
\end{proposition}

\begin{proof}
In this proof, we will use shorthand notation $Q^i$ for the difference of gradient terms
\begin{equation}\label{def:Q^i(x)}
        Q^i(t,\x):= (\nabla K_\e\ast q_{\e,\x}[\rho_t])(x^i)+\sigma\nabla_{x^i}\log\frac{f_t}{\rho_t^{\otimes N}}(\x),
\end{equation}
and $e_\rho$ for the error
\begin{equation}\label{def:ei}
    e_\rho=(\id-K_\e\ast)\nabla U'(\rho).
\end{equation}
The proof is split into two steps. In \emph{Step 1.}, we build on Proposition~\ref{prop:Bregman;chainrule} and apply the integration by parts formula Lemma~\ref{lem:BP:IBP}, and \emph{Step 2.} organizes the remainder terms in the form appearing in \eqref{eq:ddtEUN}.

\medskip
\noindent\emph{Step 1. }(Setup)
In the notation introduced above, note
\begin{equation}\label{eq:vex=Gvrho-e}
    \nabla_{x^i} p_{\e,F_t}^N(\x)=Q^i(t,\x)+\nabla p_{\varrho_t}(x^i)-e_{\rho_t}(x^i).
\end{equation}
Applying Proposition~\ref{prop:Bregman;chainrule}, and collecting first two integrands of the  right-hand side of \eqref{eq:ddtBUN} and using the identity \eqref{eq:vex=Gvrho-e}, we see that the negative of the integrand is the averaged sum for each $i$ of
\begin{align*}
    &\nabla K_\e\ast q_{\e,\x}[\rho_t](x^i)\cdot\nabla_{x^i} p_{\e,F_t}^N(\x) + \sigma\nabla_{x^i}\log\frac{f_t}{\rho_t^{\otimes N}}(\x)\cdot (\nabla_{x^i}p_{\e,F_t}^N(\x)-\nabla p_{\varrho_t}(x^i))
    \\&= \nabla K_\e\ast q_{\e,\x}[\rho_t](x^i)\cdot(Q^i(t,\x)+\nabla p_{\varrho_t}(x^i)-e_{\rho_t}(x^i)) + \sigma\nabla_{x^i}\log\frac{f_t}{\rho_t^{\otimes N}}(\x)\cdot (Q^i(t,\x)-e_{\rho_t}(x^i))
    \\&= |Q^i(t,\x)|^2 + \nabla K_\e\ast q_{\e,\x}[\rho_t](x^i)\cdot \nabla p_{\varrho_t}(x^i) - Q^i(t,\x)\cdot e_{\rho_t}(x^i).
\end{align*}
Thus, the chain-rule \eqref{eq:ddtBUN} can be organized as
\begin{align*}
        &\B_{U,\e}^N(F_T||\varrho_T)-\B_{U,\e}^N(F_0||\varrho_0) +\int_0^T \int_{(\R^d)^N} \frac1N\sum_{i=1}^N |Q^i(t,\x)|^2\;dF_t(\x)\;dt 
        \\=& -\int_0^T \int_{(\R^d)^N} \frac1N\sum_{i=1}^N \nabla p_{\varrho_t}(x^i)\cdot\nabla K_\e\ast q_{\e,\x}[\rho_t](x^i)\;dF_t(\x)\;dt
        \\&+ \int_0^T \int_{(\R^d)^N} \frac1N\sum_{i=1}^N Q^i(t,\x)\cdot e_{\rho_t}(x^i)\;dF_t(\x)\;dt
        \\&-\int_0^T \int_{(\R^d)^N}\left(\int_{\R^d}U''(\rho_t)(h_{\e,\x}-\rho_t)\nabla\cdot(\rho_t \nabla p_{\varrho_t})\;dy\right)\;dF_t(\x)\;dt.
\end{align*}
For the last term on the right-hand side, we apply the integration by parts formula for the Bregman divergence, Lemma~\ref{lem:BP:IBP}, with $v=\nabla p_{\varrho_t}$, $h=h_{\e,\x}$, and $g=\rho_t$ to obtain
\begin{align*}
    -\int_{\R^d} \nabla\cdot(\rho \nabla p_{\varrho_t})(U''(\rho)(h_{\e,\x}-\rho))=\int_{\R^d} \Delta p_{\varrho_t} B_P{(h_{\e,\x}||\rho)}+\int_{\R^d} h_{\e,\x}\nabla p_{\varrho_t} \cdot(\nabla U'(h_{\e,\x})-\nabla U'(\rho));
\end{align*}
by \eqref{cond:ddtBueN;Hesscond} $\nabla p_{\varrho_t}$ is Lipschitz, whereas $h_{\e,\x}$ and $\rho_t$ are uniformly bounded, hence it is straightforward to check that $B_U(h_{\e,\x}(\cdot),\rho_t(\cdot))\in L^1(\R^d)$ as well as all the integrals above are well-defined by similar arguments as in \emph{Step 2.} of the proof of Proposition~\ref{prop:ddtBregman}.

Thus
\begin{equation}\label{eq:ddtBUeN;reorg}
    \begin{split}
        &\B_{U,\e}^N(F_T||\varrho_T)-\B_{U,\e}^N(F_0||\varrho_0) +\int_0^T \int_{(\R^d)^N} \frac1N\sum_{i=1}^N |Q^i(t,\x)|^2\;dF_t(\x)\;dt 
        \\=& -\int_0^T \int_{(\R^d)^N} \frac1N\sum_{i=1}^N \nabla p_{\varrho_t}(x^i)\cdot\nabla K_\e\ast q_{\e,\x}[\rho_t](x^i)\;dF_t(\x)\;dt
        \\&+ \int_0^T \int_{(\R^d)^N} \int_{\R^d} h_{\e,\x}\nabla p_{\varrho_t} \cdot(\nabla U'(h_{\e,\x})-\nabla U'(\rho))\;dy\,dF_t(\x)\,dt
        \\&+ \int_0^T \int_{(\R^d)^N} \frac1N\sum_{i=1}^N Q^i(t,\x)\cdot e_{\rho_t}(x^i)\;dF_t(\x)\;dt
        \\&+\int_0^T \int_{(\R^d)^N}\int_{\R^d}\Delta p_{\varrho_t}(y) B_{P}(h_{\e,\x}(y);\rho_t(y))\;dy\,dF_t(\x)\;dt.
    \end{split}
\end{equation}
\medskip

\noindent\emph{Step 2.} (Organizing the remainders) It remains to organize the first three terms on the right-hand side of \eqref{eq:ddtBUeN;reorg}. Note that the sum of the first two terms is a time integral of
\begin{equation}\label{eq:CeTerms}
\begin{split}
    \int_{(\R^d)^N} \int_{\R^d} h_{\e,\x}\nabla p_{\varrho_t} \cdot \nabla q_{\e,\x}\;dy\,dF_t(\x)- \int_{(\R^d)^N} \int_{\R^d} \nabla p_{\varrho_t}\cdot\nabla K_\e\ast q_{\e,\x}[\rho_t]\;d\mu_{\x}^N(y)\,dF_t(\x).
\end{split}
\end{equation}
Due to the evenness and compactness of the support of $K$, for any function $g\in L_{loc}^1(\R^d)$, $\int_{\R^d} K_\e\ast|g| \;d\mu_{\x}^N<+\infty$. Hence by Fubini's theorem,
\begin{equation}\label{eq:h-Fubini}
    \int_{\R^d} h_{\e,\x}(y) g(y)\;dy = \int_{\R^d} K_\e\ast g\;d\mu_{\x}^N \text{ for any } g\in L_{loc}^1.
\end{equation}
Applying \eqref{eq:h-Fubini} to $g= \nabla p_{\varrho_t}\cdot\nabla q_{\e,\x}[\rho_t]$ and adding and subtracting the integral of $K_\e\ast \nabla p_{\varrho_t}\cdot\nabla K_\e\ast q_{\e,\x}[\rho_t]$, we deduce
\begin{align*}
    &\int_{(\R^d)^N} \int_{\R^d} h_{\e,\x}\nabla p_{\varrho_t} \cdot \nabla q_{\e,\x}\;dy\,dF_t(\x)- \int_{(\R^d)^N} \int_{\R^d} \nabla p_{\varrho_t}\cdot\nabla K_\e\ast q_{\e,\x}[\rho_t]\;d\mu_{\x}^N(y)\,dF_t(\x)
    \\=& \int_{(\R^d)^N}\int_{\R^d} \left(K_\e\ast(\nabla p_{\varrho_t} \cdot \nabla q_{\e,\x})-\nabla p_{\varrho_t}\cdot K_\e\ast\nabla q_{\e,\x}[\rho_t]\right)\;d\mu_{\x}^N\,dF_t(\x)
    \\=& \int_{(\R^d)^N}\int_{\R^d} \left(K_\e\ast(\nabla p_{\varrho_t} \cdot \nabla q_{\e,\x})-K_\e\ast \nabla p_{\varrho_t}\cdot\nabla K_\e\ast q_{\e,\x}[\rho_t]\right)\;d\mu_{\x}^N\,dF_t(\x)
    \\&+\int_{(\R^d)^N}\int_{\R^d} (K_\e\ast - I)\nabla p_{\varrho_t} \cdot K_\e\ast \nabla q_{\e,\x}[\rho_t]\;d\mu_{\x}^N\;dF_t(\x).
\end{align*}

where $(K_\e \ast-I)$ denotes the operator sum $((K_\e\ast) + (-I))$.
The first term on the right-hand side is precisely the convolution commutator $C_{\e,F_t}^N[\rho_t]$ defined in \eqref{def:Cmu}. 

The second term above can be combined with 
\[\int_{(\R^d)^N} \frac1N\sum_{i=1}^N Q^i(t,\x)\cdot e_{\rho_t}(x^i)\;dF_t(\x)\]
to obtain the remainder $R_{\e,F_t}^N[\rho_t]$~\eqref{def:Re}. Indeed, note that $\nabla p_{\varrho_t}=\nabla V+\nabla U'(\rho_t) + \sigma\nabla\log\rho_t$, and $(K_\e\ast - I)\nabla U'(\rho_t)=-e_{\rho_t}$, and thus
\begin{equation}\label{eq:vrho,erho}
    (K_\e\ast -I)\nabla p_{\varrho_t} = -e_{\rho_t}+(K_\e\ast - I)(\nabla V+\sigma \nabla\log\rho_t).
\end{equation}
Thus
\begin{align*}
    &\int_{(\R^d)^N} \int_{\R^d} (K_\e\ast - I)\nabla p_{\varrho_t} \cdot K_\e\ast \nabla q_{\e,\x}[\rho_t] \;d\mu_{\x}^N\;dF_t(\x)+\int_{(\R^d)^N} \frac1N\sum_{i=1}^N e_{\rho_t}(x^i)\cdot Q^i(t,\x)\;dF_t(\x)
    \\=& \int_{(\R^d)^N}\int_{\R^d} (K_\e\ast - I)(\nabla V+\sigma\nabla\log\rho_t)\cdot K_\e\ast \nabla q_{\e,\x}[\rho_t]\;d\mu_{\x}^N\,dF_t(\x)
    \\&+ \int_{(\R^d)^N} \frac1N\sum_{i=1}^N e_{\rho_t}(x^i)\cdot \left(Q^i(t,\x)-K_\e\ast\nabla q_{\e,\x}[\rho_t](x^i)\right)\;dF_t(\x)
    \\=& \int_{(\R^d)^N} \int_{\R^d} (K_\e\ast-I)(\nabla V + \sigma \nabla\log\rho_t)\cdot K_\e\ast\nabla q_{\e,\x}[\rho_t]\;d\mu_{\x}^N\;dF_t(\x)
    \\&+ \sigma\int_{(\R^d)^N} \frac1N\sum_{i=1}^N e_{\rho_t}(x^i)\cdot \nabla_{x^i} \log\frac{f_t}{\rho_t^{\otimes N}}(\x)\;dF_t(\x),
\end{align*}
which is precisely $R_{\e,F_t}^N[\rho_t]$; in the last equality we have used the definition of $Q^i$ ~\eqref{def:Q^i(x)}, which yields
\[Q^i(t,\x)-K_\e\ast\nabla q_{\e,\x}[\rho_t](x^i)=\sigma\nabla_{x^i}\log\frac{f_t}{\rho_t^{\otimes N}}(\x).\]
This concludes the proof.
\end{proof}

\subsection{Commutator and remainder terms}\label{ssec:CeRe}
This section is dedicated to controlling the error terms in Proposition~\ref{prop:ddtEUN}, namely the commutator $C_{\e,F_t}^N[\rho_t]$ and the remainder $R_{\e,F_t}^N[\rho_t]$; bounds on the former are established in Lemma~\ref{lem:Ce;ubd} and the latter in Lemma~\ref{lem:Re;ubd}. Combining these two results with Proposition~\ref{prop:ddtEUN}, Theorem~\ref{thm:ddtBUeN} follows immediately; we include a short proof at the end of this section.

\begin{lemma}\label{lem:Ce;ubd}
Under the assumptions of Proposition~\ref{prop:ddtEUN}, and Assumption~\ref{ass:U;growth}, there exists a constant $C_T>0$ depending only on $d,K,U$, and upper bounds on $\sigma,\E_\e^N(F_0), M_2^N(F_0)$ such that
\begin{equation}\label{eq:CeN;ubd}
    \int_0^T C_{\e,F_t}^N[\rho_t]\;dt \leq 2\e\sup_{t\leq T}\|D^2 p_{\varrho_t}\|_{L^\infty}\left(\int_0^T \|\nabla U'(\rho_t)\|_{L^\infty} + C_T \left([\Ent^N(F_0)]_++1+\frac{1}{N\e^{d+2}}\right)^{1/2}\right).
\end{equation}
\end{lemma}

\begin{proof}
Define
\begin{equation}\label{def:Ce}
    C_\e(v,w;\mu):= \int_{\R^d} K_\e\ast (v\cdot w)- K_\e\ast v\cdot K_\e\ast w\;d\mu.
\end{equation}
Expanding the differences and using $\int_{\R^d} K_\e =1$, by symmetrization
\begin{equation}\label{def:Ce;2}
    C_\e(v,w;\mu)=\frac12\iiint_{(\R^d)^3} K_\e(x-z) K_\e(y-z) (v(x)-v(y))\cdot(w(x)-w(y))\;dx\;dy\;d\mu(z).
\end{equation}

Moreover, as $\supp K_\e\subset \overline B_0(\e)$, $|x-y|\leq 2\e$ whenever $x,y\in B_z(\e)$. Thus
\begin{align*}
    |C_{\e}(v,w;\mu)|=\leq& \frac12|v|_{\lip}\iint_{(\R^d)^3} K_\e(x-z)K_\e(y-z) |x-y| |w(x)-w(y)|\;dx dy \;d\mu(z)
    \\ \leq& 2\e|v|_{\lip}\iint_{(\R^d)^3} K_\e(x-z)K_\e(y-z) |w(x)|\;dy \;d\mu(z)
    \\ \leq& 2\e|v|_{\lip} \int_{\R^d} |w(x)|(K_\e\ast\mu) (y)\;dx.
\end{align*}
Thus,
\begin{align*}
    C_\e(v,w;\mu)\leq 2\e|v|_{\lip}\int_{\R^d} \int_{\R^d} |w(x)|K_\e\ast\mu (y)\;dx.
\end{align*}
By taking $v=\nabla p_{\varrho_t}=\nabla U'(\rho_t)+\nabla V+\sigma\nabla\log\rho_t$, $w=\nabla U'(h_{\e,\x})-\nabla U'(\rho_t)$ and $\mu=\mu_{\x}^N$ and integrating with respect to $F_t(d\x)$, we deduce
\begin{equation}\label{eq:Ce;ubd}
    C_{\e,F_t}^N[\rho_t]\leq  2\e\|D^2 p_{\varrho_t}\|_{L^\infty} \int_{(\R^d)^N}\int_{\R^d} |\nabla U'(h_{\e,\x})(y)-\nabla U'(\rho_t)(y)| h_{\e,\x}(y)\;dy\;dF_t(\x).
\end{equation}

Using the triangle inequality, $\int_{\R^d} h_{\e,\x}=1$, and integrating in time,
\begin{align*}
    \int_0^T C_{\e,F_t}^N[\rho_t]\;dt \leq 2\e\sup_{t\leq T}\|D^2 p_{\varrho_t}\|_{L^\infty}&\left[\int_0^T\|\nabla U'(\rho_t)\|_{L^\infty}\;dt \right.
    \\&+\left. \int_0^T\int_{(\R^d)^N}\int_{\R^d}|\nabla U'(h_{\e,\x})(y)|h_{\e,\x}(y)\;dy\,dF_t(\x)\,dt\right].
\end{align*}
Note $h_{\e,\x}|\nabla U'(h_{\e,\x})|=h_{\e,\x}U''(h_{\e,\x})|\nabla h_{\e,\x}|$. Thus by the Cauchy-Schwarz inequality,
\begin{equation}\label{eq:DU'h;ubd}
\begin{split}
    \int_0^T \int_{\R^d}\int_{(\R^d)^N} |\nabla U'(h_{\e,\x})|h_{\e,\x}\;dy\;dF_t(\x)\;dt
    \leq&\left(\int_0^T\int_{(\R^d)^N}\int_{\R^d} U''(h_{\e,\x})|\nabla h_{\e,\x}|^2\;dy\;dF_t(\x)\;dt\right)^{1/2}\\
    &\cdot\left(\int_0^T\int_{(\R^d)^N}\int_{\R^d}(h_{\e,\x})^2 U''(h_{\e,\x})\;dy\;dF_t(\x)\;dt\right)^{1/2}.
\end{split}
\end{equation}
Then we apply Assumption~\ref{ass:U;growth} (iii), the growth bound on $U''$ (with constant $C_U''$ from the condition \eqref{cond:U''bd}) to deduce that,
\begin{equation}\label{eq:Ce;ubd2}
\begin{split}
    \int_0^T C_{\e,F_t}^N[\rho_t]\;dt \leq& 2\e\sup_{t\leq T}\|D^2 p_{\varrho_t}\|_{L^\infty}\left[\int_0^T \|\nabla U'(\rho_t)\|_{L^\infty} \;dt\right.
    \\+&\sqrt{C_U''}\left(\int_0^T\int_{(\R^d)^N}\int_{\R^d} U''(h_{\e,\x})|\nabla h_{\e,\x}|^2\;dy\;dF_t(\x)\;dt\right)^{1/2}
    \\\cdot&\left.\left(\int_0^T\int_{(\R^d)^N}\int_{\R^d} h_{\e,\x}+U(h_{\e,\x})\;dy\;dF_t(\x)\;dt\right)^{1/2}\right].
\end{split}
\end{equation}

Finally, applying Lemma~\ref{lem:U'hdt} and Lemma~\ref{lem:Ent^N;dissipation}, we can fix some $C_T$ depending on $d,K,U$, and upper bounds on $\sigma,\E_\e^N(F_0), M_2^N(F_0)$ such that
\begin{equation}\label{eq:intU''U;ubd}
\begin{split}
    \left(\int_0^T\int_{(\R^d)^N}\int_{\R^d} U''(h_{\e,\x})|\nabla h_{\e,\x}|^2\;dy\;dF_t(\x)\;dt\right)^{1/2}&\left(\int_0^T\int_{(\R^d)^N}\int_{\R^d} h_{\e,\x} + U(h_{\e,\x})\;dy\;dF_t(\x)\;dt\right)^{1/2}
   \\ &\leq C_T \left([\Ent^N(F_0)]_+ +1+ \frac{1}{N\e^{d+2}}\right)^{1/2}.
\end{split}
\end{equation}
Combining with \eqref{eq:Ce;ubd2} and modifying $C_T$ to absorb $\sqrt{C_U''}$ in \eqref{eq:Ce;ubd2}, we deduce \eqref{eq:CeN;ubd}.
\end{proof}

\begin{lemma}\label{lem:Re;ubd}
Under the assumptions of Proposition~\ref{prop:ddtEUN}, Assumption~\ref{ass:U;growth}, and additionally suppose 
\begin{equation}\label{eq:D2U;supbd}
    M_T:=\sup_{t\leq T} (\|D^2 p_{\varrho_t}\|_{L^\infty}+\|D^2 U'(\rho_t)\|_{L^\infty}) <+\infty.
\end{equation}
Then, there exists a constant $C_T>0$ depending only on $T,d,K,U,V$, and upper bounds on $\sigma$, $\E_\e^N(F_0)$, $M_2^N(F_0)$, $M_T$, and $\sup_{t\leq T}M_2(\varrho_t)$,  such that
\begin{equation}\label{eq:ReN;ubd}
% \begin{split}
\int_0^T R_{\e,F_t}^N[\rho_t]\;dt \leq C_T \e \left[\int_0^T \|\nabla U'(\rho_t)\|_{L^\infty}\;dt+\left([\Ent^N(F_0)]_+ +1+\frac{1}{N\e^{d+2}}\right)^{1/2}\right]
% C_T \e \left(\sup_{t\leq T}(\|D^2 p_{\varrho_t}\|_{L^\infty}+\|D^2U'(\rho_t)\|_{L^\infty}\right)
% \\ &\cdot\left[\int_0^T \|\nabla U'(\rho_t)\|_{L^\infty}\;dt + \left([\Ent^N(F_0)]_+ +1+\frac{1}{N\e^{d+2}}\right)^{1/2}\right].
% \end{split}
\end{equation}
\end{lemma}

\begin{proof}
    Letting $C_K=\int_{\R^d} |z|K(z)\;dz$ and using the earlier observation that $|x-y|\leq \e$ when $x,y$ are in $B_\e(z)$, we have
    \begin{equation}\label{eq:Re;prelimbd}
    \begin{split}
        |R_{\e,F_t}^N[\rho_t]|:=&  \left|\int_{(\R^d)^N} \int_{\R^d}  (K_\e\ast -I)(\nabla V+\sigma\nabla\log\rho)\cdot K_\e\ast\nabla q_{\e,\x}[\rho_t]\;d\mu_{\x}^N\;dF_t(\x)\right.
    \\&+ \left.\sigma\int_{(\R^d)^N} \frac1N\sum_{i=1}^N ((I-K_\e\ast)\nabla U'(\rho_t))(x^i)\cdot \nabla_{x^i} \log\frac{f_t}{\rho_t^{\otimes N}}(\x)\;dF_t(\x)\right|
    \\ \leq & C_K M_T \e \int_{(\R^d)^N} \int_{\R^d} |K_\e\ast \nabla q_{\e,\x}[\rho_t](y)|\;d\mu_{\x}^N(y)\;dF_t(\x)
        \\&+ C_K M_T \e \left(\frac\sigma N\sum_{i=1}^N \int_{(\R^d)^N} \left|\nabla_{x^i}\log\frac{f_t}{\rho_t^{\otimes N}}(\x)\right|\;dF_t(\x)\right),
    \end{split}
    \end{equation}
where we have used that
\[\|D^2(V+\sigma\log\rho)\|_{L^\infty},\|D^2 U'(\rho_t)\|_{L^\infty}\leq M_T.\]

By Jensen's inequality, the integral in the first term of the right-hand side is controlled by
\begin{align*}
    &\int_{(\R^d)^N}\int_{\R^d} |K_\e\ast \nabla q_{\e,\x}[\rho_t](y)|\;d\mu_{\x}^N(y)\;dF_t(\x)
    \\ &\leq \int_{(\R^d)^N}\int_{\R^d} |\nabla q_{\e,\x}[\rho_t](y))| h_{\e,\x}(y)\;dy\;dF_t(\x)
    \\ &\leq \|\nabla U'(\rho_t)\|_{L^\infty} + \int_{(\R^d)^N}\int_{\R^d} |\nabla U'(h_{\e,\x}(y))|h_{\e,\x}(y)\;dy\;dF_t(\x);
\end{align*}
Recall that, from \eqref{eq:DU'h;ubd} and \eqref{eq:intU''U;ubd} (which relies on Assumption~\ref{ass:U;growth} (iii)), there exists $C_T$ depending on $d,K,U$ and upper bounds on $\sigma,\E_\e^N(F_0),M_2^N(F_0)$ such that
\begin{align*}
    \int_0^T \int_{\R^d}\int_{(\R^d)^N} |\nabla U'(h_{\e,\x})|h_{\e,\x}\;dy\;dF_t(\x)\;dt \leq C_T \left([\Ent^N(F_0)]_++1+\frac{1}{N\e^{d+2}}\right)^{1/2}.
\end{align*}

We estimate the {\it  relative Fisher information} term in \eqref{eq:Re;prelimbd} crudely using the triangle inequality
\[\left|\nabla_{x^i}\log\frac{f_t}{\rho_t^{\otimes N}}(\x)\right|\leq \left|\nabla_{x^i}\log f_t(\x)\right|+\left|\nabla\log\rho_t(x^i)\right|.\]
By Jensen's inequality and Lemma~\ref{lem:Ent^N;dissipation}, equation \eqref{eq:Ent^N;dissipation;ubd}, absorbing the upper bound of $\sigma$ into $C_T$ from before,
\begin{align*}
    \sigma\int_0^T\frac1N\sum_{i=1}^N \int_{(\R^d)^N}\left|\nabla_{x^i}\log f_t\right|\;dF_t\;dt \leq& \sqrt{T\sigma}\left(\sigma\int_0^T\frac1N\sum_{i=1}^N \int_{(\R^d)^N}\left|\nabla_{x^i}\log f_t\right|^2\;dF_t\;dt\right)^{1/2}
    \\\leq& \sqrt{T}C_T\left([\Ent^N(F_0)]_+ +1+\frac{1}{N\e^{d+2}}\right)^{1/2}.
\end{align*}

On the other hand, observe that, by the definition of the pressure $p_{\varrho_t}$,
\[L_T:=\sup_{t\leq T}\|\sigma D^2\log\rho_t\|_{L^\infty}\leq M_T + \|D^2 V\|_{L^\infty}<+\infty.\]
Thus, we have
\begin{align*}
    \sigma|\nabla\log\rho_t(x)| =& \sigma\left|\int_{\R^d} (\nabla\log\rho_t(x)-\nabla\log\rho_t(y))\rho_t(y)\;dy\right|\\
    \leq & L_T \int_{\R^d} |x-y|\;d\varrho_t(y)
    \leq L_T (|x|+M_2(\varrho_t)^{1/2}),
\end{align*}
where we have used $\int \rho_t\nabla\log\rho_t\;dy=0$. Thus, by Jensen's inequality,
\begin{align*}
    \sigma\int_0^T \frac1N\sum_{i=1}^N \int_{(\R^d)^N}\left|\nabla\log\rho_t(x^i)\right|\;dF_t(\x)\;dt
    \leq \sqrt{T}\sigma\left(\int_0^T \frac1N\sum_{i=1}^N \int_{(\R^d)^N} |\nabla\log\rho_t(x^i)|^2\;dF_t(\x)\;dt\right)^{1/2} \\
    \leq \sqrt{2T} L_T \left(\int_0^T \int_{(\R^d)^N}\frac1N\sum_{i=1}^N(|x^i|^2+M_2(\varrho_t))\;dF_t(\x)\;dt\right)^{1/2}
    \\= \sqrt{2T} L_T \left(\int_0^T M_2^N(F_t)+M_2(\varrho_t)\;dt\right)^{1/2}.
\end{align*}
By \eqref{eq:M2Gronwall}, $\int_0^T M_2^N(F_t)\;dt$ can be absorbed into $C_T$. Further modifying $C_T$ absorb dependencies on $T$, we have
\begin{equation}\label{eq:relativeFI;ubd}
\begin{split}
    \int_0^T\frac\sigma N\sum_{i=1}^N \int_{(\R^d)^N} \left|\nabla_{x^i}\log\frac{f_t}{\rho_t^{\otimes N}}(\x)\right|\;dF_t(\x)\;dt
    \leq& C_T \left([\Ent^N(F_0)]_++1+\frac{1}{N\e^{d+2}}\right)^{1/2} \\
    &+  L_T \left(C_T + \int_0^T M_2(\varrho_t)\;dt\right)^{1/2}.
\end{split}
\end{equation}

Plugging in the estimates into \eqref{eq:Re;prelimbd},
\begin{align*}
\int_0^T R_{\e,F_t}^N[\rho_t]\;dt \leq C_T M_T \e  &\left(\int_0^T \|\nabla U'(\rho_t)\|_{L^\infty}\;dt +  \left([\Ent^N(F_0)]_++1+\frac{1}{N\e^{d+2}}\right)^{1/2}\right.
\\ &\left.  + (M_T+\|D^2 V\|_{L^\infty})\left(1 + \int_0^T M_2(\varrho_t)\;dt\right)^{1/2}\right).
\end{align*}
In the above, $C_T$ does not depend on $\varrho_{\bdot}$; to simplify the statement, we absorb constants appropriately to deduce \eqref{eq:ReN;ubd}.
\end{proof}

The main result of Section~\ref{sec:BuEN}, Theorem~\ref{thm:ddtBUeN}, then follows immediately.
\begin{proof}[Proof of Theorem~\ref{thm:ddtBUeN}]
    Under the assumptions of Theorem~\ref{thm:ddtBUeN}, Lemmas~\ref{lem:Ce;ubd} and~\ref{lem:Re;ubd} apply. Thus, the  error terms in Proposition~\ref{prop:ddtEUN} can be replaced with their upper bounds, which lead to \eqref{eq:ddtBUeN}.
\end{proof}
\bigskip

\section{The moderate-interaction limit for the porous medium equation}\label{sec:PME}
In this section, we restrict our attention to the internal energy density of the type~\eqref{def:Um}
\[U_m(s)=\frac{s^m}{m-1} \quad\text{ for } m\geq 2\]
for clarity of the presentation; see Remark~\ref{rmk:pme;generalization} for discussion of possibilities for generalization.

When $m=+\infty$, internal energy functional $\U_\infty:\P(\R^d)\rightarrow [0,+\infty]$ is defined as
\begin{equation}\label{def:Uinfty}
    \U_\infty(\varrho)=
    \begin{cases}
        0 &\text{ if } \varrho=\rho\;d\Leb^d \text{ and }\|\rho\|_{L^\infty(\R^d)}\leq 1,\\
        +\infty &\text{ otherwise.}
    \end{cases}
\end{equation}
We make explicit the dependence of the energy functionals on the exponent $m\in[2,+\infty]$ and viscosity $\sigma\geq 0$, and write
\begin{equation}\label{def:Emsig}
    \E_{m,\sigma}(\varrho)= \U_m(\varrho)+\V(\varrho)+\sigma\Ent(\varrho).
\end{equation}

For each $\sigma_N>0$ and $2\leq m_N <+\infty$, we consider the interacting particle equation
\begin{equation}\label{eq:f;Liouville;Um}
\partial_t F_t^N(\x)=\sum_{i=1}^N \left[\nabla_{x^i}\cdot(F_t^N(\x)((\nabla K_{\e_N}\ast U_{m_N}'(h_{\e_N,\x}^N))(x^i)+\nabla V(x^i))+\sigma_N \Delta_{x^i}F_t^N(\x)\right] 
\end{equation}
with suitable initial data $\varrho_0^{\otimes N}$ in the narrow trace sense, which, as we have established in Section~\ref{sec:particle;GF}  (Proposition~\ref{prop:EeN;geocvx}), is the unique $W_{2,N}$-gradient flow of the energy functional
\begin{equation}\label{def:Eemsig}
    \E^N(F^N):=\E_{\e_N,m_N,\sigma_N}^N(F^N)= \int_{(\R^d)^N}\int_{\R^d} U_{m_N}(K_{\e_N}\ast\mu_{\x}^N(y))\;dy\;dF^N(\x) + \V^N(F^N) + \sigma_N\Ent^N(F^N).
\end{equation}
We show that, for any $(\e_N)_{N\in\N}$ satisfying
\begin{equation}\label{cond:eN}
N\e_N^d\rightarrow +\infty \text{ and } \e_N\rightarrow 0 \text{ as } N\rightarrow\infty,
\end{equation}
with appropriate choices of the parameters $m_N\rightarrow m_\ast\in[2,+\infty]$ and $\sigma_N\rightarrow \sigma_\ast\geq 0$, the empirical measure $\mu_{\x}^N$ under the law $(F_t^N)_{t\geq 0}$ converges to $(\varrho_t^{\sigma_\ast,m_\ast})_{t\geq 0}$, which, when $m_\ast <+\infty$, is the solution of the (viscous) porous medium equation with drift, 
\begin{equation}\label{eq:vPME;sig,m}
    \partial_t\varrho_t = \nabla\cdot(\varrho_t\nabla V)+\Delta\varrho_t^m+\sigma\Delta\varrho_t 
\end{equation}
with suitable initial data $\varrho_0\in\P_2^r(\R^d)$ and parameters $(\sigma,m)=(\sigma_\ast,m_\ast)$; when $m=+\infty$, the limit is characterized by the equation \eqref{eq:rho;minfty} additionally involving pressure variable $p_\infty$,
\begin{equation*}
    \begin{cases}
        \partial_t\varrho_t =\nabla\cdot(\varrho_t \nabla V)+\sigma\Delta\varrho_t+\Delta p_\infty,
        \\ 0\leq \rho_t\leq 1,\quad p_\infty\geq 0,
        \\ p_\infty(1-\rho_t)=0
    \end{cases}
\end{equation*}
with $\sigma=\sigma_\ast$.
The solutions to \eqref{eq:vPME;sig,m}-\eqref{eq:rho;minfty} are rigorously understood as $W_2$-gradient flows of $\E_{m,\sigma}$.

Our strategy is to apply Theorem~\ref{thm:ddtBUeN} to obtain a Gronwall estimate on $\B_{U_{m},\e,\sigma}^N$. When $m<+\infty$, the osmotic pressure $P_m$ \eqref{def:P} is a multiple of the internal energy density $U_m$:
\begin{equation}\label{eq:Pm}
    P_m(s)= s^m= (m-1)U_m(s).
\end{equation}
Thus, once the the reference solution $(\varrho_t^{\sigma,m})_{t\geq 0}$ has appropriate global regularity each finite-time horizon, the estimate \eqref{eq:ddtBUeN} yields the Gronwall estimate on $\B_{U_m,\e,\sigma}^N$. However, we can only hope for such global regularity when $\sigma>0$; it is well-known that the porous medium equation starting with compactly supported initial data remains to be compactly supported, and the pressure variable fails to be $C^{1,1}$ across its free boundary in finite time, even if it is given so initially. Thus, in order to establish convergence to the porous medium equation with a drift (i.e. $\sigma=0$), we will need suitable $\sigma_N>0$ for each $N\in\N$, and have the viscosity vanish as $N\rightarrow\infty$. Similarly, as the osmotic pressure $P_m$ can be controlled by the internal energy density only for finite powers, our results for the stiff limit $m=+\infty$ will be obtained by introducing suitable $m_N<+\infty$ for each $N\in\N$ and taking limit as $N\rightarrow\infty$. Same idea also applies to general initial data $\varrho_0$ that may be compactly supported.

To simplify the proof of regularity of the reference solutions of \eqref{eq:vPME;sig,m}, we also impose the following assumption on the potential $V$ in this section
\begin{assumption}\label{ass:V}
    $V\in\R^d\rightarrow\R$ is bounded from below, and $\nabla V \in C^{1,\alpha}$ for some $\alpha>0$.
\end{assumption}

The remainder of this section is organized as follows. We begin by proving several necessary ingredients for the Gronwall argument in Section~\ref{ssec:PME;prelim}. First, Lemma~\ref{lem:BUm;coercive} states that  $\B_{U_m,\e,\sigma}^N$ is coercive, ensuring that $\B_{U_m,\e,\sigma}^N(F_t^N||\varrho_t)$ vanishing in the limit provides closeness of the solutions in a meaningful sense. Second, Lemma~\ref{lem:initialization} establishes that, for suitable initial data $\varrho_0$, independent sampling of initial data ensures that $\B_{U_m,\e_N,\sigma}^N$ vanishes whenever $(\e_N)_{N\in\N}$ satisfies \eqref{cond:eN}. Third, Lemma~\ref{lem:vPME_regularity;Rd} shows that the solution of the viscous porous medium equation with drift indeed possess the required global regularity.

Then, Section~\ref{ssec:PME;Rd} combines these results with Theorem~\ref{thm:ddtBUeN} to first establish the convergence of empirical law of the interacting particles obeying~\eqref{eq:f;Liouville;Um} to the solution of the viscous porous medium equation with drift, \eqref{eq:vPME;sig,m}. Then, Theorem~\ref{thm:PME;Rd} shows that we can select appropriate sequences $\sigma_N$, $m_N$, and $\varrho_{0,N}$ to obtain convergence to a broader range of initial data and limiting equations, including the cases $\sigma=0$ and $m=+\infty$.

\subsection{Preliminaries}\label{ssec:PME;prelim}
In this section, we establish several preliminary results necessary for the Gronwall argument, namely the coercivity of $\B_{U_m,\e}^N$ (Lemma~\ref{lem:BUm;coercive}), upper bound on $\B_{U_m,\e}^N(\varrho_0^{\otimes N}||\varrho_0)$ for suitable initial data $\varrho_0$ (Lemma~\ref{lem:initialization}), and suitable global regularity of the solution of the viscous porous medium equation with drift~\eqref{eq:vPME;sig,m} (Lemma~\ref{lem:vPME_regularity;Rd}).

The simple observation underlying the first two lemmas concerning $\B_{U_m,\e,\sigma}^N$ is the following: by the Taylor remainder Theorem, note
\begin{equation}\label{eq:BUm;taylor}
\begin{split}
        B_{U_m}(s;r)=U_m(s)-U_m(r)-U_m'(r)(s-r) =& (s-r)^2\int_0^1 (1-\theta) U_m''(r+\theta(s-r))\;d\theta \\
        =& m (s-r)^2 \int_0^1 (1-\theta)(r+\theta(s-r))^{m-2}\;d\theta.
\end{split}
\end{equation}
By estimating the integral on the right-hand side from above and below, we will establish lower and upper bounds on $\B_{U_m,\e_N,\sigma_N}$; the lower bound will yield coercivity in Lemma~\ref{lem:BUm;coercive}, and the upper bound will be used in Lemma~\ref{lem:initialization} to show that the generalized modulated free energy vanishes under i.i.d. sampling of the initial data for the interacting particle system.

\begin{lemma}\label{lem:BUm;coercive}
Let $m\geq 2$, $N\in\N$, $\e>0$, $\sigma\geq0$. Then, for any $F^N\in\P_2((\R^d)^N)$ and $\varrho\in\P_2^r(\R^d)$,
\begin{equation}\label{eq:BUm;coercive}
     \B_{U_m,\e,\sigma}^N(F^N||\varrho)\geq \frac{1}{m-1}\int_{(\R^d)^N} \|h_{\e,\x}^N-\rho\|_{L^m}^m\;dF^N(\x) + \sigma\H^N(F^N||\varrho^{\otimes N}).
\end{equation}
\end{lemma}

\begin{proof}
    From \eqref{eq:vPME;sig,m}, it suffices to show that
    \begin{equation}\label{eq:intbd}
        \int_0^1 (1-\theta)(r+\theta(s-r))^{m-2}\;d\theta\geq \frac{1}{m(m-1)}|s-r|^{m-2}.
    \end{equation}
    Indeed, if \eqref{eq:intbd}, we obtain \eqref{eq:BUm;coercive} immediately from integrating:
    \begin{align*}
        \B_{U_m,\e,\sigma}^N(F^N||\varrho) =& \int_{(\R^d)^N} \int_{\R^d} B_{U_m}(h_{\e,\x}^N(y);\rho(y))\;dy\,dF^N(\x) + \sigma \H^N(F||\varrho^{\otimes N})\\
        &\geq \frac{1}{m-1}\int_{(\R^d)^N}\int_{\R^d}|h_{\e,\x}^N(y)-\rho(y)|^{m}\;dy\,dF^N(\x)+ \sigma \H^N(F||\varrho^{\otimes N}).
    \end{align*}

    We verify \eqref{eq:intbd} by considering two separate cases. First, suppose $ 0\leq r\leq s$. Then, $r+\theta(s-r)\geq \theta(s-r)$, and thus
    \begin{align*}
        \int_0^1 (1-\theta)(r+\theta(s-r))^{m-2}\;d\theta \geq \int_0^1 (1-\theta)(\theta(s-r))^{m-2}\;d\theta =\frac{1}{m(m-1)}|s-r|^{m-2}.
    \end{align*}
    On the other hand, if $s<r$, write $\tilde r = r-s>0$ and note
    \[r+\theta(s-r)=\tilde r+s - \theta\tilde r = s+(1-\theta)\tilde r \geq (1-\theta)\tilde r.\]
    Therefore
    \begin{align*}
        \int_0^1 (1-\theta)(r+\theta(s-r))^{m-2}\;d\theta \geq \int_0^1 (1-\theta)(1-\theta)^{m-2}\tilde r^{m-2} = \frac{1}{m}\tilde r^{m-2} \geq \frac{1}{m(m-1)}|s-r|^{m-2}.
    \end{align*}
    This concludes the proof.

\end{proof}

We now use the lower bound on $B_{U_m}$ from \eqref{eq:BUm;taylor} to show that $\B_{U_m,\e_N,\sigma_N}^N(F^N||\varrho)$ vanishes as $N\rightarrow\infty$ when $F=\varrho^{\otimes N}$, as long as $N\e_N^d\rightarrow\infty$ and $\e_N\rightarrow 0$. In the case $m=2$ and $\sigma_N\equiv 0$, this has  been established by Oelschl\"{a}ger~\cite[Section 3.B, equation (4.2)]{Oelschlager90JDE} by direct calculations.
\begin{lemma}[Initialization]\label{lem:initialization}
Let $m\geq 2$, and let $K\geq 0$ be a smooth compactly supported mollifier with total mass $1$. Let $\varrho\in\P(\R^d)$ with its density $\rho\in L^m(\R^d)$. Then for every sequence $(\e_N)_{N\in\N}$ satisfying $N\e_N^d\geq 1$, $\e_N\leq 1$ and \eqref{cond:eN},
\[N \e_N^d \rightarrow +\infty \text{ and } \text{ as } N\rightarrow\infty,\]
and any sequence $\sigma_N\geq0$, we have
\begin{equation}\label{eq:initialization}
    \B_{U_m,\e_N,\sigma_N}^N(\varrho^{\otimes N}||\varrho)  \rightarrow 0 \text{ as } N\rightarrow\infty.
\end{equation}
Moreover, 
\begin{equation}\label{eq:UeNrhoN;ubd}
    \U_\e^N(\varrho^{\otimes N}) \leq C_{m,K}\left(\|\rho\|_{L^m}^m + (N\e^d)^{1-m} + (N\e^d)^{-m/2} \|\rho\|_{L^{m/2}}^{m/2}\right).
\end{equation}

If, in addition $\rho\in W^{1,m}(\R^d)$ and $N\e_N^d\geq 1$, then there exists a constant $C_{m,K,\rho}>0$ such that
\begin{equation}\label{eq:initialization;rate}
    \B_{U_m,\e_N,\sigma_N}^N(\varrho^{\otimes N}||\varrho) \leq C_{m,K,\rho}\left(\e_N^2+\frac{1}{N\e^d}\right)
\end{equation}
\end{lemma}

\begin{proof}
    Throughout this proof, we write $\Ex$ for the expectation under $\x=(X^1,X^2,\cdots,X^N)\sim\varrho^{\otimes N}$, corresponding to i.i.d sampling of each $X^i$ from the law $\varrho$. In this notation,
    \[\B_{U_m,\e_N,\sigma_N}^N(\varrho^{\otimes N}||\varrho) = \Ex \left[\int_{\R^d} B_{U_m}(h_{\e,\x}^N(y);\rho(y))\;dy\right]+ \sigma\H(\varrho^{\otimes N}||\varrho^{\otimes N}),\]
     and 
    \[\U_{\e_N}^N(\varrho^{\otimes N}) = \frac{1}{m-1} \Ex\|h_{\e_N,\x}^N\|_{L^m}^m \]
    
    As the relative entropy term is identically zero regardless of $\sigma_N$, without loss of generality we may assume $\sigma_N\equiv 0$.
    \medskip
    
    \noindent\emph{Step 1.}
    Note 
    \begin{align*}
    \int_0^1 (1-\theta)(r+\theta(s-r))^{m-2}\;d\theta &\leq \int_0^1(1-\theta) (\max\{s,r\})^{m-2}\;d\theta 
          \\&\leq \frac{1}{2}(s^{m-2}+r^{m-2}).
    \end{align*}
    Let $h,g\in L_m(\R^d)$ be nonnegative. By the above bound, \eqref{eq:BUm;taylor}, and H\"{o}lder's inequality with exponent $m/2$, 
    \begin{align*}
        \int_{\R^d} B_{U_m}(h;g)\;dy \leq&  \frac{m}{2}\int_{\R^d} (h-g)^2 \left(h^{m-2}+g^{m-2}\right)\;dy \\
        \leq& \frac{m}{2} \left(\|h\|_{L^m}^{m-2}+\|g\|_{L^m}^{m-2}\right) \|h-g\|_{L^m}^2.
    \end{align*}
    Fix $g=\rho\in L^1(\R^d)\cap L^m(\R^d)$, $h=h_{\e_N,\x}^N$, integrate with respect to $\varrho^{\otimes N}$, and apply H\"{o}lder's inequality with exponent $\frac{m}{m-2}$ (corresponding to $+\infty$ when $m=2$) to obtain
    \begin{equation}\label{eq:BumN;Holderbd}
    \begin{split}
        &\B_{U_m,\e_N,0}^N (\varrho^{\otimes N}||\varrho) = \Ex \int_{\R^d} B_{U_m}(h_{\e_N,\x}^N(y);\rho(y))\;dy
        \\ &\leq \frac{m}{2}  \left(\Ex \|h_{\e_N,\x}^N\|_{L^m}^{m-2} \|h_{\e_N,\x}^N-\rho\|_{L^m}^2
         +  \Ex \|\rho\|_{L^m}^{m-2} \|h_{\e_N,\x}^N-\rho\|_{L^m}^2\right)
        \\ &\leq \frac{m}{2} \left(\left(\Ex \|h_{\e_N,\x}^N\|_{L^m}^{m}\right)^{\frac{m-2}{m}}+\|\rho\|_{L^m}^{m-2}\right) \left(\Ex\|h_{\e_N,\x}^N-\rho\|_{L^m}^m\right)^{2/m}.
    \end{split}
    \end{equation} 
    \medskip

    \noindent\emph{Step 2.}
    As $\rho\in L^m(\R^d)$ and
    \begin{equation}\label{eq:Lm=<2m-1}
    \begin{split}
    \|h_{\e_N,\x}^N\|_{L^m}^m =& \|(h_{\e_N,\x}^N - K_{\e_N}\ast\rho)+K_{\e_N}\ast\rho\|_{L^m}^m  \\
    \leq& 2^{m-1} \left(\|h_{\e_N,\x}^N-K_{\e_N}\ast\rho\|_{L^m}^m +\|K_{\e_N}\ast\rho\|_{L^m}^m\right),
    \end{split}
    \end{equation}
    the desired result \eqref{eq:initialization} follows from
    \begin{equation}\label{eq:KDE}
    \Ex\|h_{\e_N,\x}^N-\rho\|_{L^m}^m\rightarrow 0 \text{ as } N\e_N^d\rightarrow +\infty \text{ and } \e_N\rightarrow 0.
    \end{equation}
    While \eqref{eq:KDE} is known (see for instance~\cite[Theorem 1 (i)]{Ahmad1982}), as we could not find a standard reference, we include here a short proof for completeness, which will also clarify the rate of convergence.
    
    As
    \begin{equation}\label{eq:KDE;triangle}
    \Ex\|h_{\e_N,\x}^N-\rho\|_{L^m}^m\leq 2^{m-1} \left(\Ex\|h_{\e_N,\x}^N-K_{\e_N}\ast\rho\|_{L^m}^m + \|K_{\e_N}\ast\rho-\rho\|_{L^m}^m\right),
    \end{equation}
    and the second term on the right-hand side vanishes whenever $\e_N\rightarrow 0$, it suffices to show that $\Ex\|h_{\e_N,\x}^N-K_{\e_N}\ast\rho\|_{L^m}^m$ vanishes.
    
    To this end, let
    \[Z^i(y):=K_\e(y-X^i)-K_\e\ast\rho(y)= K_\e(y-X^i)-\Ex K_\e(y-X^i),\]
    Then, applying Rosenthal's inequality to $Z^i(y)$~\cite[Theorem 9.1]{Gut2013}, for $m\geq 2$ (where $m=2$ case follows from direct  calculations), there exists a constant $C_m>0$ depending only on $m$ such that
    \begin{align*}
        \Ex\|h_{\e_N,\x}^N-K_{\e_N}\ast\rho\|_{L^m}^m =& \int_{\R^d}\Ex \left|\frac1N\sum_{i=1}^N Z^i(y)\right|^m \;dy
        \\ \leq& C_m \int_{\R^d}\left(N^{1-m}\Ex|Z^1(y)|^m + N^{-m/2}(\Ex|Z^1(y)|^2)^{m/2}\right)\;dy.
    \end{align*}
    Since
    \[\Ex|Z^1(y)|^m \leq 2^{m-1} (\Ex (K_{\e_N}(y-X_1))^m+(\Ex K_{\e_N}(y-X_1))^m) \leq 2^m \Ex (K_{\e_N}(y-X_1))^m,\]
    we have
    \begin{align*}
        \int_{\R^d} \Ex|Z^1(y)|^m\;dy \leq 2^m \int_{\R^d}\int_{\R^d}|K_{\e_N}(y-x^1)|^m\rho(x^1)\;dx^1\;dy = 2^m\|K_{\e_N}\|_{L^m}^m = 2^m \e_N^{-d(m-1)}\|K\|_{L^m}^m.
    \end{align*}
    Similarly,
    \[\Ex|Z^1(y)|^2 \leq \Ex|K_{\e_N}(y-X^1)|^2 = (K_{\e_N}^2\ast\rho)(y),\]
    and thus, by Young's convolution inequality,
    \begin{align*}
        \int_{\R^d} (\Ex|Z^1(y)|^2)^{m/2}\;dy \leq \|K_{\e_N}^2\ast \rho\|_{L^{m/2}}^{m/2} \leq& \|K_{\e_N}^2\|_{L^1(\R^d)}^{m/2}\|\rho\|_{L^{m/2}(\R^d)}^{m/2} 
        \\=&\e_N^{-dm/2}\|K\|_{L^2(\R^d)}^m\|\rho\|_{L^{m/2}(\R^d)}^{m/2}.
    \end{align*}
    Thus, replacing $C_m$ with $C_{m,K}$ to absorb constants including $\|K\|_{L^m}^m,\|K^2\|_{L^2}^m$, we have
    \begin{equation}\label{eq:ELmdiff}
    \begin{split}
        \Ex\|h_{\e_N,\x}^N-K_{\e_N}\ast\rho\|_{L^m}^m
         \leq& C_{m,K} \left(N^{1-m} \e_N^{-d(m-1)}+N^{-m/2}\e_N^{-dm/2} \|\rho\|_{L^{m/2}(\R^d)}^{m/2}\right) \\
         =& C_{m,K} \left( (N\e_N^{d})^{-(m-1)}+ \|\rho\|_{L^{m/2}(\R^d)}^{m/2} (N\e_N^d)^{-m/2}\right).
    \end{split}
    \end{equation}
    As $\rho\in L^1(\R^d)\cap L^m(\R^d)$ by assumption, its $L^{m/2}(\R^d)$ is finite, and the right-hand side vanishes whenever $N\e_N^d\rightarrow\infty$.
    \medskip

    \noindent\emph{Step 3.}
    To obtain the upper bound \eqref{eq:UeNrhoN;ubd} on $\U_{\e_N}^N(\varrho^{\otimes N})$, we apply \eqref{eq:Lm=<2m-1} and Young's convolution inequality to note that 
    \begin{align*}
        \U_{\e_N}^N(\varrho^{\otimes N}) = \frac{1}{m-1} \Ex\|h_{\e_N,\x}^N\|_{L^m}^m \leq& \frac{2^{m-1}}{m-1}\left(\Ex\|h_{\e_N,\x}^N-K_{\e_N}\ast\rho\|_{L^m}^m +\|K_{\e_N}\ast\rho\|_{L^m}^m\right)
        \\ \leq& \frac{2^{m-1}}{m-1}\left(\Ex\|h_{\e_N,\x}^N-K_{\e_N}\ast\rho\|_{L^m}^m +\|\rho\|_{L^m}^m\right).
    \end{align*}
    Then, \eqref{eq:UeNrhoN;ubd} follows immediately from \eqref{eq:ELmdiff} and modifying $C_m$.
    \medskip

    \noindent\emph{Step 4.} It remains to show \eqref{eq:initialization;rate} under the additional assumptions $\rho\in W^{1,m}(\R^d)$ and $N\e_N^d\geq 1$. Combining \eqref{eq:BumN;Holderbd}, \eqref{eq:KDE;triangle}, we have
    \begin{align*}
        \B_{U_m,\e_N,0}^N(\varrho^{\otimes N}||\varrho) \leq& 2m\left(\left(\Ex \|h_{\e_N,\x}^N\|_{L^m}^{m}\right)^{\frac{m-2}{m}}+\|\rho\|_{L^m}^{m-2}\right)\\
        \cdot&\left(\Ex\| h_{\e_N,\x}^N-K_{\e_N}\ast\rho\|_{L^m}^m+ \|K_{\e_N}\ast\rho-\rho\|_{L^m}^m\right)^{2/m}.
    \end{align*}
    As $\rho\in W^{1,m}(\R^d)$ and $K_\e$ is supported in $B(0,\e)$,
    \begin{align*}
        \|K_{\e_N}\ast\rho-\rho\|_{L^m} \leq \e C_K \|\nabla\rho\|_{L^m}.
    \end{align*}
    Recalling that \eqref{eq:UeNrhoN;ubd} provides a uniform bound on $\Ex \|h_{\e_N,\x}^N\|_{L^m}^{m}$ when $N\e_N^d\geq 1$, and applying \eqref{eq:ELmdiff} to the term $\Ex\| h_{\e_N,\x}^N-K_{\e_N}\ast\rho\|_{L^m}^m$, we obtain,
    \begin{align*}
        \B_{U_m,\e_N,0}^N(\varrho^{\otimes N}||\varrho)\leq C_{m,K,\rho} \left( (N\e_N^d)^{-(m-1)}+(N \e_N^d)^{-m/2}+\e_N^m\right)^{2/m}.
    \end{align*}
    As $N\e_N^d\geq 1$ and $m\geq 2$, $(N\e_N^d)^{-(m-1)}\leq (N\e_N^d)^{-m/2}$. Thus we conclude by applying the elementary inequality $(a+b)^{2/m}\leq a^{2/m}+b^{2/m}$.
    
\end{proof}

We conclude this subsection by studying the Hessian of the pressure associated to the solution of the viscous porous medium equation with drift. The challenge comes from that the pressure includes the logarithm of the solution
\[p_{\varrho_t}=U_m'(\rho_t)+ V + \sigma\log\rho_t.\]
Thus we need a global bound on $D^2\log\rho_t$ to control Hessian of the pressure for our arguments ( see \eqref{cond:ddtBueN;Hesscond}), which does not follow from the standard parabolic regularity theory. As the proof of this global bound is disjoint from the main arguments of this manuscript, we include here only the statement, and delay the proof to Appendix~\ref{app:PMEreg;pf}. We also note that this the only result requiring $\|\nabla V\|_{L^\infty},\;[\Delta V]_{C^\alpha}$ to be finite. It appears that the uniform boundedness of $\nabla V$ may be removed by using ideas of Krylov and Priola~\cite{KrylovPriola2010}, but we do not pursue this idea in this paper in favor of simplicity.

\begin{lemma}\label{lem:vPME_regularity;Rd}
Let $V$ satisfy Assumption~\ref{ass:V}, namely that it is bounded from below and
\[\|\nabla V\|_{L^\infty}, \|D^2 V\|_{L^\infty}, [\Delta V]_{C^{\alpha}}<+\infty.\]
Let $\varrho_0\in \P_2^r(\R^d)$ and suppose its Lebesgue density $\rho_0$ satisfies
\begin{equation}\label{cond:rho0;vPME}
    \rho_0>0 \text{ and } \nabla\log\rho_0\in C^{1,\alpha}(\R^d).
\end{equation}
Let $\sigma>0$, $m\geq 2$, and let $\varrho_{\bdot}^{\sigma,m}$ solve viscous porous medium equation with drift \eqref{eq:vPME;sig,m} with initial data $\varrho_0$.
\medskip

Then, for each $T>0$,
\begin{equation}\label{eq:vPME;Hessbd}
    \sup_{t\leq T}\|D^2 p_{\varrho_t^{\sigma,m}}\|_{L^\infty}+\|D^2 U_m'(\rho_t^{\sigma,m})\|_{L^\infty}<+\infty.
\end{equation}
\end{lemma}

\subsection{Convergence to the limiting equations}\label{ssec:PME;Rd}
We now turn to the question of convergence of the empirical measure $\mu_{\x}^N$ under the law $\x\sim F_t^N$ to $\rho_t^{\sigma,m}$. We will characterize this convergence in terms of the {\it bounded-Lipschitz} distance,
\begin{equation}\label{def:dBL}
    d_{\bl}(\mu,\nu) := \sup\left\{\int_{\R^d} \varphi\;d(\mu-\nu):\;\|\varphi\|_{L^\infty}, \|\varphi\|_{\lip}\leq 1\right\},
\end{equation}
which metrizes the narrow convergence of measures in $\P(\R^d)$. We note that from the dual characterization of the 1-Wasserstein distance, one can immediately deduce $d_{\bl}\leq W_1$; in particular, $d_{\bl}$ is always less than or equal to $W_2$.

Applying the energy dissipation inequality, Theorem~\ref{thm:ddtBUeN}, and using results from Section~\ref{ssec:PME;prelim}, we first establish the convergence of the interacting particle system associated to \eqref{eq:f;Liouville;Um} to the solution of the viscous porous medium equation with drift.
\begin{theorem}\label{thm:vPME;Rd}
Let $m\geq 2$, $U_m(s)=\frac{s^m}{m-1}$, and $\sigma>0$. Let $V$ satisfy Assumption~\ref{ass:V}. 

Let $(\varrho_t^{\sigma,m})_{t\geq 0}$ be the gradient flow of the viscous porous medium equation with drift \eqref{eq:vPME;sig,m}
\[\partial_t\varrho_t^{\sigma,m}=\nabla\cdot(\varrho_t^{\sigma,m}\nabla V)+\Delta(\varrho_t^{\sigma,m})^m + \sigma\Delta\varrho_t^{\sigma,m} \text{ in } (0,+\infty)\times\R^d\]
with initial data $\varrho_0\in\P_2^r(\R^d)\cap D(\Ent)$, with its Lebesgue-density $\rho_0\in L^m(\R^d)$ satisfying the conditions \eqref{cond:rho0;vPME}
\[ \rho_0 > 0 \text{ and } \nabla\log\rho_0\in C^{1,\alpha}(\R^d) \text{ for some } \alpha>0.\]

Let $F_{\bdot}\in AC_{loc}^2([0,+\infty);\P_2((\R^d)^N))$ be the solution of \eqref{eq:f;Liouville;Um} with initial data $F_0=\varrho_0^{\otimes N}$ and $\sigma_N\equiv \sigma$. Then, for every sequence $\e_N\rightarrow 0 $ satisfying \eqref{cond:eN}
\[ N \e_N^d \rightarrow +\infty \text{ as } N\rightarrow\infty,\]
we have, for any $T>0$, there exists a constant $C_T=C_T(m,\sigma,\varrho_0)>0$ such that
\begin{equation}\label{eq:BUmN;Gronwallbd}
    \sup_{t\leq T}\B_{U_m,\e_N,\sigma}^N(F_t^N||\varrho_t^{\sigma,m}) \leq  C_T\left(\e_N + \frac{1}{\sqrt{N\e_N^d}}\right).
\end{equation}
In particular,
\begin{equation}\label{eq:LmN;bd}
    \sup_{t\leq T}\int_{(\R^d)^N}\int_{\R^d} |h_{\e_N,\x}^N-\rho_t^{\sigma,m}|^m\;dy\;dF_t(\x)\leq C_T\left(\e_N+ \frac{1}{\sqrt{N\e_N^d}}\right)
\end{equation}
and
\begin{equation}\label{eq:muxN;dBL}
    \sup_{t\leq T}\int_{(\R^d)^N} d_{\bl}(\mu_{\x}^N,\varrho_t^{\sigma,m})\;dF_t^N(\x) \rightarrow 0 \text{ as } N\rightarrow\infty.
\end{equation}
\end{theorem}

\begin{remark}\label{rmk:vPME;Rd}
   We remark that \eqref{eq:muxN;dBL} implies that $F_t^N$ is {\it $\varrho_t$-chaotic.} for every $t\geq 0$, Note that $F_t^N$ is symmetric in the $N$ particles for all $t\geq 0$, as $F_0^N=\varrho_0^{\otimes N}$ and the $N$-particle dynamics are both symmetric. Thus, by the standard equivalence in the propagation of chaos literature (see, for instance ~\cite[Proposition 2.2]{Sznitman91}), the statement that $F_t^N$ is  $\rho_t$-chaotic is equivalent to saying that
    \[F_t^N\left(\left\{\x\in (\R^d)^N: d_{\bl}(\mu_{\x}^N,\rho_t)>s \right\}\right)\rightarrow 0 \text{ as } N\rightarrow +\infty \text{ for any } s>0.\]
    Of course, this is implied by \eqref{eq:muxN;dBL}, which is uniform over each finite time horizon.
\end{remark}

\begin{proof}
    
    We first verify that the hypotheses of Theorem~\ref{thm:ddtBUeN}
    As $m\geq 2$, $U_m$ satisfies Assumption~\ref{ass:McCann} (i) and (iii), as shown by McCann~\cite{McCann97}, whereas simply setting $m \geq 2$ immediately implies that it is superlinear at infinity, as well as $C^2$ on $[0,+\infty)$, verifying  (ii). Assumption~\ref{ass:U;growth} is straightforward to verify.

    By Lemma~\ref{lem:vPME_regularity;Rd}, the initial condition \eqref{cond:rho0;vPME} guarantees that, for each $T>0$
    \[\sup_{t\leq T}\|D^2 p_{\varrho_t^{\sigma,m}}\|_{L^\infty} + \|D^2 U_m'(\rho_t^{\sigma,m})\|_{L^\infty}<+\infty.\]
    As $\sup_{t\leq T}\|U'_m(\rho_t^\sigma)\|_{L^\infty} <+\infty$, by standard interpolation we may replace $M_T$ from \eqref{cond:ddtBueN;Hesscond} with
    \begin{equation}\label{def:MT;sig,m}
        M_T:=\sup_{t\leq T}\|D^2 p_{\varrho_t^{\sigma,m}}\|_{L^\infty} + \|D^2 U_m'(\rho_t^{\sigma,m})\|_{L^\infty}+\|\nabla U'_m(\rho_t^{\sigma,m})\|_{L^\infty} <+\infty;
    \end{equation}
    without loss of generality, we let $M_T\geq 1$. 
    
    As $m\geq 2$ and $\sigma>0$ are fixed, in what follows we write $\varrho_t=\varrho_t^{\sigma,m}$ and $\rho_t=\rho(t,\cdot)=\rho_t^{\sigma,m}$. As we have verified the assumptions, we apply Theorem~\ref{thm:ddtBUeN} to deduce that, for any $t\leq T$, recalling $B_{P_m}=(m-1) B_{U_m}\leq m B_{U_m}$ and discarding the favorable dissipation term, 
    \begin{equation}\label{eq:vPME;Rd;pregronwall1}
    \begin{split}
        &\B_{U_m,\e_N,\sigma}^N(F_t^N||\varrho_t)-\B_{U_m,\e_N,\sigma}^N(F_0^N||\varrho_0) \leq m M_T\int_0^t \B_{U_m,\e_N,\sigma}^N(F_s^N\|\varrho_s)\;ds
        \\
        &+ C_T M_T\left(\e_N \int_0^t \|\nabla U'(\rho_s)\|_{L^\infty}\;ds
    + \left(\e_N^2[\Ent^N(\varrho_0^{\otimes N})]_+ + \e_N^2 + \frac{1}{N\e_N^d}\right)^{1/2}\right);
    \end{split}
    \end{equation}
    the constant $C_T>0$ depends only on $d,K,m$ and upper bounds on $\sigma,\E_\e^N(\varrho_0^{\otimes N}),M_2^{N}(\varrho_0^{\otimes N})$. Note that the normalized $N$-fold second moment and entropy satisfy
    \[M_2^N(\varrho_0^{\otimes N})=\int_{\R^d} |y|^2\;\rho_0(y)\;dy<+\infty \text{ and } \Ent^{N}(\varrho_0^{\otimes N})= \Ent(\varrho_0) <+\infty.\]
    Moreover, by \eqref{eq:UeNrhoN;ubd}, $\E_\e^N(\varrho_0^{\otimes N})$ is bounded above uniformly in $N$ as $N\e_N^d\rightarrow\infty$. Thus the constant $C_T$ can be chosen to be independent of $N$, with the additional dependence on $\rho_0$. Additionally using the elementary identity $\sqrt{a + b}\leq \sqrt{a}+\sqrt{b}$ for $a,b\geq 0$, we can simplify \eqref{eq:vPME;Rd;pregronwall1} to
    \begin{equation}\label{eq:vPME;Rd;pregronwall2}
    \begin{split}
        \B_{U_m,\e_N,\sigma}^N(F_t^N||\varrho_t) \leq& \B_{U_m,\e_N,\sigma}^N(F_0^N||\varrho_0)+ m M_T\int_0^t \B_{U_m,\e_N,\sigma}^N(F_s^N\|\varrho_s)\;ds 
        \\&+ C_T M_T\left(\e_N M_T T+ \e_N\sqrt{[\Ent(\rho_0)]_+ +1} + (N\e_N^d)^{-\frac12}\right).
    \end{split}
    \end{equation}
    Applying the Gronwall inequality to \eqref{eq:vPME;Rd;pregronwall2}, we obtain
    
    \begin{equation}\label{eq:vPME;Rd;gronwall1}
    \begin{split}
        &\B_{U_m,\e_N,\sigma}^N(F_t^N||\varrho_t) \\
        &\leq e^{m M_T t}\left[\B_{U_m,\e_N,\sigma}^N(\varrho_0^{\otimes N}||\varrho_0)+C_T M_T\left(\e_N M_T T+ \e_N\sqrt{[\Ent(\rho_0)]_++1} + (N\e_N^d)^{-\frac12}\right)\right].
    \end{split}
    \end{equation}
    Note that our assumptions on $\rho_0$ imply that $\rho_0\in W^{1,m}(\R^d)$. Thus \eqref{eq:initialization;rate} gives us
    \[\B_{U_m,\e_N,\sigma}^N(\varrho_0^{\otimes N}||\varrho_0)\leq C_{K,m,\rho_0}\left(\e_N^2 + (N\e_N^d)^{-\frac12}\right).\]
    Absorbing $C_{K,m,\rho_0}$ and $\Ent^{\rho_0}$ to $C_T$ and using crude upper bounds to simplify the expression, we have
    \begin{equation}\label{eq:vPME;Rd;gronwall2}
        \B_{U_m,\e_N,\sigma}^N(F_t^N||\varrho_t) \leq  C_T M_T e^{m M_T t}\left(\e_N M_T T +(N\e_N^d)^{-\frac12}\right).
    \end{equation}
    Further consolidating the constants, this immediately implies \eqref{eq:BUmN;Gronwallbd}, from which \eqref{eq:LmN;bd} follows by the coercivity, Lemma~\ref{lem:BUm;coercive}.

    Finally, by applying Jensen's inequality to \eqref{eq:LmN;bd}
    \begin{align*}
        \sup_{t\leq T} \int_{(\R^d)^N}\|h_{\e_N,\x}^N-\rho_t\|_{L^{m}}\,dF_t^N(\x) \rightarrow 0 \text{ as } N\rightarrow\infty
    \end{align*}
    Note that for each $B_R:=B(0,R)$, using that $h_{\e_N,\x}^N$ has total mass one,
    \begin{align*}
        \|h_{\e_N,\x}^N-\rho_t\|_{L^1} \leq& \int_{B_R}|h_{\e_N,\x}^N-\rho_t|\;dy + \int_{B_R^c} (h_{\e_N,\x}^N+\rho_t)\;dy
        \\ \leq& \int_{B_R}|h_{\e_N,\x}^N-\rho_t|\;dy + \left(\int_{\R^d} \rho_{t}-\int_{B_R} h_{\e_N,\x}^N\right) + \int_{B_R^c} \rho_t\;dy
        \\ \leq& 2\int_{B_R}|h_{\e_N,\x}^N-\rho_t|\;dy + 2\int_{B_R^c}\rho_t\;dy
        \\ \leq& 2 |B_R|^{1-\tfrac{1}{m}} \|h_{\e_N,\x}^N-\rho_t\|_{L^m} + 2\int_{B_R^c} \rho_t\;dy.
    \end{align*}
    As $(\varrho_t)_{t\in[0,T]}$ is a $W_2$-gradient flow of a functional $\E_{m,\sigma}$ that is semiconvex along generalized geodesics, it is in $AC^2([0,T];\P_2(\R^d))$, and thus the family is uniformly tight.
    
    Thus, taking supremum over $t\in[0,T]$ and taking $R\uparrow\infty$ above, we deduce
    \begin{align*}
        \sup_{t\leq T}\int_{(\R^d)^N} d_{\bl}(h_{\e_N,\x}^N\;dy,\rho_t)\;dF_t^N(\x) \leq \sup_{t\leq T} \int_{(\R^d)^N}\|h_{\e_N,\x}^N-\rho_t\|_{L^1}\,dF_t^N(\x) \rightarrow 0 \text{ as } N\rightarrow\infty;
    \end{align*}
    for the first inequality, we have used that the $L^1$-norm for densities coincide with the total variation distance for the corresponding measures, which controls the bounded-Lipschitz distance. Finally, noting that for any $\x\in(\R^d)^N$
    \[d_{\bl}(h_{\e_N,\x}^N\;dy,\mu_{\x}^N)\leq \e_N \int_{\R^d}|z|K(z)\;dz,\]
    we deduce \eqref{eq:muxN;dBL} by the triangle inequality.
\end{proof}

Our last goal is to consider vanishing sequence of $\sigma_N$ and/or diverging sequence of $m_N$. To this end we require the stability of the solution $(\rho_t^{\sigma,m})_{t\geq 0}$ in the parameters $\sigma,m$. Stability in each parameter is well-known in the literature: the vanishing viscosity limit is understood in broad generality~\cite{BenilanCrandall81,CockburnGripenberg99}, the stiff limit is also well-established  (see e.g. ~\cite{ CF87,GilQuiros2001,   AlexanderKimYao14,  KimPozarWoodhouse2019, CraigTopaloglu20}). 

However, it is convenient for us to have at hand stability in $W_2$  jointly in the two parameters, which will provide us with two ingredients we need for Theorem~\ref{thm:PME;Rd}, namely the uniform tightness (over parameters and $t\in[0,T]$) and locally uniform-in-time convergence in the bounded-Lipschitz metric. 

For this purpose, the $\Gamma$-convergence-like argument using the gradient flow structure is natural. This appears to be folklore (see for instance \cite[Section 1.3]{AlexanderKimYao14}) but we could not locate a proof in the literature. As the result is an immediate consequence of the stability theorem of Wasserstein gradient flows due to Ambrosio, Gigli, and Savar\'{e} \cite[Theorem 11.2.1, Stability]{AGS}, and the verifying the hypotheses is straightforward from already existing works, we delay the proof to the appendix.
\begin{lemma}\label{lem:PME;limit}
    Let $V\in C^{1,1}_{loc}(\R^d)$ be bounded from below with $\|D^2V\|_{L^{\infty}}<\infty$. 
    Fix $\sigma_\ast\in[0,+\infty)$ and $m_\ast\in[2,+\infty]$.
    Then for any sequence $\sigma_k\downarrow \sigma_\ast$ and $m_k\uparrow m_\ast$ and any initial data $\varrho_0^{\sigma_k,m_k}\in\P_2(\R^d)\cap D(\U_{m_k})\cap D(\Ent)$ and $\varrho_0^{\sigma_\ast,m_\ast}\in\P_2(\R^d)\cap D(\U_{m_\ast})\cap D(\Ent)$ such that 
    \begin{equation}\label{cond:rho0k}
        \sup_{k\in\N}\E_{m_k,\sigma_k}(\varrho_0^{m_k,\sigma_k})<+\infty \text{ and }W_2(\varrho_0^{\sigma_k,m_k},\varrho_0^{\sigma_\ast,m_\ast})\rightarrow 0 \text{ as } k\rightarrow\infty,
    \end{equation}
    we have
    \begin{equation}\label{eq:W2;rhoks}
        \sup_{t\leq T}W_2(\varrho_t^{\sigma_k,m_k},\varrho_t^{\sigma_\ast,m_\ast}) \rightarrow 0 \text{ as }\text{ } k\rightarrow\infty \quad \hbox{ for any } T>0.
    \end{equation}
\end{lemma}

\begin{theorem}\label{thm:PME;Rd}
Let $V$ satisfy Assumption~\ref{ass:V}. Let $\sigma_\ast\in[0,+\infty)$ $m_\ast\in[2,+\infty]$, and consider an initial data $\varrho_0\in\P_2^r(\R^d)\cap D(\U_{m_\ast}+\sigma_\ast\Ent)$.
% satisfying the regularity condition \eqref{cond:rho0;vPME}. 

Let $(\e_N)_{N\in\N}$ satisfy \eqref{cond:eN} and \eqref{eq:MIregime}. 
%\[N \e_N^d \rightarrow +\infty \text{ and } \e_N\rightarrow 0 \text{ as } N\rightarrow\infty.\]
Then, there exist a sequence of initial data $\varrho_{0,N}\in\P_2^r(\R^d)$ satisfying \eqref{cond:rho0k} and
sequences $(\sigma_N)_{N\in\N}$ and $(m_N)_{N\in\N}$ with
\begin{equation}\label{eq:sigma,m;lim}
    \sigma_N\downarrow \sigma_\ast \text{ and } m_N\uparrow m_\ast \text{ as } N\rightarrow\infty
\end{equation}
such that, for any $T>0$, 
\begin{equation}\label{eq:muxN;narrowconv;msig}
    \sup_{t\leq T} \int_{(\R^d)^N} d_{\bl}(\mu_{\x}^N,\varrho_t^{\sigma_\ast,m_\ast})\;dF_t^N(\x)\rightarrow 0 \text{ as } N\rightarrow\infty.
\end{equation}
where $\varrho_{\bdot}^{\sigma_\ast,m_\ast}$ solves   \eqref{eq:vPME;sig,m} with $\sigma=\sigma_\ast$ and $m=m_\ast$ (\eqref{eq:rho;minfty} when $m_\ast=+\infty$) and initial data $\varrho_0$, and $F^N_{\bdot}$ solves \eqref{eq:f;Liouville;Um} with initial data $\varrho_{0,N}^{\otimes N}$. 
\end{theorem}

\begin{proof}
    Fix a sequence $(\e_N)_{N\in\N}$ satisfying the assumptions. Then, Theorem~\ref{thm:vPME;Rd}, \eqref{eq:LmN;bd}, implies that we can fix some constant $C_N$ depending on $T,m,\sigma$ and initial data $\tilde\varrho$ satisfying~\eqref{cond:rho0;vPME} such that the solutions $F_{\bdot}^N$ and $\varrho_{\bdot}$ with initial data $\tilde\varrho^{\otimes N}$ and $\tilde\varrho$ satisfy 
    \begin{equation}\label{eq:ELm^m;bd}
        \sup_{t\leq T} \left(\int_{(\R^d)^N}\int_{\R^d} |h_{\e_N,\x}^N-\rho_t^{\sigma,m}|^m\;dy\,dF_t^N(\x)\right)^{1/m} \leq C_N(T,m,\sigma,\tilde\varrho) \rightarrow 0 \text{ as } N\rightarrow\infty.
    \end{equation}
    
    Fix any $[2,+\infty)\ni\tilde m_k\uparrow m_\ast$ and $0<\tilde\sigma_k\downarrow \sigma_\ast$. In addition, we may choose, for instance by mollifying with the normalization of the kernel $e^{-\sqrt{1+|y|^2}}$, $\tilde\varrho_0^k\in\P_2^r(\R^d)\cap D(\Ent)$ approximating $\varrho_0$ in the sense of \eqref{cond:rho0k} while satisfying the regularity condition \eqref{cond:rho0;vPME} for each $k\in\N$.
    
    Then, choose an increasing sequence $N_k\rightarrow\infty$ such that, for each $k\in\N$,
    \[C_{N}(k,\tilde m_k,\tilde\sigma_k,\tilde\varrho_0^k)\leq \frac1k \text{ for all } N\geq N_k.\]
    Moreover, as $k\rightarrow\infty$, 
    Thus, let
    \[m_N= \tilde m_k, \quad \sigma_N= \tilde\sigma_k, \quad \varrho_{0,N}=\tilde\varrho_0^k\qquad \text{ whenever } N_k \leq N<N_{k+1}.\]
    Then, by \eqref{eq:ELm^m;bd} and Jensen's inequality, $(F_t^N)_{t\geq 0}$ with initial data $\varrho_{0,N}^{\otimes N}$ and $\varrho_t^{\sigma_N,m_N}$ with initial data $\varrho_{0,N}$ satisfy
    \begin{align*}
        \sup_{t\leq k} \int_{(\R^d)^N}\|h_{\e_N,\x}^N-\rho_t^{\sigma_N,m_N}\|_{L^{m_N}(\R^d)}\,dF_t^N(\x) \leq \frac1k \text{ for any } N_{k}\leq N < N_{k+1}.
    \end{align*}
    By \eqref{eq:W2;rhoks} from Lemma~\ref{lem:PME;limit}, $(\varrho_t^{\sigma_N,m_N})_{t\leq T}$ is uniformly tight, and moreover
    \[\sup_{t\leq T}d_{\bl}(\varrho_t^{\sigma_N,m_N},\varrho_t^{\sigma_\ast,m_\ast})\leq \sup_{t\leq T }W_2(\varrho_t^{\sigma_N,m_N},\varrho_t^{\sigma_\ast,m_\ast}) \rightarrow 0 \text{ as } N\rightarrow\infty.\]
    Thus, the analogous argument as in the end of the proof of Theorem~\ref{thm:vPME;Rd} yields \eqref{eq:muxN;narrowconv;msig}.
\end{proof}

\begin{remark}\label{rmk:PME;Rd}
    With more care, it should be possible to obtain convergence \eqref{eq:muxN;narrowconv;msig} for sufficiently slowly vanishing parameters $\sigma_N$ and sufficiently slowly growing parameters $m_N$, as the constant $C_N(T,m,\sigma)$ can be chosen to only depend on the lower bound on $\sigma$ and upper bound on $m$. However, in order to quantifying the rates for admissible parameters, we expect that substantial additional work is required, refining the constants and tracking the dependence of the constants in the Gronwall estimates on $\sigma,m$.
\end{remark}

We conclude this section with a remark on possible generalizations to a broader class of internal energy densities.
\begin{remark}\label{rmk:pme;generalization}
    While we have restricted our discussion to $U_m$ for clarity, we believe that our argument can be generalized to treat a broader range of internal energy densities.

    The regularity and nonnegativity requirements for $U$ in Assumptions~\ref{ass:McCann}-\ref{ass:U;growth} have been imposed to simplify the arguments, and can be relaxed.
    
    Theorem~\ref{thm:vPME;Rd} is a consequence of Theorem~\ref{thm:ddtBUeN}, which leads to a Gronwall inequality when $0\leq B_P\lesssim B_U$. A sufficient condition for $B_P\lesssim B_U$ is to require $aU-P$ to be convex for some $a>0$. Indeed, $B_{aU}-B_{P} = B_{aU-P}$, which is nonnegative when $aU-P$ is convex. 
    Regularity of the reference solution (Lemma~\ref{lem:vPME_regularity;Rd}) required for Theorem~\ref{thm:ddtBUeN}, can be generalized to a broader range of $U$ with minimal changes.

    Once the Gronwall estimate is obtained, $\B_{U,\e,\sigma}$ additionally needs to be coercive (Lemma~\ref{lem:BUm;coercive}) and vanish at initial time under desired scaling (Lemma~\ref{lem:initialization}), both of which should hold for more general $U$. The approximation argument leading to Theorem~\ref{thm:PME;Rd} is also robust.

    In particular, we expect straightforward generalization for positive sums of power-type internal energy densities $U_m$ for $m\geq 2$ , which appears in modeling biological systems~\cite{YatesParkerBaker2015,ChappelleYates2019} (see also~\cite{EberlParkerVanLoosdrecht2001}).
\end{remark}
\bigskip

\noindent\textbf{Acknowledgements.}
IK is partially supported by NSF grant DMS-2452649. SP is partially supported by the Department of Defense Vannevar Bush Faculty Fellowship, award N00014-22-1-2790 (PI: Andrew M. Stuart); SP would like to thank Franca Hoffmann and Andrew M. Stuart for their support. In the final stages of preparing this manuscript, SP benefited from access to ChatGPT through OpenAI's ChatGPT for Academic Researchers Program.
\bigskip

\noindent\textbf{Statement of AI use.}
The main ideas presented in this paper are from the authors. In particular, the key ideas of deriving the generalized modulated free energy and using it to obtain dissipation estimates were conceived between February and June 2026, and they are motivated by the previous literature, as we credit in Section~\ref{sssec:summary;ideas}. 

\medskip

The main contribution of AI is the idea behind Theorem~\ref{thm:PME;Rd}; ChatGPT-5.6 Sol suggested to take sequences of parameters without uniform estimates for the viscosity $\sigma$. This idea was then extended by the authors to address the exponent $m$ and initial data $\varrho_0$.

\medskip

The rest of the AI assistance was minor, and we list them for a complete disclosure.

Claude Opus 4.8, ChatGPT-5.5 and ChatGPT-5.6 Sol were used for literature search and cross-verifying, performing, and simplifying calculations. 

Nontrivial assistance by AI models was used in the following arguments. Claude Fable 5 was used for initial search for ways to control the remainder terms in Section~\ref{ssec:CeRe} using energy estimates, although the final form (Lemma~\ref{lem:Ent^N;dissipation}) is closer to standard techniques in the field (see for instance~\cite[Proof of Corollary 5.9]{CarrilloCraigPatacchini2019}). ChatGPT-5.6 Sol suggested the application of Rosenthal's inequality in Lemma~\ref{lem:initialization} and also the joint stability argument for Lemma~\ref{lem:PME;limit}; we believe the latter to be folklore. ChatGPT-5.6 Sol and Claude Fable 5.2 suggested the main structure of the proof of the regularity lemma~\ref{lem:vPME_regularity;Rd}, which the authors reorganized and simplified into the current form. 

ChatGPT-5.6 Sol and ChatGPT-6 Pro were used to provide feedback on a complete draft of the manuscript, which the authors have used to correct various typos and fill minor gaps in the proofs.

Outside the consultations specified above and light grammatical editing, AI models were not used to write any part of this manuscript, and the authors assume full responsibility for all content of this paper.

\bibliography{bib}

@article{YatesParkerBaker2015,
  author        = {Yates, Christian A. and Parker, Andrew and Baker, Ruth E.},
  title         = {Incorporating pushing in exclusion-process models of cell migration},
  journal       = {Physical Review E},
  volume        = {91},
  number        = {5},
  pages         = {052711},
  year          = {2015},
  doi           = {10.1103/PhysRevE.91.052711}
}

@article{ChappelleYates2019,
  author        = {Chappelle, George and Yates, Christian A.},
  title         = {Pulling in models of cell migration},
  journal       = {Physical Review E},
  volume        = {99},
  number        = {6},
  pages         = {062413},
  year          = {2019},
  doi           = {10.1103/PhysRevE.99.062413}
}

@article{EberlParkerVanLoosdrecht2001,
  author        = {Eberl, Herman J. and Parker, David F. and van Loosdrecht, Mark C. M.},
  title         = {A new deterministic spatio-temporal continuum model for biofilm development},
  journal       = {Journal of Theoretical Medicine},
  volume        = {3},
  number        = {3},
  pages         = {161--175},
  year          = {2001},
  doi           = {10.1080/10273660108833072}
}

@article{Oelschlager85,
  author        = {Oelschl{\"a}ger, Karl},
  title         = {A law of large numbers for moderately interacting diffusion processes},
  journal       = {Zeitschrift f{\"u}r Wahrscheinlichkeitstheorie und Verwandte Gebiete},
  volume        = {69},
  number        = {2},
  pages         = {279--322},
  year          = {1985},
  doi           = {10.1007/BF02450284}
}

@article{Oelschlager87,
  author        = {Oelschl{\"a}ger, Karl},
  title         = {A fluctuation theorem for moderately interacting diffusion processes},
  journal       = {Probability Theory and Related Fields},
  volume        = {74},
  pages         = {591--616},
  year          = {1987},
  doi           = {10.1007/BF00363518}
}

@article{DongGancedoNguyen2023,
  author        = {Dong, Hongjie and Gancedo, Francisco and Nguyen, Huy Q.},
  title         = {Global well-posedness for the one-phase {Muskat} problem},
  journal       = {Communications on Pure and Applied Mathematics},
  volume        = {76},
  pages         = {3912--3967},
  year          = {2023},
  doi           = {10.1002/cpa.22124}
}

@article{GurneyNisbet1975,
  author        = {Gurney, William S. C. and Nisbet, Roger M.},
  title         = {The regulation of inhomogeneous populations},
  journal       = {Journal of Theoretical Biology},
  volume        = {52},
  number        = {2},
  pages         = {441--457},
  year          = {1975},
  doi           = {10.1016/0022-5193(75)90011-9}
}

@article{ShigesadaKawasakiTeramoto1979,
  author        = {Shigesada, Nanako and Kawasaki, Kohkichi and Teramoto, Ei},
  title         = {Spatial segregation of interacting species},
  journal       = {Journal of Theoretical Biology},
  volume        = {79},
  number        = {1},
  pages         = {83--99},
  year          = {1979},
  doi           = {10.1016/0022-5193(79)90258-3}
}

@book{OkuboLevin2001,
  author        = {Okubo, Akira and Levin, Simon A.},
  title         = {Diffusion and ecological problems: modern perspectives},
  series        = {Interdisciplinary Applied Mathematics},
  volume        = {14},
  edition       = {2},
  publisher     = {Springer},
  address       = {New York},
  year          = {2001},
  doi           = {10.1007/978-1-4757-4978-6}
}

@book{Murray2002,
  author        = {Murray, James D.},
  title         = {Mathematical biology {I}: an introduction},
  series        = {Interdisciplinary Applied Mathematics},
  volume        = {17},
  edition       = {3},
  publisher     = {Springer},
  address       = {New York},
  year          = {2002},
  doi           = {10.1007/b98868}
}

@article{elliott1986mesa,
  author        = {Elliott, C. M. and Herrero, M. A. and King, J. R. and Ockendon, J. R.},
  title         = {The mesa problem: diffusion patterns for $u_t=\nabla\cdot(u^m\nabla u)$ as $m\to+\infty$},
  journal       = {IMA Journal of Applied Mathematics},
  volume        = {37},
  number        = {2},
  pages         = {147--154},
  year          = {1986},
  doi           = {10.1093/imamat/37.2.147}
}

@incollection{Aronson1980,
  author        = {Aronson, Donald G.},
  title         = {Density-dependent interaction--diffusion systems},
  booktitle     = {Dynamics and modelling of reactive systems},
  editor        = {Stewart, Warren E. and Ray, W. Harmon and Conley, Charles C.},
  pages         = {161--176},
  publisher     = {Academic Press},
  address       = {New York},
  year          = {1980},
  doi           = {10.1016/B978-0-12-669550-2.50010-5}
}

@article{GurtinMacCamy1977,
  author        = {Gurtin, Morton E. and MacCamy, Richard C.},
  title         = {On the diffusion of biological populations},
  journal       = {Mathematical Biosciences},
  volume        = {33},
  number        = {1--2},
  pages         = {35--49},
  year          = {1977},
  doi           = {10.1016/0025-5564(77)90062-1}
}

@article{MauryRoudneffChupinSantambrogio2010,
  author        = {Maury, Bertrand and Roudneff-Chupin, Aude and Santambrogio, Filippo},
  title         = {A macroscopic crowd motion model of gradient flow type},
  journal       = {Mathematical Models and Methods in Applied Sciences},
  volume        = {20},
  number        = {10},
  pages         = {1787--1821},
  year          = {2010},
  doi           = {10.1142/S0218202510004799}
}

@article{MauryVenel2011,
  author        = {Maury, Bertrand and Venel, Juliette},
  title         = {A discrete contact model for crowd motion},
  journal       = {ESAIM: Mathematical Modelling and Numerical Analysis},
  volume        = {45},
  number        = {1},
  pages         = {145--168},
  year          = {2011},
  doi           = {10.1051/m2an/2010035}
}

@article{SaffmanTaylor1958,
  author        = {Saffman, P. G. and Taylor, Geoffrey Ingram},
  title         = {The penetration of a fluid into a porous medium or {Hele--Shaw} cell containing a more viscous liquid},
  journal       = {Proceedings of the Royal Society of London. Series A. Mathematical and Physical Sciences},
  volume        = {245},
  number        = {1242},
  pages         = {312--329},
  year          = {1958},
  doi           = {10.1098/rspa.1958.0085}
}

@article{MagdalenoRoccoCasademunt2000,
  author        = {Magdaleno, F. X. and Rocco, A. and Casademunt, J.},
  title         = {Interface dynamics in {Hele--Shaw} flows with centrifugal forces. Preventing cusp singularities with rotation},
  journal       = {Physical Review E},
  volume        = {62},
  pages         = {R5887},
  year          = {2000},
  doi           = {10.1103/PhysRevE.62.R5887},
  eprint        = {cond-mat/9910127},
  archiveprefix = {arXiv}
}

@article{Oelschlager90JDE,
  author        = {Oelschl{\"a}ger, Karl},
  title         = {Large systems of interacting particles and the porous medium equation},
  journal       = {Journal of Differential Equations},
  volume        = {88},
  number        = {2},
  pages         = {294--346},
  publisher     = {Elsevier},
  year          = {1990}
}

@article{ChenHolzingerHuo25,
  author        = {Chen, Li and Holzinger, Alexandra and Huo, Xiaokai},
  title         = {Quantitative convergence in relative entropy for a moderately interacting particle system on $\mathbb{R}^d$},
  journal       = {Electronic Journal of Probability},
  volume        = {30},
  pages         = {1--24},
  publisher     = {The Institute of Mathematical Statistics and the Bernoulli Society},
  year          = {2025},
  doi           = {10.1214/25-EJP1339}
}

@article{LionsMasGallic01,
  author        = {Lions, Pierre-Louis and Mas-Gallic, Sylvie},
  title         = {Une m{\'e}thode particulaire d{\'e}terministe pour des {\'e}quations diffusives non lin{\'e}aires},
  journal       = {Comptes Rendus de l'Acad{\'e}mie des Sciences. S{\'e}rie I. Math{\'e}matique},
  volume        = {332},
  number        = {4},
  pages         = {369--376},
  year          = {2001},
  doi           = {10.1016/S0764-4442(00)01795-X}
}

@article{BurgerEsposito2023,
  author        = {Burger, Martin and Esposito, Antonio},
  title         = {Porous medium equation and cross-diffusion systems as limit of nonlocal interaction},
  journal       = {Nonlinear Analysis},
  volume        = {235},
  pages         = {113347},
  year          = {2023},
  doi           = {10.1016/j.na.2023.113347}
}

@article{Philipowski2007,
  author        = {Philipowski, Robert},
  title         = {Interacting diffusions approximating the porous medium equation and propagation of chaos},
  journal       = {Stochastic Processes and their Applications},
  volume        = {117},
  number        = {4},
  pages         = {526--538},
  year          = {2007},
  doi           = {10.1016/j.spa.2006.09.003}
}

@article{FigalliPhilipowski2008,
  author        = {Figalli, Alessio and Philipowski, Robert},
  title         = {Convergence to the viscous porous medium equation and propagation of chaos},
  journal       = {ALEA. Latin American Journal of Probability and Mathematical Statistics},
  volume        = {4},
  pages         = {185--203},
  year          = {2008}
}

@misc{DengGangboWang26,
  author        = {Deng, Yunhong and Gangbo, Wilfrid and Wang, Li},
  title         = {Convergence of implicit particle methods for {Wasserstein} gradient flows},
  year          = {2026},
  eprint        = {2611.32784},
  archiveprefix = {arXiv},
  note          = {arXiv:2611.32784}
}

@article{CarrilloEspositoWu2024,
  author        = {Carrillo, Jos{\'e} Antonio and Esposito, Antonio and Wu, Jeremy Sheung-Him},
  title         = {Nonlocal approximation of nonlinear diffusion equations},
  journal       = {Calculus of Variations and Partial Differential Equations},
  volume        = {63},
  number        = {4},
  pages         = {100},
  year          = {2024},
  doi           = {10.1007/s00526-024-02690-z}
}

@article{KimMelletWu2024,
  author        = {Kim, Inwon and Mellet, Antoine and Wu, Jeremy Sheung-Him},
  title         = {Mean field limit for congestion dynamics},
  journal       = {Communications in Partial Differential Equations},
  volume        = {49},
  number        = {10--12},
  pages         = {892--918},
  year          = {2024},
  doi           = {10.1080/03605302.2024.2403013}
}

@article{CarrilloCraigPatacchini2019,
  author        = {Carrillo, Jos{\'e} Antonio and Craig, Katy and Patacchini, Francesco S.},
  title         = {A blob method for diffusion},
  journal       = {Calculus of Variations and Partial Differential Equations},
  volume        = {58},
  number        = {2},
  pages         = {53},
  year          = {2019},
  doi           = {10.1007/s00526-019-1486-3}
}

@article{CraigJacobsTuranova2025,
  author        = {Craig, Katy and Jacobs, Matt and Turanova, Olga},
  title         = {Nonlocal approximation of slow and fast diffusion},
  journal       = {Journal of Differential Equations},
  volume        = {426},
  pages         = {782--852},
  year          = {2025},
  doi           = {10.1016/j.jde.2025.01.035}
}

@misc{AmassadZhou2025,
  author        = {Amassad, Amina and Zhou, Datong},
  title         = {A deterministic particle method for the porous media equation},
  year          = {2025},
  eprint        = {2501.18745},
  archiveprefix = {arXiv},
  primaryclass  = {math.AP},
  note          = {arXiv:2501.18745}
}

@article{CarrilloElbarFronzoniSkrzeczkowski2026,
  author        = {Carrillo, Jos{\'e} A. and Elbar, Charles and Fronzoni, Stefano
             and Skrzeczkowski, Jakub},
  title         = {Rate of convergence for a nonlocal-to-local limit in one dimension},
  journal       = {Communications on Pure and Applied Analysis},
  volume        = {31},
  pages         = {230--244},
  year          = {2026},
  doi           = {10.3934/cpaa.2025114}
}

@misc{CarrilloGwiazdaSkrzeczkowski2026,
  author        = {Carrillo, Jos{\'e} A. and Gwiazda, Piotr and Skrzeczkowski, Jakub},
  title         = {A new formula for the {Wasserstein} distance between solutions to (nonlinear) continuity equations},
  year          = {2026},
  eprint        = {2603.25634},
  archiveprefix = {arXiv},
  primaryclass  = {math.AP},
  note          = {arXiv:2603.25634}
}

@article{GessHeydekcer25,
  author        = {Gess, Benjamin and Heydecker, Daniel},
  title         = {The porous medium equation: large deviations and gradient flow with degenerate and unbounded diffusion},
  journal       = {Communications on Pure and Applied Mathematics},
  volume        = {78},
  number        = {9},
  pages         = {1609--1655},
  publisher     = {Wiley Online Library},
  year          = {2025},
  doi           = {10.1002/cpa.22251}
}

@misc{GessHeydecker26,
  author        = {Gess, Benjamin and Heydecker, Daniel},
  title         = {The porous medium equation: multiscale integrability in large deviations},
  year          = {2026},
  eprint        = {2602.09547},
  archiveprefix = {arXiv},
  primaryclass  = {math.PR},
  note          = {arXiv:2602.09547}
}

@article{FengIscoeSeppalainen97,
  author        = {Feng, Shui and Iscoe, Ian and Sepp{\"a}l{\"a}inen, Timo},
  title         = {A microscopic mechanism for the porous medium equation},
  journal       = {Stochastic Processes and their Applications},
  volume        = {66},
  number        = {2},
  pages         = {147--182},
  year          = {1997},
  doi           = {10.1016/S0304-4149(96)00121-4}
}

@article{EkhausSeppalainen96,
  author        = {Ekhaus, Michael and Sepp{\"a}l{\"a}inen, Timo},
  title         = {Stochastic dynamics macroscopically governed by the porous medium equation for isothermal flow},
  journal       = {Annales Academiae Scientiarum Fennicae Mathematica},
  volume        = {21},
  number        = {2},
  pages         = {309--352},
  year          = {1996}
}

@article{FengIscoeSeppalainen96,
  author        = {Feng, Shui and Iscoe, Ian and Sepp{\"a}l{\"a}inen, Timo},
  title         = {A class of stochastic evolutions that scale to the porous medium equation},
  journal       = {Journal of Statistical Physics},
  volume        = {85},
  number        = {3--4},
  pages         = {513--517},
  year          = {1996},
  doi           = {10.1007/BF02174218}
}

@article{Inoue91,
  author        = {Inoue, Masaaki},
  title         = {Derivation of a porous medium equation from many {Markovian} particles and the propagation of chaos},
  journal       = {Hiroshima Mathematical Journal},
  volume        = {21},
  number        = {1},
  pages         = {85--110},
  year          = {1991},
  doi           = {10.32917/hmj/1206128924}
}

@book{Vazquez07,
  author        = {V{\'a}zquez, Juan Luis},
  title         = {The porous medium equation: mathematical theory},
  series        = {Oxford Mathematical Monographs},
  publisher     = {Oxford University Press},
  address       = {Oxford},
  year          = {2007},
  isbn          = {978-0-19-856903-9}
}

@article{CF87,
  author        = {Caffarelli, Luis A and Friedman, Avner},
  title         = {Asymptotic behavior of solutions of {$u_t=\Delta u^m$} as $m\to\infty$},
  journal       = {Indiana University Mathematics Journal},
  volume        = {36},
  number        = {4},
  pages         = {711--728},
  publisher     = {JSTOR},
  year          = {1987}
}

@article{PQV14,
  author        = {Perthame, Beno{\^\i}t and Quir{\'o}s, Fernando and V{\'a}zquez, Juan Luis},
  title         = {The {Hele--Shaw} asymptotics for mechanical models of tumor growth},
  journal       = {Archive for Rational Mechanics and Analysis},
  volume        = {212},
  number        = {1},
  pages         = {93--127},
  publisher     = {Springer},
  year          = {2014}
}

@article{Santambrogio2018crowd,
  author        = {Santambrogio, Filippo},
  title         = {Crowd motion and evolution {PDEs} under density constraints},
  journal       = {ESAIM: Proceedings and Surveys},
  volume        = {64},
  pages         = {137--157},
  publisher     = {EDP Sciences},
  year          = {2018}
}

@article{DiMarinoMeszaros16,
  author        = {Di Marino, Simone and M{\'e}sz{\'a}ros, Alp{\'a}r Rich{\'a}rd},
  title         = {Uniqueness issues for evolution equations with density constraints},
  journal       = {Mathematical Models and Methods in Applied Sciences},
  volume        = {26},
  number        = {09},
  pages         = {1761--1783},
  publisher     = {World Scientific},
  year          = {2016}
}

@article{KimPozarWoodhouse2019,
  author        = {Kim, Inwon and Po{\v{z}}{\'a}r, Norbert and Woodhouse, Brent},
  title         = {Singular limit of the porous medium equation with a drift},
  journal       = {Advances in Mathematics},
  volume        = {349},
  pages         = {682--732},
  year          = {2019},
  doi           = {10.1016/j.aim.2019.04.017}
}

@article{PerthameVauchelet2015,
  author        = {Perthame, Beno{\^i}t and Vauchelet, Nicolas},
  title         = {Incompressible limit of a mechanical model of tumour growth with viscosity},
  journal       = {Philosophical Transactions of the Royal Society A:
             Mathematical, Physical and Engineering Sciences},
  volume        = {373},
  number        = {2050},
  pages         = {20140283},
  year          = {2015},
  doi           = {10.1098/rsta.2014.0283}
}

@article{Kim2003,
  author        = {Kim, Inwon C.},
  title         = {Uniqueness and existence results on the {Hele--Shaw} and the {Stefan} problems},
  journal       = {Archive for Rational Mechanics and Analysis},
  volume        = {168},
  number        = {4},
  pages         = {299--328},
  year          = {2003},
  doi           = {10.1007/s00205-003-0251-z}
}

@article{GilQuiros2001,
  author        = {Gil, Oscar and Quir{\'o}s, Fernando},
  title         = {Convergence of the porous media equation to {Hele--Shaw}},
  journal       = {Nonlinear Analysis},
  volume        = {44},
  number        = {8},
  pages         = {1111--1131},
  year          = {2001},
  doi           = {10.1016/S0362-546X(99)00325-9}
}

@article{AlexanderKimYao14,
  author        = {Alexander, Damon and Kim, Inwon and Yao, Yao},
  title         = {Quasi-static evolution and congested crowd transport},
  journal       = {Nonlinearity},
  volume        = {27},
  number        = {4},
  pages         = {823--858},
  year          = {2014},
  doi           = {10.1088/0951-7715/27/4/823}
}

@article{CraigTopaloglu20,
  author        = {Craig, Katy and Topaloglu, Ihsan},
  title         = {Aggregation-diffusion to constrained interaction: minimizers \& gradient flows in the slow diffusion limit},
  journal       = {Annales de l'Institut Henri Poincar{\'e} C, Analyse Non Lin{\'e}aire},
  volume        = {37},
  number        = {2},
  pages         = {239--279},
  year          = {2020},
  doi           = {10.1016/j.anihpc.2019.10.003}
}

@book{LadyzhenskayaSolonnikovUraltseva68,
  author        = {Ladyzhenskaya, O. A. and Solonnikov, V. A. and Ural'tseva, N. N.},
  title         = {Linear and quasilinear equations of parabolic type},
  series        = {Translations of Mathematical Monographs},
  volume        = {23},
  publisher     = {American Mathematical Society},
  address       = {Providence, RI},
  year          = {1968}
}

@article{KrylovPriola2010,
  author        = {Krylov, N. V. and Priola, Enrico},
  title         = {Elliptic and parabolic second-order {PDEs} with growing coefficients},
  journal       = {Communications in Partial Differential Equations},
  volume        = {35},
  number        = {1},
  pages         = {1--22},
  year          = {2010},
  doi           = {10.1080/03605300903424700}
}

@article{KrylovSafonov1981,
  author        = {Krylov, N. V. and Safonov, M. V.},
  title         = {A certain property of solutions of parabolic equations with measurable coefficients},
  journal       = {Mathematics of the USSR-Izvestiya},
  volume        = {16},
  number        = {1},
  pages         = {151--164},
  year          = {1981},
  doi           = {10.1070/IM1981v016n01ABEH001283}
}

@article{Yau91,
  author        = {Yau, Horng-Tzer},
  title         = {Relative entropy and hydrodynamics of {Ginzburg--Landau} models},
  journal       = {Letters in Mathematical Physics},
  volume        = {22},
  number        = {1},
  pages         = {63--80},
  year          = {1991},
  doi           = {10.1007/BF00400379}
}

@book{KipnisLandim99,
  author        = {Kipnis, Claude and Landim, Claudio},
  title         = {Scaling limits of interacting particle systems},
  series        = {Grundlehren der mathematischen Wissenschaften},
  volume        = {320},
  publisher     = {Springer},
  address       = {Berlin},
  year          = {1999},
  doi           = {10.1007/978-3-662-03752-2}
}

@article{Ahmad1982,
  author        = {Ahmad, Ibrahim A.},
  title         = {{$L^p$}-consistency of multivariate density estimates},
  journal       = {Annals of the Institute of Statistical Mathematics},
  volume        = {34},
  pages         = {457--466},
  year          = {1982},
  doi           = {10.1007/BF02481044}
}

@book{Gut2013,
  author        = {Gut, Allan},
  title         = {Probability: a graduate course},
  series        = {Springer Texts in Statistics},
  edition       = {2},
  publisher     = {Springer},
  address       = {New York},
  year          = {2013},
  doi           = {10.1007/978-1-4614-4708-5}
}

@misc{McSwiggenSerfaty2026,
  author        = {McSwiggen, Colin and Serfaty, Sylvia},
  title         = {Hydrodynamics for hypersingular interactions by {$\Gamma$}-convergence of gradient flows},
  year          = {2026},
  doi           = {10.48550/arXiv.2610.34136},
  eprint        = {2610.34136},
  archiveprefix = {arXiv},
  note          = {arXiv:2610.34136}
}

@article{Brenier2000,
  author        = {Brenier, Yann},
  title         = {Convergence of the {Vlasov--Poisson} system to the incompressible {Euler} equations},
  journal       = {Communications in Partial Differential Equations},
  volume        = {25},
  number        = {3--4},
  pages         = {737--754},
  year          = {2000},
  doi           = {10.1080/03605300008821529}
}

@article{RosenzweigSerfaty2025,
  author        = {Rosenzweig, Matthew and Serfaty, Sylvia},
  title         = {Modulated logarithmic {Sobolev} inequalities and generation of chaos},
  journal       = {Annales de la Facult{\'e} des Sciences de Toulouse. Math{\'e}matiques},
  series        = {6},
  volume        = {34},
  number        = {1},
  pages         = {107--134},
  year          = {2025},
  doi           = {10.5802/afst.1807}
}

@article{Serfaty2017,
  author        = {Serfaty, Sylvia},
  title         = {Mean field limits of the {Gross--Pitaevskii} and parabolic {Ginzburg--Landau} equations},
  journal       = {Journal of the American Mathematical Society},
  volume        = {30},
  number        = {3},
  pages         = {713--768},
  year          = {2017},
  doi           = {10.1090/jams/872}
}

@article{Serfaty2020,
  author        = {Serfaty, Sylvia},
  title         = {Mean field limit for {Coulomb}-type flows},
  journal       = {Duke Mathematical Journal},
  volume        = {169},
  number        = {15},
  pages         = {2887--2935},
  year          = {2020},
  doi           = {10.1215/00127094-2020-0019},
  note          = {With an appendix by Mitia Duerinckx}
}

@article{JabinWang2016,
  author        = {Jabin, Pierre-Emmanuel and Wang, Zhenfu},
  title         = {Mean field limit and propagation of chaos for {Vlasov} systems with bounded forces},
  journal       = {Journal of Functional Analysis},
  volume        = {271},
  number        = {12},
  pages         = {3588--3627},
  year          = {2016},
  doi           = {10.1016/j.jfa.2016.09.014}
}

@article{BreschJabinWang2019,
  author        = {Bresch, Didier and Jabin, Pierre-Emmanuel and Wang, Zhenfu},
  title         = {On mean-field limits and quantitative estimates with a large class of singular kernels: application to the {Patlak--Keller--Segel} model},
  journal       = {Comptes Rendus Math{\'e}matique},
  volume        = {357},
  number        = {9},
  pages         = {708--720},
  year          = {2019},
  doi           = {10.1016/j.crma.2019.09.007}
}

@article{BreschJabinWang2020,
  author        = {Bresch, Didier and Jabin, Pierre-Emmanuel and Wang, Zhenfu},
  title         = {Modulated free energy and mean field limit},
  journal       = {S{\'e}minaire Laurent Schwartz --- EDP et applications},
  pages         = {1--22},
  year          = {2020},
  doi           = {10.5802/slsedp.135},
  note          = {Expos{\'e} no.~2}
}

@article{BreschJabinWang2023,
  author        = {Bresch, Didier and Jabin, Pierre-Emmanuel and Wang, Zhenfu},
  title         = {Mean-field limit and quantitative estimates with singular attractive kernels},
  journal       = {Duke Mathematical Journal},
  volume        = {172},
  number        = {13},
  pages         = {2591--2641},
  year          = {2023},
  doi           = {10.1215/00127094-2022-0088}
}

@book{BKRS2022FPK,
  author        = {Bogachev, Vladimir I. and Krylov, Nicolai V. and R{\"o}ckner, Michael and Shaposhnikov, Stanislav V.},
  title         = {{Fokker--Planck--Kolmogorov} equations},
  series        = {Mathematical Surveys and Monographs},
  volume        = {207},
  publisher     = {American Mathematical Society},
  year          = {2022}
}

@article{BenilanCrandall81,
  author        = {B{\'e}nilan, Philippe and Crandall, Michael G.},
  title         = {The continuous dependence on $\phi$ of solutions of {$u_t-\Delta\phi(u)=0$}},
  journal       = {Indiana University Mathematics Journal},
  volume        = {30},
  number        = {2},
  pages         = {161--177},
  year          = {1981},
  doi           = {10.1512/iumj.1981.30.30014}
}

@article{CockburnGripenberg99,
  author        = {Cockburn, Bernardo and Gripenberg, Gustaf},
  title         = {Continuous dependence on the nonlinearities of solutions of degenerate parabolic equations},
  journal       = {Journal of Differential Equations},
  volume        = {151},
  number        = {2},
  pages         = {231--251},
  year          = {1999},
  doi           = {10.1006/jdeq.1998.3499}
}

@article{DasHamLee01,
  author        = {Daskalopoulos, Panagiota and Hamilton, Richard S. and Lee, Ki-Ahm},
  title         = {All time {$C^\infty$}-regularity of the interface in degenerate diffusion: a geometric approach},
  journal       = {Duke Mathematical Journal},
  volume        = {108},
  number        = {2},
  pages         = {295--327},
  year          = {2001},
  doi           = {10.1215/S0012-7094-01-10824-7}
}

@misc{serfaty24notes,
  author        = {Serfaty, Sylvia},
  title         = {Lectures on {Coulomb} and {Riesz} gases},
  year          = {2024},
  eprint        = {2407.21194},
  archiveprefix = {arXiv},
  note          = {arXiv:2407.21194}
}

@article{DuerinckxSerfaty2018,
  author        = {Duerinckx, Mitia and Serfaty, Sylvia},
  title         = {Mean-field dynamics for {Ginzburg--Landau} vortices with pinning and forcing},
  journal       = {Annals of PDE},
  volume        = {4},
  number        = {2},
  pages         = {19},
  year          = {2018},
  doi           = {10.1007/s40818-018-0053-0}
}

@article{NguyenRosenzweigSerfaty2022,
  author        = {Nguyen, Quoc Hung and Rosenzweig, Matthew and Serfaty, Sylvia},
  title         = {Mean-field limits of {Riesz}-type singular flows},
  journal       = {Ars Inveniendi Analytica},
  year          = {2022},
  note          = {Paper No.~4, 45 pp.}
}

@article{RosenzweigSerfaty2023,
  author        = {Rosenzweig, Matthew and Serfaty, Sylvia},
  title         = {Global-in-time mean-field convergence for singular {Riesz}-type diffusive flows},
  journal       = {The Annals of Applied Probability},
  volume        = {33},
  number        = {2},
  pages         = {754--798},
  year          = {2023},
  doi           = {10.1214/22-AAP1833}
}

@misc{Rosenzweig2020PointVortex,
  author        = {Rosenzweig, Matthew},
  title         = {The mean-field limit of stochastic point vortex systems with multiplicative noise},
  year          = {2020},
  eprint        = {2011.12180},
  archiveprefix = {arXiv},
  primaryclass  = {math.PR},
  note          = {arXiv:2011.12180}
}

@article{ChodronDeCourcelRosenzweigSerfaty2025,
  author        = {Chodron de Courcel, Antonin and Rosenzweig, Matthew and Serfaty, Sylvia},
  title         = {Sharp uniform-in-time mean-field convergence for singular periodic {Riesz} flows},
  journal       = {Annales de l'Institut Henri Poincar{\'e} C, Analyse Non Lin{\'e}aire},
  volume        = {42},
  number        = {2},
  pages         = {391--472},
  year          = {2025},
  doi           = {10.4171/AIHPC/105}
}

@article{ChodronDeCourcelRosenzweigSerfaty2025Attractive,
  author        = {Chodron de Courcel, Antonin and Rosenzweig, Matthew and Serfaty, Sylvia},
  title         = {The attractive log gas: stability, uniqueness, and propagation of chaos},
  journal       = {Communications of the American Mathematical Society},
  volume        = {5},
  pages         = {695--773},
  year          = {2025},
  doi           = {10.1090/cams/55}
}

@article{RosenzweigSerfaty2025Lake,
  author        = {Rosenzweig, Matthew and Serfaty, Sylvia},
  title         = {The {L}ake equation as a supercritical mean-field limit},
  journal       = {Journal de l'{{\'E}}cole polytechnique --- Math{\'e}matiques},
  volume        = {12},
  pages         = {1019--1068},
  year          = {2025},
  doi           = {10.5802/jep.305}
}

@article{RosenzweigSerfaty2026Commutators,
  author        = {Rosenzweig, Matthew and Serfaty, Sylvia},
  title         = {Sharp commutator estimates of all order for {Coulomb} and {Riesz} modulated energies},
  journal       = {Communications on Pure and Applied Mathematics},
  volume        = {79},
  number        = {2},
  pages         = {207--292},
  year          = {2026},
  doi           = {10.1002/cpa.70010}
}

@article{HessChildsRosenzweigSerfaty2026Regularity,
  author        = {Hess-Childs, Elias and Rosenzweig, Matthew and Serfaty, Sylvia},
  title         = {Another look at regularity in transport-commutator estimates},
  journal       = {Comptes Rendus Math{\'e}matique},
  volume        = {364},
  pages         = {437--478},
  year          = {2026},
  doi           = {10.5802/crmath.837}
}

@misc{HessChildsRosenzweigSerfaty2025Sharp,
  author        = {Hess-Childs, Elias and Rosenzweig, Matthew and Serfaty, Sylvia},
  title         = {A Sharp Commutator Estimate for All {Riesz} Modulated Energies},
  year          = {2025},
  eprint        = {2511.13461},
  archivePrefix = {arXiv},
  primaryClass  = {math.AP},
  note          = {To appear in Forum of Mathematics, Sigma}
}

@article{BreschJabin2018,
  author        = {Bresch, Didier and Jabin, Pierre-Emmanuel},
  title         = {Global existence of weak solutions for compressible {Navier--Stokes} equations: thermodynamically unstable pressure and anisotropic viscous stress tensor},
  journal       = {Annals of Mathematics},
  volume        = {188},
  number        = {2},
  pages         = {577--684},
  year          = {2018},
  doi           = {10.4007/annals.2018.188.2.4}
}

@article{ChaintronDiez2022a,
  author        = {Chaintron, Louis-Pierre and Diez, Antoine},
  title         = {Propagation of chaos: a review of models, methods and applications. {I}. Models and methods},
  journal       = {Kinetic and Related Models},
  volume        = {15},
  number        = {6},
  pages         = {895--1015},
  year          = {2022},
  doi           = {10.3934/krm.2022017}
}

@article{ChaintronDiez2022b,
  author        = {Chaintron, Louis-Pierre and Diez, Antoine},
  title         = {Propagation of chaos: a review of models, methods and applications. {II}. Applications},
  journal       = {Kinetic and Related Models},
  volume        = {15},
  number        = {6},
  pages         = {1017--1173},
  year          = {2022},
  doi           = {10.3934/krm.2022018}
}

@incollection{Sznitman91,
  author        = {Sznitman, Alain-Sol},
  title         = {Topics in propagation of chaos},
  booktitle     = {\'Ecole d'\'Et\'e de Probabilit\'es de Saint-Flour XIX---1989},
  series        = {Lecture Notes in Mathematics},
  volume        = {1464},
  pages         = {165--251},
  publisher     = {Springer},
  address       = {Berlin},
  year          = {1991},
  doi           = {10.1007/BFb0085169}
}

@article{ButtaLebowitz99,
  author        = {Butt{\`a}, Paolo and Lebowitz, Joel L.},
  title         = {Hydrodynamic limit of {Brownian} particles interacting with short- and long-range forces},
  journal       = {Journal of Statistical Physics},
  volume        = {94},
  number        = {3--4},
  pages         = {653--694},
  year          = {1999},
  doi           = {10.1023/A:1004512807858}
}

@article{Uchiyama2000,
  author        = {Uchiyama, K{\^o}hei},
  title         = {Pressure in classical statistical mechanics and interacting {Brownian} particles in multi-dimensions},
  journal       = {Annales Henri Poincar{\'e}},
  volume        = {1},
  number        = {6},
  pages         = {1159--1202},
  year          = {2000},
  doi           = {10.1007/PL00001025}
}

@article{jabin2018quantitative,
  author        = {Jabin, Pierre-Emmanuel and Wang, Zhenfu},
  title         = {Quantitative estimates of propagation of chaos for stochastic systems with {$W^{-1,\infty}$} kernels},
  journal       = {Inventiones Mathematicae},
  volume        = {214},
  number        = {1},
  pages         = {523--591},
  publisher     = {Springer},
  year          = {2018}
}

@book{AGS,
  author        = {Ambrosio, Luigi and Gigli, Nicola and Savar\'e, Giuseppe},
  title         = {Gradient flows in metric spaces and in the space of probability measures},
  publisher     = {Birkh\"auser},
  address       = {Basel},
  year          = {2005}
}

@book{Vil09,
  author        = {Villani, C{\'e}dric},
  title         = {Optimal transport: old and new},
  publisher     = {Springer},
  address       = {Berlin},
  year          = {2009}
}

@article{McCann97,
  author        = {McCann, Robert J.},
  title         = {A convexity principle for interacting gases},
  journal       = {Advances in Mathematics},
  volume        = {128},
  number        = {1},
  pages         = {153--179},
  year          = {1997},
  doi           = {10.1006/aima.1997.1634}
}

@article{Otto01,
  author        = {Felix Otto},
  title         = {The geometry of dissipative evolution equations: the porous medium equation},
  journal       = {Communications in Partial Differential Equations},
  volume        = {26},
  number        = {1-2},
  pages         = {101--174},
  publisher     = {Taylor \& Francis},
  year          = {2001},
  doi           = {10.1081/PDE-100002243},
  eprint        = {https://doi.org/10.1081/PDE-100002243}
}
\bibliographystyle{siam}

\begin{appendix}
\section{Proof of lemmas in Section~\ref{sec:PME}}\label{app:PMEreg;pf}
In this section, we provide the proofs of Lemma~\ref{lem:vPME_regularity;Rd} and Lemma~\ref{lem:PME;limit}.

    \begin{proof}[Proof of Lemma~\ref{lem:vPME_regularity;Rd}]
    We split the proof into three steps.
    \medskip
    
    \noindent\emph{Step 1.} (Existence of a classical solution) First, note that the conditions \eqref{cond:rho0;vPME} on $\rho_0$ implies
    \begin{equation}\label{eq:rho0;C2alpha}
        \rho_0\in C^{2,\alpha}(\R^d).
    \end{equation}
    Indeed, for any $z\in B_1(y)$,
    \begin{align*}
        \rho_0(y)=\exp\left(\log\rho_0(y)-\log\rho_0(z)+\log\rho_0(z)\right)\leq \exp\left(|\nabla\log\rho_0|_{\lip}\right)\rho_0(z), 
    \end{align*}
    thus integrating both sides over $z\in B_1(y)$, boundedness of $\rho_0$ follows. Moreover,
    \[\nabla\rho_0=\rho_0\nabla\log\rho_0,\quad D^2\rho_0 = \rho_0(D^2\log\rho_0+\nabla\log\rho_0\otimes \nabla\log\rho_0),\]
    which implies that $\nabla\rho_0\in C^{1,\alpha}(\R^d)$.
    
    Define $P_{m,\sigma}:[0,+\infty)\rightarrow [0,+\infty)$
    \begin{equation}\label{def:tilde P}
        P_{m,\sigma}(s):=s^m+\sigma s.
    \end{equation}
    note that $P_{m,\sigma}(s)-\sigma$ is the osmotic pressure corresponding to $s\mapsto \frac{s^m}{m-1}+\sigma (s\log s-s+1)$. Then 
    \[\partial_t\rho_t = \Delta P_{m,\sigma}(\rho_t)+\nabla\cdot(\rho_t\nabla V)),\]
    which can be expanded into the quasilinear divergence form
    \begin{equation}\label{eq:rhot;quasilineardiv}
        \partial_t\rho_t = \nabla\cdot(P_{m,\sigma}'(\rho_t)\nabla\rho_t)+\nabla V\cdot\nabla\rho_t + \rho_t\Delta V.
    \end{equation}
    As
    \begin{equation}\label{eq:Pmsig';lubd}
        0<\sigma\leq P_{m,\sigma}'(s) = \sigma+ms^{m-1} \text{ for all } s\geq 0
    \end{equation}
    the equation \eqref{eq:rhot;quasilineardiv} is uniformly parabolic whenever $\rho$ is nonnegative and bounded from above, where $P_{m,\sigma}'$ is also locally H\"{o}lder. Moreover, as $\nabla V$ and $\Delta V$ are H\"{o}lder continuous. Thus, by the classical theory of quasilinear divergence-form parabolic equations~\cite[Chapter V, Theorem 8.1]{LadyzhenskayaSolonnikovUraltseva68}, there exists a classical solution of \eqref{eq:rhot;quasilineardiv} satisfying
    \begin{equation}\label{eq:rho;globallyHolder}
        (t,x)\mapsto \rho_t(x) \in C_{loc}^{1+\beta/2,2+\beta}([0,T]\times\R^d) \text{ for some } \beta>0.
    \end{equation}
    Throughout this proof, $\beta>0$ will be allowed to vary. In fact, given bounded $\nabla V$, the $C^{1+\beta/2,2+\beta}$-estimates are uniform in time and space, but we will not use the uniform bounds for the proof.
    \medskip

    \noindent\emph{Step 2.} (Regularity). 
    Define
    \begin{equation}\label{def:pit=Pmsigrhot}
        \pi_t := P_{m,\sigma}(\rho_t),\; \quad A_t(x):=P_{m,\sigma}'(\rho_t(x))
    \end{equation}
    and note that $\pi_t$ satisfies the equation
    \begin{align*}
        \partial_t\pi_t = A_t(\Delta \pi_t+ \nabla V\cdot\nabla\rho_t+ (\Delta V)\rho_t).
    \end{align*}
    We next show that $\pi_t$-equation can be written as a uniformly parabolic linear equation with bounded coefficients. First note that, $\rho_t \leq e^{T\|\Delta V\|_{L^\infty}}\|\rho_0\|_{L^\infty}$, by  the parabolic maximum principle applied to $\rho_t$-equation. From this and  \eqref{eq:Pmsig';lubd}  we deduce
    \begin{equation}\label{eq:At:lubd;V}
        0< \sigma \leq A_t(x)\leq \sigma+me^{(m-1)T\|\Delta V\|_{L^\infty}}\|\rho_0\|_{L^\infty}^{m-1} =:\Lambda_T \text{ for all } t\in[0,T].
    \end{equation}

    Observe $\nabla (P_{m,\sigma}(\rho_t))=A_t \nabla\rho_t$ and define
    \begin{equation}\label{def:Qmsig}
        R_{m,\sigma}(s):=\frac{s P_{m,\sigma}'(s)}{P_{m,\sigma}(s)}=\frac{\sigma+ms^{m-1}}{\sigma+s^{m-1}}.
    \end{equation}
    Then clearly
    \begin{equation}\label{eq:Qmsig;bd}
        1\leq R_{m,\sigma}(s)\leq m \text{ for all } s\geq 1,
    \end{equation}
    and thus we can write the $\pi_t$-equation as 
    \begin{equation}\label{eq:dtpit;V}
        \partial_t\pi_t = A_t\Delta \pi_t+ \nabla V\cdot\nabla\pi_t + R_{m,\sigma}(\rho_t)(\Delta V)\pi_t.
    \end{equation}

    Next, to obtain a global estimate, we further normalize $\pi_t$ and define the ratio of $\pi_t$ to $\pi_0$,
    \begin{equation}\label{def:ut}
        u_t=\frac{\pi_t}{\pi_0};
    \end{equation}
    as $\rho_0$ is strictly positive by assumption, so is $\pi_0$, thus $u_t$ is well-defined. To study regularity of $u_t$, we will first establish bounds for $u_t$ via comparison principle for \eqref{eq:dtpit;V}. We will compare $\pi_t$ with the barrier functions $e^{L t}\pi_0, e^{-L t}\pi_0$, where $L$ is defined by   \[L:=\Lambda_T\norm{\frac{\Delta\pi_0}{\pi_0}}_\infty + \|\nabla V\|_{L^\infty} \|\nabla\log\pi_0\|_{L^\infty}+ m \|\Delta V\|_{L^\infty}.\]
    If $L$ is finite, then the comparison yields
    \begin{equation}\label{eq:ut;ulbd}
        0<e^{-Lt} \leq u_t(x) \leq e^{L t} \text{ for all } (t,x)\in[0,T]\times\R^d.
    \end{equation}
    Let us verify that $L$ is finite. As
    \[\log\pi_0=\log\rho_0+\log\left(\sigma+\rho_0^{m-1}\right),\]
    writing
    \[Q_{m,\sigma}(s)=1+(m-1)\frac{s^{m-1}}{\sigma+s^{m-1}}=\frac{\sigma+ms^{m-1}}{\sigma+s^{m-1}},\]
    which satisfies $1\leq Q_{m,\sigma}(s)\leq m$ for $s\geq 0$ and is Lipschitz on each bounded interval, we have
    \begin{equation}\label{eq:logderpi0}
        \nabla\log\pi_0=Q_{m,\sigma}(\rho_0)\nabla \log\rho_0 \in C^{1,\alpha}(\R^d)
    \end{equation}
    by \eqref{cond:rho0;vPME}. Thus, $\Delta\pi_0/\pi_0=\Delta\log\pi_0+|\nabla\log\pi_0|^2$ is clearly bounded, hence $L$ is finite and we have shown \eqref{eq:ut;ulbd}.

    The rest of the regularity argument follows the standard bootstrapping argument. First we claim that $u_t$ satisfies a uniformly parabolic equation with bounded coefficients. 
    Indeed,
    \begin{align*}
        \pi_0 \partial_t u_t=\partial_t \pi_t = A_t\Delta (\pi_0 u_t)+ \nabla V\cdot\nabla(\pi_0 u_t) + R_{m,\sigma}(\rho_t)(\Delta V)\pi_0 u_t.
    \end{align*}
    By expanding the derivatives of $\pi_0 u_t$ and dividing both sides by $\pi_0$, we deduce
    \begin{equation}\label{eq:dut;V}
    \begin{split}
        \partial_t u_t =& A_t\Delta u_t + (2A_t\nabla\log\pi_0+\nabla V)\cdot\nabla u_t\\
        &+ \left(A_t(\Delta\log\pi_0+|\nabla\log\pi_0|^2)+\nabla V\cdot \nabla\log\pi_0+R_{m,\sigma}(\rho_t)\Delta V\right)u_t.
    \end{split}
    \end{equation}
    Recalling \eqref{eq:At:lubd;V},\eqref{eq:Qmsig;bd}, and \eqref{eq:logderpi0}, we conclude that $u_t(\cdot)$ satisfies a uniformly parabolic equation with bounded coefficients on $[0,T]$.
    
    Thus the bound \eqref{eq:ut;ulbd} and the Krylov-Safonov Theorem~\cite{KrylovSafonov1981} yields that $u$ and thus (as $P'_{m,\sigma}\geq \sigma$) $\rho$ is in $C^{\beta/2,\beta}([0,T]\times \R^d)$ for some $\beta>0$.
    Bootstraping the estimates into $A_t$, we deduce from the classical Schauder theory that $u_t$ is $C^{2,\beta}$ uniformly in $t\in[0,T]$.
    Combining this with the lower bound of $u_t$, we conclude that $\log u_t$ is uniformly $C^{2,\beta}$. Since $\log \pi_t = \log u_t + \log \pi_0$, and thus from our assumption on initial data it follows that $\nabla\log \pi_t$ is also uniformly $C^{1,\beta}$. Now combining these estimates we can conclude.

    \medskip
    \noindent\emph{Step 3.} (Identifying solutions). It remains to show that the classical solution $(x,t)\mapsto \rho_t(x)$ is the density of the gradient flow solution. To this end, note $\varrho_t:=\rho_t\Leb^d$ is a weak solution of the continuity equation
    \[\partial_t\varrho_t=\nabla\cdot(\varrho_t \nabla p_{\varrho_t})\]
    where $\nabla p_{\varrho_t}$ is the minimal subgradient of $\E_{m,\sigma}$ at $\varrho_t$ for all $t\in[0,T]$, by~\cite[Definition 11.1.1, Theorem 11.1.3.]{AGS} it suffices to show that $(\varrho_t)_{t\geq 0}\in AC^2([0,T];\P_2(\R^d))$.
    
    As we have shown $\pi_t/\pi_0 \leq e^{L t}$, we have
    \[ \sigma\rho_t(x)\leq P_{m,\sigma}(\rho_t(x))=\pi_t(x)\leq e^{L t}P_{m,\sigma}(\rho_0(x))\leq e^{L t}\left(\sigma+\|\rho_0\|_{L^\infty}^{m-1}\right)\rho_0.\]
    Hence $\varrho_t$ has uniform second moment bound on $[0,T]$. In particular, by the standard cutoff argument, the uniform second moment bound implies that mass is conserved, hence $\varrho_t\in\P_2^r(\R^d)$ for all $t\in[0,T]$.
    
    Moreover, by \eqref{eq:vPME;Hessbd}, we can fix a constant $C_T$ such that
    \[|\nabla p_{\varrho_t}(x)|\leq |\nabla p_{\varrho_t}(0)|+ C_T|x|.\]
    Thus, by the uniform second moment bounds on $\varrho_t$, we deduce
    \[\int_0^T \int_{\R^d}|\nabla p_{\varrho_t}|^2\;d\varrho_t \;dt <+\infty.\]
    In particular, this implies that $(\varrho_t)_{t\in[0,T]}\in AC^2([0,T];\P_2(\R^d))$. This concludes the proof.
\end{proof}
\bigskip

\begin{proof}[Proof of Lemma~\ref{lem:PME;limit}]
    Note that
    \[\E_{m,\sigma}(\mu)=\U_m(\mu)+\V(\mu)+\sigma\Ent(\mu)\]
    is proper, lower semicontinuous with respect $W_2$, and $\lambda$-convex along generalized $W_2$-geodesics with $\lambda=-\|D^2 V\|_{L^\infty}$ uniformly in $m\in[2,+\infty]$ and $\sigma\geq 0$. 
    
    Thus, given the condition on the initial data \eqref{cond:rho0k}, by the stability of Wasserstein gradient flows under varying energy functionals due to Ambrosio, Gigli, and Savar\'{e}~\cite[Theorem 11.2.1, Stability]{AGS}, the desired result \eqref{eq:W2;rhoks} follows once we establish the three conditions. First is the equicoercivity-like condition~\cite[Lemma 10.3.16, equation (10.3.34)]{AGS}, which requires the existence of $\tau_\ast>0$ and $\mu_\ast\in\P_2(\R^d)$ such that
    \begin{equation}\label{eq:equicoercivity;AGS}
        \inf_{\nu\in\P_2(\R^d),\;k\in\N} \left\{\E_{m_k,\sigma_k}(\nu)+\frac{1}{2\tau_\ast}W_2^2(\mu_\ast,\nu)\right\} >-\infty.
    \end{equation}
    Then we have a pair of $\Gamma$-convergence-like conditions, first of which is the liminf inequality
    \begin{equation}\label{eq:Gamma_conv;liminf;AGS}
        \E_{m_\ast,\sigma_\ast}(\mu)\leq \liminf_{k\rightarrow\infty}\E_{m_k,\sigma_k}(\mu_k) \text{ whenever } \mu_k\rightharpoonup \mu \text{ narrowly, and  }\sup_{k\in\N}M_2(\mu_k)<+\infty,
    \end{equation}
    and the second is the existence of the recovery sequence; we will establish a simpler and stronger version, namely the validity of the constant recovery sequence
    \begin{equation}\label{eq:Gamma_conv;recovery;AGS}
        \E_{m_\ast,\sigma_\ast}(\mu)=\lim_{k\rightarrow\infty}\E_{m_k,\sigma_k}(\mu) \text{ for any } \mu\in\P_2(\R^d).
    \end{equation}

    Equicoercivity~\eqref{eq:equicoercivity;AGS} is straightforward, as $\U_m$ and $\V$ are bounded from below, and $\Ent(\mu)\geq -\frac{d}{2}\log(2\pi)-\frac12 M_2(\mu)$ (see~\eqref{eq:Ent^N;lbd}). Indeed, as $\sigma_k\downarrow \sigma_\ast$ hence uniformly bounded from above by $\sigma_1$,
    \[\E_{m_k,\sigma_k}(\nu)+\frac{1}{2\tau_\ast}W_2^2(\delta_0,\nu) \geq \inf V - \frac{d\sigma_1}{2}\log(2\pi)+\left(\frac{1}{2\tau_\ast}-\frac{\sigma_1}{2}\right)M_2(\nu).\]
    Thus \eqref{eq:equicoercivity;AGS} is satisfied for $\bar\mu=\delta_0$ and $\tau_\ast<1/\sigma_1$.

    Now we turn to the conditions \eqref{eq:Gamma_conv;liminf;AGS}-\eqref{eq:Gamma_conv;recovery;AGS}. We consider each component of the energy $\U_{m_k}$, $\V$, and  $\sigma_k\Ent$. As $\V$ is independent of $k$, the liminf inequality \eqref{eq:Gamma_conv;liminf;AGS} follows from the lower semicontinuity of $\V$ with respect to narrow convergence, and the constant recovery sequence \eqref{eq:Gamma_conv;recovery;AGS} is immediate.

    For $\U_{m_k}$, we split into two cases. When $m_\ast=+\infty$, both the liminf inequality and the constant recovery sequence \eqref{eq:Gamma_conv;recovery;AGS} has been established in broader generality by Craig and Topaloglu~\cite[Theorem 5.1]{CraigTopaloglu20}. If the limiting power $m_\ast$ is finite, the constant recovery sequence follows from dominated convergence theorem. For the liminf inequality, suppose $\mu_k:=\rho_k\;dy\rightarrow \rho\;dy=:\mu$ narrowly, and let
    \[C:=\liminf_{k\rightarrow \infty}\U_{m_k}(\mu_k)=\liminf_{k\rightarrow\infty}\frac{1}{m_k-1}\|\varrho_k\|_{L^{m_k}(\R^d)}^{m_k}.\]
    Take a subsequence realizing the liminf, and fix any $p<m_\ast$. Then, for sufficiently large $k$ such that $p<m_k$, the Lebesgue interpolation 
    \[\|\varrho_k\|_{L^p(\R^d)}^p \leq \|\varrho_k\|_{L^{m_k}(\R^d)}^{\frac{m_k(p-1)}{m_{k}-1}}\]
    As $\U_p$ is lower semicontinuous with respect to the narrow convergence, taking liminf on both sides, we obtain
    \[\int_{\R^d}\rho^p\;dy\leq ((m_\ast-1) C)^{\frac{p-1}{m_\ast-1}}.\]
    Then, letting $p\uparrow m_\ast$ we deduce
    \[\U_{m_\ast}(\mu)\leq \liminf_{k\rightarrow\infty}\U_{m_k}(\mu_k).\]

    As to the entropy functional, using $\sigma_k\geq \sigma_\ast$ and the lower bound on $\Ent$, 
    \begin{align*}
        \sigma_k \Ent(\mu_k) = (\sigma_k-\sigma_\ast)\Ent(\mu_k)+\sigma_\ast\Ent(\mu_k) \geq -(\sigma_k-\sigma_\ast)\left(\frac d2\log(2\pi)+\frac12 M_2(\mu_k)\right) + \sigma_\ast \Ent(\mu_k).
    \end{align*}
    As $\sup_{k\in\N}M_2(\mu_k)<+\infty$, taking $\liminf$ as $k\rightarrow\infty$ and using the lower semicontinuity of $\Ent$ with respect to narrow convergence with uniformly bounded second moments, we deduce
    \begin{align*}
        \liminf_{k\rightarrow\infty}\sigma_k \Ent(\mu_k) \geq \sigma_\ast\liminf_{k\rightarrow\infty} \Ent(\mu_k) \geq \sigma_\ast\Ent(\mu).
    \end{align*}
    The constant recovery sequence \eqref{eq:Gamma_conv;recovery;AGS} is immediate, as $\sigma_k\Ent(\mu)\rightarrow \sigma_\ast\Ent(\mu)$ for each $\mu\in\P_2(\R^d)$.
\end{proof}

\end{appendix}

\end{document}